\documentclass{amsart}
\usepackage{amssymb, amsmath,bm}

\usepackage{color}
\usepackage{graphicx} 
\usepackage{multirow, array}
\usepackage{float} 
\usepackage[english]{babel} 
\usepackage[dvipsnames]{xcolor}

\newtheorem{theorem}{Theorem}[section]
\newtheorem{definition}[theorem]{Definition}
\newtheorem{lemma}[theorem]{Lemma}
\newtheorem{proposition}[theorem]{Proposition}
\newtheorem{remark}[theorem]{Remark}

\newtheorem*{maintheorem}{Main Theorem}

\def\spannew{\operatorname{span}}

\begin{document}
\title{Homogeneous four-manifolds of neutral signature and Lie groups}
\author[Calvi\~no-Louzao, Garc\'ia-R\'io, V\'azquez-Lorenzo]{E. Calvi\~no-Louzao, E. Garc\'ia-R\'io, R. V\'azquez-Lorenzo}
\address{ECL: Conseller\'ia de Educaci\'on, Xunta de Galicia, 15771 Santiago de Compostela, Spain}
\email{estebcl@edu.xunta.gal}
\address{EGR: CITMAga, University of Santiago de Compostela, 15782 Santiago de Compostela, Spain}
\email{eduardo.garcia.rio@usc.es}
\address{RVL: IES de Ribadeo Dionisio Gamallo, 27700 Ribadeo,  Spain}
\email{ravazlor@edu.xunta.gal}

\begin{abstract}
We show that every four-dimensional homogeneous manifold of neutral signature is locally symmetric or locally isometric to a Lie group with a left-invariant metric, with exactly three families of exceptions.
Two of them have Lorentzian counterparts, namely a family of singular homogeneous plane waves and, up to homothety, a one-parameter family of non-reductive homogeneous spaces.
The third one consists of three spaces up to homothety and has no Lorentzian counterpart.
\end{abstract}
\maketitle

\section{Introduction}

Sekigawa~\cite{Sekigawa} proved that every three-dimensional homogeneous Riemannian manifold which is not locally symmetric is locally isometric to a Lie group with a left-invariant metric.
In dimension four the same alternative holds by a result of B\'erard-Bergery~\cite{B81}, which builds on the classification initiated by Ishihara~\cite{Ishihara}.
Consequently, many geometric questions on homogeneous Riemannian four-manifolds can be answered either by computations with metric Lie algebras or by inspection of the known list of symmetric spaces.

The analogous statement fails for indefinite metrics.
In Lorentzian signature it already fails in dimension three, where the exceptions are a family of singular homogeneous plane waves~\cite[Theorem~1.8]{Zeghib}.
In dimension four, the alternative holds for Lorentzian metrics up to exactly two families of exceptions~\cite[Main Theorem]{GGRV}.
They are the singular homogeneous plane waves, which depend on two parameters, and, up to homothety, a one-parameter family of non-reductive homogeneous spaces.

The aim of this paper is to settle the remaining four-dimensional case, i.e., that of metrics of neutral signature $(2,2)$.
This signature exhibits a new phenomenon.
The isotropy algebra of a homogeneous space may now be spanned by a nilpotent endomorphism whose kernel and image coincide with a totally null plane, i.e., a plane on which the inner product vanishes identically.
Such endomorphisms do not exist in Lorentzian signature, where there are no totally null planes, and they give rise to exceptions of a new kind.

\subsection{Main result}\label{se:main-results}
Throughout this paper, a pseudo-Riemannian metric of signature $(2,2)$ is called a \emph{neutral} metric, and a \emph{neutral Lie group} is a Lie group equipped with a left-invariant neutral metric.
A pseudo-Riemannian manifold $(M,g)$ is \emph{homogeneous} if its isometry group acts transitively on $M$, and \emph{locally homogeneous} if for any $p,q\in M$ there is a local isometry mapping $p$ to $q$.
Since $g$ and $-g$ are both neutral, we say that two manifolds $(M,g)$ and $(M',g')$ of neutral signature are \emph{locally homothetic} if $(M,g)$ is locally isometric to $(M',\lambda g')$ for some non-zero constant $\lambda$, which is allowed to be negative.
Let $\circ$ denote the symmetric product, $\alpha\circ\beta=\frac{1}{2}(\alpha\otimes\beta+\beta\otimes\alpha)$.
Our main result reads as follows.

\begin{maintheorem}
Let $(M,g)$ be a four-dimensional homogeneous manifold of neutral signature.
Then $(M,g)$ is locally symmetric or locally isometric to a neutral Lie group, unless it is locally isometric to one of the following spaces:
\begin{enumerate}
	\item[(a)] the half-space $x^+>0$ of $\mathbb{R}^4$, with coordinates $(x^+,x^-,x^1,x^2)$, endowed with the metric
	\[
	g_h=2dx^+\circ dx^-+\frac{h(x^1,x^2)}{(x^+)^2}\,dx^+\circ dx^++dx^1\circ dx^1-dx^2\circ dx^2,
	\]
	where either $h=a_1(x^1)^2-a_2(x^2)^2$ with $a_1\neq a_2$ and $\min\{a_1,a_2\}<-\frac14$, or $h=a\big((x^1)^2-(x^2)^2\big)\pm(x^1+x^2)^2$ with $a\leq-\frac14$;
	\item[(b)] the space $\mathbb{R}^4$, with coordinates $(x^1,x^2,y_1,y_2)$, endowed with a metric homothetic to one of
	\[
	\begin{array}{l}
	\hat g_0=2dx^1\circ dy_1+2dx^2\circ dy_2+2y_1\big(dx^1\circ dx^1+dx^2\circ dx^2\big)
	\\
	\noalign{\smallskip}
	\phantom{\hat g_0=}
	+2x^2dx^1\circ dx^2,
	\\
	\noalign{\medskip}
	\hat g_\pm=2dx^1\circ dy_1+2dx^2\circ dy_2+2y_1dx^1\circ dx^1+4y_2dx^1\circ dx^2
	\\
	\noalign{\smallskip}
	\phantom{\hat g_\pm=}
	-e^{-x^1}(x^1\pm y_1)\,dx^2\circ dx^2;
	\end{array}
	\]
	\item[(c)] the half-space $x^2>0$ of $\mathbb{R}^4$, which we denote by $\mathbb{R}^4_+$, with coordinates $(x^+,x^-,x^1,x^2)$ and a metric homothetic to
	\[
	g_\kappa=\frac{1}{(x^2)^2}\Big(2dx^+\circ dx^-+\big((x^1)^2+\kappa(x^2)^2\big)dx^+\circ dx^+-dx^1\circ dx^1+dx^2\circ dx^2\Big),
	\]
	where $\kappa\neq-1$.
\end{enumerate}
Moreover, none of the spaces in~(a),~(b) and~(c) is locally symmetric or locally isometric to a neutral Lie group.
\end{maintheorem}

In the Main Theorem, the family~(a) is stated up to local isometry, since it is invariant under homotheties (Section~\ref{se:proofs}), while~(b) and~(c) are stated up to homothety.
Each of the items~(a),~(b) and~(c) uses its own coordinates.
The Main Theorem is a local result, and it also holds for locally homogeneous manifolds (Section~\ref{se:preliminaries}).

Four-dimensional homogeneous pseudo-Riemannian manifolds with non-trivial isotropy were locally classified by Komrakov~\cite{Komrakov}, and the non-reductive ones whose transitive group is the full isometry group by Fels and Renner~\cite[Theorems~2.3--2.5]{FR} (see also~\cite{CFZ}).
Several of their geometric properties have been studied case by case from these classifications (see, for instance,~\cite{CZ-Tohoku,CZ-AG}, and~\cite{CZ-JLT} for neutral Lie groups).
Closer to the question considered here, Chaichi and Zaeim~\cite{CZ-MPAG} showed that a homogeneous four-manifold of neutral signature whose Ricci operator is non-degenerate, in the sense that different Jordan blocks correspond to different eigenvalues, is locally isometric to a neutral Lie group.
The Main Theorem settles the degenerate case, to which the spaces in~(a),~(b) and~(c) belong.
Indeed, a direct computation shows that their Ricci operator satisfies $(\operatorname{Ric}-\frac{\tau}{4}\operatorname{Id})^2=0$, where $\tau$ is the scalar curvature.
Moreover, the spaces in~(a) with $h=a_1(x^1)^2-a_2(x^2)^2$ and $a_1+a_2=0$ are Ricci-flat.
Hence, in contrast with the Riemannian case~\cite{Jensen} and as in Lorentzian signature~\cite[Section~1.1]{GGRV}, a homogeneous Einstein four-manifold of neutral signature need not be locally symmetric or locally isometric to a neutral Lie group.
This contrasts with the result of Derdzi\'nski~\cite{Derdzinski}, who showed that curvature-homogeneous Einstein four-manifolds whose curvature operator on bivectors is complex-diagonalizable are locally symmetric or locally isometric to a Lie group with a left-invariant metric.
Finally, Proposition~\ref{pr:plane-waves} determines the singular plane waves of neutral signature which are locally isometric to neutral Lie groups.
It plays the role of~\cite[Proposition~7.1]{GGRV} for homogeneous Lorentzian plane waves in dimension four.

\subsection{The exceptional spaces}\label{se:exceptional-intro}
The spaces in~(a) and~(c) are the neutral counterparts of the two families of exceptions in Lorentzian signature~\cite[Main Theorem]{GGRV}, while those in~(b) have no Lorentzian analogue.

The spaces in~(a) are \emph{singular homogeneous plane waves} of neutral signature (see Sections~\ref{se:plane-waves-prelim} and~\ref{se:ondas-planas-gl}).
They are the neutral analogues of the singular homogeneous plane waves of Blau and O'{}Loughlin~\cite[Section~2.4]{BO03} without transverse rotation, with a transverse metric of signature $(1,1)$.
In~(a), $h=\langle A_0\vec x,\vec x\rangle$, where $\vec x=(x^1,x^2)$, $\langle\vec x,\vec x\rangle=(x^1)^2-(x^2)^2$ and $A_0$ is a self-adjoint endomorphism of $(\mathbb{R}^2,\langle\cdot,\cdot\rangle)$.
Since the inner product is indefinite, $A_0$ need not be diagonalizable, unlike in the Lorentzian case.
The first formula for $h$ corresponds to $A_0$ diagonalizable with eigenvalues $a_1\neq a_2$, and the second one to $A_0$ not diagonalizable, with a double eigenvalue $a$ (Section~\ref{se:pw-statement}).
The threshold $-\frac14$ is the same as in Lorentzian signature, in dimensions three~\cite[Theorems~1.4 and~1.8]{Zeghib} and four~\cite[Main Theorem~(a)]{GGRV}.
It is strict for the first formula and not strict for the second one.
The reason is that a singular wave without transverse rotation is locally isometric to a neutral Lie group if and only if $A_0+\frac14\operatorname{Id}$ has a real square root (Lemma~\ref{le:pw-solutions} and Proposition~\ref{pr:plane-waves}).
If $\min\{a_1,a_2\}=-\frac14$, then $A_0+\frac14\operatorname{Id}$ is diagonalizable with eigenvalues $0$ and $|a_1-a_2|$, so it has a real square root.
If $A_0$ is not diagonalizable and $a=-\frac14$, then $A_0+\frac14\operatorname{Id}$ is non-zero and nilpotent, so it has none.

The three spaces in~(b) are the exceptions of a new kind.
Their isotropy algebra is spanned by a nilpotent endomorphism of the tangent space whose kernel and image coincide with a totally null plane.
These planes form a parallel distribution, spanned by $\partial_{y_1}$ and $\partial_{y_2}$, so the three spaces are Walker manifolds.
Indeed, $\hat g_0$ and $\hat g_\pm$ are written in Walker's canonical form (see~\cite{Walker} and~\cite[Section~5.3]{BGGNV}).
Each of them carries a single invariant metric up to homothety and local isometry (Lemma~\ref{le:N1-shears}).

Up to homothety and local isometry, the metrics $g_\kappa$, with $\kappa\in\mathbb{R}$, are the invariant neutral metrics on the space of type A3 with $\varepsilon=1$ in the list of non-reductive homogeneous spaces of Fels and Renner~\cite[Theorems~2.3 and~2.4]{FR} (Proposition~\ref{pr:gkappa-realization}).
The invariant Lorentzian metrics of this space which do not have constant sectional curvature are the non-reductive exceptions in~\cite[Main Theorem~(b)]{GGRV}.
The metrics $g_\kappa$ are conformal to locally symmetric plane waves, and $g_{-1}$, which is excluded in~(c), has constant sectional curvature.

\subsection{Strategy of the proof and organization}\label{se:strategy}
We do not use Komrakov's classification in the proof of the Main Theorem.
Instead, as in~\cite{GGRV}, we argue directly from the action of the isotropy algebra on $\mathfrak{g}$, so that all the pairs $(\mathfrak{g},\mathfrak{h})$ with the same isotropy algebra are treated at once.
The central tool is the notion of admissible complement (Definition~\ref{de:admissible}).
It is a complement $\tilde{\mathfrak m}$ of the isotropy algebra which is either a subalgebra or satisfies $[\tilde{\mathfrak m},\tilde{\mathfrak m}]\subset\mathfrak h$.
In the first case it yields a neutral Lie group, and in the second one it is automatically $\operatorname{ad}(\mathfrak h)$-invariant (Lemma~\ref{le: symmetric complement}), so it yields a locally symmetric space.
Our main step is Theorem~\ref{main:homogeneous} (Section~\ref{se:reduction}), which states that a four-dimensional homogeneous manifold of neutral signature is locally isometric to a neutral Lie group or to a locally symmetric space, or else it is locally homothetic to a regular or singular plane wave, to one of the three spaces in the Main Theorem~(b), or to some $g_\kappa$ with $\kappa\neq-1$.

The proof of Theorem~\ref{main:homogeneous} is organized according to the isotropy algebra $\mathfrak{h}\subset\mathfrak{so}(2,2)=\mathfrak{sl}(2,\mathbb{R})\oplus\mathfrak{sl}(2,\mathbb{R})$, and it has two parts.
In the first one (Section~\ref{se:criterion}), we show that the space is locally symmetric whenever some element of $\mathfrak{h}$ acts on the tangent space with eigenvalues which satisfy a simple condition (Proposition~\ref{pr:criterion}).
Up to conjugation and interchange of the two factors, only nine types of isotropy algebras are not covered by this criterion (Lemma~\ref{le:list}).

In the second part, these algebras are considered one by one, in four groups: those of dimension three (Section~\ref{se:dim-three}), the remaining ones which contain a hyperbolic element (Section~\ref{se:hyperbolic}), the elliptic ones (Section~\ref{se:elliptic}), and those consisting of nilpotent elements (Sections~\ref{se:null} and~\ref{se:N1}).
The first group is treated by means of the tensors which are invariant under the isotropy, and the second and third ones by means of the eigenspaces of the adjoint action of a suitable element of $\mathfrak{h}$.
These three groups only give rise to locally symmetric spaces and neutral Lie groups.
For isotropy of dimension three, some of these spaces are plane waves, which are locally isometric to neutral Lie groups by Proposition~\ref{pr:plane-waves}-(i).

The exceptions come from the fourth group, which consists of three isotropy algebras.
Two of them have Lorentzian counterparts, which are spanned by null rotations, and they give rise to the plane waves and to the metrics $g_\kappa$.
The third one is spanned by a two-step nilpotent endomorphism, and it gives rise to the three spaces in~(b).
It is analyzed by means of an abelian ideal of $\mathfrak{g}$ containing $\mathfrak{h}$, which reduces the existence of complementary subalgebras to the existence of suitable invariant planes in this ideal (Lemma~\ref{le:N1-criterion}).
The proof of Theorem~\ref{main:homogeneous} is completed in Section~\ref{se:proof-reduction}.

By Theorem~\ref{main:homogeneous}, it then remains to decide which of the plane waves, the spaces in~(b) and the metrics $g_\kappa$ with $\kappa\neq-1$ are locally symmetric or locally isometric to neutral Lie groups.
This is done in three steps, using that the right-invariant vector fields of a neutral Lie group are Killing vector fields which are linearly independent at every point and form a four-dimensional Lie algebra (Section~\ref{se:Lie}).
First, the plane waves which are neither locally symmetric nor locally isometric to neutral Lie groups are determined by means of their Lie algebra of Killing vector fields and of a matrix equation (Section~\ref{se:ondas-planas-gl}).
Second, the Lie algebra of Killing vector fields of the spaces in~(b) is shown to coincide with the Lie algebra of the corresponding pair.
As the isotropy algebra of this pair admits no complementary subalgebra, these spaces are not locally isometric to neutral Lie groups (Section~\ref{se:hat}).
Third, it is shown that no metric $g_\kappa$ with $\kappa\neq-1$ is locally isometric to a reductive homogeneous space (Section~\ref{se:gkappa-final}).
The proof of the Main Theorem is completed in Section~\ref{se:proofs}, where it is also shown that the exceptional spaces are different (Remark~\ref{re:different}).

We use several results and arguments of~\cite{GGRV} for the pairs whose isotropy acts as in the Lorentzian setting, for isotropy of dimension three, for the plane waves and for the metrics $g_\kappa$.
Lemma~\ref{le: symmetric complement} is stated with its proof in Section~\ref{se:Lie}.
Each of the other results is stated in full, without its proof, in the section where it is used.
The arguments adapted from~\cite{GGRV} are also indicated where they are used.

\section{Preliminaries}\label{se:preliminaries}
Let $(M,g)$ be a locally homogeneous four-manifold of neutral signature.
By the pseudo-Riemannian version of Singer's theorem~\cite[Section~3, Proposition~3.3]{Pecastaing}, every point $p$ admits a connected neighborhood $U$ whose Lie algebra $\mathfrak{g}$ of Killing vector fields acts transitively on $U$.
The subalgebra $\mathfrak{h}$ of the fields which vanish at $p$ acts faithfully on $T_pM\cong\mathfrak{g}/\mathfrak{h}$, and the germ of $(M,g)$ at $p$ is determined by $(\mathfrak{g},\mathfrak{h})$ and by the invariant inner product induced on $\mathfrak{g}/\mathfrak{h}$.
Now consider the simply connected Lie group $G$ with Lie algebra $\mathfrak{g}$ and its connected Lie subgroup $H$ with Lie algebra $\mathfrak{h}$.
As $\mathfrak{h}$ has codimension four, $H$ is closed in $G$~\cite[p.~614]{Mostow}, and $(M,g)$ is locally isometric to $G/H$ with a suitable $G$-invariant metric (see~\cite[Theorem~2.5]{Dumitrescu}).
Since the Main Theorem only concerns properties which are invariant under local isometries, it also holds for locally homogeneous four-manifolds of neutral signature.

From now on, $(M,g)$ denotes a connected homogeneous four-manifold of neutral signature, and $G$ a connected Lie subgroup of $\operatorname{Iso}(M,g)$ which acts transitively on $M$.
Thus $M=G/H$, with $H=G_o$ the stabilizer of a point $o\in M$, and $\pi\colon G\to G/H$ denotes the projection, so that $o=\pi(e)$.
Since $G/H$ is locally isometric to its covering $G/H_0$, where $H_0$ is the identity component of $H$, we may assume that $H$ is connected.
We denote by $\mathfrak{g}$ and $\mathfrak{h}$ the Lie algebras of $G$ and $H$.
Since an isometry of a connected pseudo-Rie\-mann\-ian manifold is determined by its value and its differential at one point, the isotropy representation of $H$ on $T_oM$ is faithful, and we regard $\mathfrak{h}$ as a subalgebra of $\mathfrak{so}(T_oM)\cong\mathfrak{so}(2,2)$.

The following two notions make sense whenever $\mathfrak{h}$ is a subalgebra of a Lie algebra $\mathfrak{g}$.
For $h\in\mathfrak{h}$, the endomorphism $\operatorname{ad}(h)$ of $\mathfrak{g}$ preserves $\mathfrak{h}$, since $\mathfrak{h}$ is a subalgebra, so it induces an endomorphism of $\mathfrak{g}/\mathfrak{h}$, which we call the \emph{isotropy action} of $h$.
By the Jacobi identity, the map $\mathfrak{h}\to\mathfrak{gl}(\mathfrak{g}/\mathfrak{h})$ which sends each element of $\mathfrak{h}$ to its isotropy action is a homomorphism of Lie algebras, which we call the \emph{isotropy representation} of $\mathfrak{h}$.
By the action of $\mathfrak{h}$ on $\mathfrak{g}/\mathfrak{h}$ we always mean this representation.
In the case of $G/H$, under the isomorphism $\mathfrak{g}/\mathfrak{h}\cong T_oM$ induced by $d\pi_e$, it is the differential of the isotropy representation of $H$ on $T_oM$, so it identifies $\mathfrak{h}$ with the subalgebra of $\mathfrak{so}(T_oM)$ considered above.

More generally, a \emph{pair} $(\mathfrak{g},\mathfrak{h})$ consists of a Lie algebra $\mathfrak{g}$ and a subalgebra $\mathfrak{h}$ of codimension four which acts faithfully on $\mathfrak{g}/\mathfrak{h}$ and leaves invariant some inner product of neutral signature.
Two pairs $(\mathfrak{g},\mathfrak{h})$ and $(\mathfrak{g}',\mathfrak{h}')$ are \emph{isomorphic} if some Lie algebra isomorphism $\mathfrak{g}\to\mathfrak{g}'$ maps $\mathfrak{h}$ onto $\mathfrak{h}'$.
A homogeneous space $G/H$ as above, endowed with a $G$-invariant neutral metric, is said to \emph{correspond} to the pair formed by the Lie algebras of $G$ and $H$.

Several homogeneous spaces will be identified by means of the following standard fact.

\begin{lemma}\label{le:identify}
Let $(\mathfrak{g},\mathfrak{h})$ be a pair with an invariant neutral inner product on $\mathfrak{g}/\mathfrak{h}$, and let $\psi$ be an injective homomorphism from $\mathfrak{g}$ into the Lie algebra of Killing vector fields of a four-dimensional pseudo-Riemannian manifold $(M',g')$.
Assume that the fields in $\psi(\mathfrak{h})$ vanish at some point $p\in M'$ and that the induced map $\mathfrak{g}/\mathfrak{h}\to T_pM'$ is a homothety.
Then every homogeneous space corresponding to $(\mathfrak{g},\mathfrak{h})$ with this inner product is locally homothetic to a neighborhood of $p$ in $(M',g')$.
\end{lemma}

\begin{proof}
Since the induced map is injective and $\dim M'=4$, the fields in $\psi(\mathfrak{g})$ span $T_pM'$, and those which vanish at $p$ are the fields in $\psi(\mathfrak{h})$.
Hence the local action generated by their flows is transitive near $p$, with isotropy algebra $\psi(\mathfrak{h})$ at $p$.
By~\cite[p.~614]{Mostow}, a neighborhood of $p$ is therefore locally isometric to a homogeneous space of the pair $(\psi(\mathfrak{g}),\psi(\mathfrak{h}))$, endowed with the invariant metric determined by $g'_p$.
The bracket of vector fields is opposite to that of the local group generated by their flows, but this plays no role, since $x\mapsto-x$ is an isomorphism between both brackets which preserves $\psi(\mathfrak{h})$ and the inner product.
Finally, $\psi$ is an isomorphism of pairs which is a homothety of the inner products, and a pair with an invariant inner product determines its homogeneous spaces up to local isometry~\cite[p.~34]{Komrakov}, so the result follows.
\end{proof}

\subsection{The algebra $\mathfrak{so}(2,2)$}\label{se:subalgebras}
We use the well-known isomorphism between $\mathfrak{so}(2,2)$ and $\mathfrak{sl}(2,\mathbb{R})\oplus\mathfrak{sl}(2,\mathbb{R})$, in the following form.
Let $\Omega$ be the standard symplectic form of $\mathbb{R}^2$.
The space $\mathbb{R}^2\otimes\mathbb{R}^2$ with the inner product determined by $\langle v\otimes w,v'\otimes w'\rangle=\Omega(v,v')\Omega(w,w')$ is a model of the inner product space $\mathbb{R}^{2,2}$ of neutral signature, and $\mathfrak{sl}(2,\mathbb{R})\oplus\mathfrak{sl}(2,\mathbb{R})$ acts on it by
\[
(A_1,A_2)\cdot(v\otimes w)=A_1v\otimes w+v\otimes A_2w .
\]
This action is faithful and skew-adjoint, so it identifies $\mathfrak{sl}(2,\mathbb{R})\oplus\mathfrak{sl}(2,\mathbb{R})$ with $\mathfrak{so}(2,2)$, since both have dimension six.
Thus every element of $\mathfrak{so}(2,2)$ is a pair $(A_1,A_2)$ of real $2\times2$ matrices with vanishing trace, and the bracket is computed componentwise.
For a subalgebra $\mathfrak{h}$ of $\mathfrak{so}(2,2)$ we denote by $\mathfrak{h}_1$ and $\mathfrak{h}_2$ its projections onto the two factors.

We fix the basis
\[
J=\left(\begin{smallmatrix}0&-1\\1&0\end{smallmatrix}\right),
\quad
H=\left(\begin{smallmatrix}1&0\\0&-1\end{smallmatrix}\right),
\quad
N=\left(\begin{smallmatrix}0&1\\0&0\end{smallmatrix}\right)
\]
of $\mathfrak{sl}(2,\mathbb{R})$, and we write $J_1=(J,0)$, $J_2=(0,J)$, and analogously $H_i$ and $N_i$.

We denote by $\mathfrak{n}=\spannew\{N\}$ and $\mathfrak{b}=\spannew\{H,N\}$ the subalgebras of $\mathfrak{sl}(2,\mathbb{R})$ formed by the strictly upper triangular and by the upper triangular matrices, respectively.
Let $N'$ be the transpose of $N$, so that $J=N'-N$ and $\{H,N,N'\}$ is a basis of $\mathfrak{sl}(2,\mathbb{R})$ with brackets
\[
[H,N]=2N,
\quad
[H,N']=-2N',
\quad
[N,N']=H .
\]

Throughout this paper, by the \emph{eigenvalues} of an endomorphism of a real vector space we mean the complex roots of its characteristic polynomial, repeated according to their multiplicity.

Since $\operatorname{tr}A=0$, a non-zero element $A$ of $\mathfrak{sl}(2,\mathbb{R})$ has characteristic polynomial $t^2+\det A$, so its eigenvalues are $\pm a$, where $a^2=-\det A$, and $A^2=-\det(A)\operatorname{Id}$.
We say that $A$ is \emph{elliptic} if $\det A>0$, so that $a$ is a non-zero imaginary number, \emph{hyperbolic} if $\det A<0$, so that $a$ is a non-zero real number, and \emph{nilpotent} if $\det A=0$, so that $a=0$ and $A^2=0$.

Let $\{\epsilon_1,\epsilon_2\}$ and $\{f_1,f_2\}$ be the standard bases of the two factors $\mathbb{R}^2$, with $\Omega(\epsilon_1,\epsilon_2)=\Omega(f_1,f_2)=1$.
Then $u_1=\epsilon_1\otimes f_1$, $u_2=\epsilon_1\otimes f_2$, $u_3=\epsilon_2\otimes f_1$ and $u_4=\epsilon_2\otimes f_2$ form a basis of $\mathbb{R}^{2,2}$ with non-zero products $\langle u_1,u_4\rangle=1$ and $\langle u_2,u_3\rangle=-1$.
In this basis the only non-zero values of $N_1$ and $N_2$ are
\[
N_1u_3=u_1,\ N_1u_4=u_2;\quad N_2u_2=u_1,\ N_2u_4=u_3,
\]
while $H_1+\lambda H_2$ is diagonal, with eigenvalues $\{1+\lambda,1-\lambda,-1+\lambda,-1-\lambda\}$ on $u_1$, $u_2$, $u_3$ and $u_4$, respectively.

A vector $x$ of $\mathbb{R}^{2,2}$ is \emph{null} if $x\neq0$ and $\langle x,x\rangle=0$, and \emph{non-null} if $\langle x,x\rangle\neq0$.
A subspace is \emph{totally null} if the inner product vanishes identically on it.
Such a subspace has dimension at most two, and the two-dimensional ones are called \emph{totally null planes}.
For instance, $u_1$ and $u_2$ are null, $u_2-u_3$ is non-null, since $\langle u_2-u_3,u_2-u_3\rangle=2$, and $\spannew\{u_1,u_2\}$ is a totally null plane.

The endomorphism $N_1$ satisfies $N_1^2=0$, and its kernel and its image coincide with the totally null plane $\spannew\{u_1,u_2\}$.
In contrast, $N_1+N_2$ is nilpotent with Jordan blocks of sizes $3$ and $1$, like the null rotations of $\mathfrak{so}(1,3)$.

Since $g$ and $-g$ are both neutral, the subalgebras of $\mathfrak{so}(2,2)$ are considered up to the action of the group of linear maps which preserve the inner product up to sign.
This group contains the maps $P\otimes Q$ with $P,Q\in GL(2,\mathbb{R})$ and $\det P\det Q=\pm1$, and the interchange of the two factors.
Hence, since the conjugation by $P$ does not change when $P$ is multiplied by a non-zero scalar, the two components of the elements of a subalgebra of $\mathfrak{sl}(2,\mathbb{R})\oplus\mathfrak{sl}(2,\mathbb{R})$ may be conjugated independently under $GL(2,\mathbb{R})$, and the two factors may be interchanged.
In the sequel, \emph{conjugation} in $\mathfrak{so}(2,2)$ always refers to the first of these two operations, and the interchange of the two factors is mentioned explicitly whenever it is used.

The eigenvalues of the elements of $\mathfrak{so}(2,2)$, and of their adjoint action, are determined by those of their two components.

\begin{lemma}\label{le:eigenvalues}
Let $x=(A_1,A_2)$ be an element of $\mathfrak{so}(2,2)$, and let $\pm a$ and $\pm b$ be the eigenvalues of $A_1$ and $A_2$, respectively.
Then
\begin{enumerate}
\item[(i)] the eigenvalues of $x$ on $\mathbb{R}^{2,2}$ are $\{a+b,a-b,-a+b,-a-b\}$, and
\item[(ii)] the eigenvalues of $\operatorname{ad}(x)$ on $\mathfrak{so}(2,2)$ are $\{0,0,2a,-2a,2b,-2b\}$.
\end{enumerate}
In particular, the eigenvalues of $x$ are $\{\alpha,-\alpha,\beta,-\beta\}$ with $\alpha=a+b$ and $\beta=a-b$, and those of $\operatorname{ad}(x)$ are $\{0,0,\pm(\alpha+\beta),\pm(\alpha-\beta)\}$.
\end{lemma}

\begin{proof}
Let $v_1\in\mathbb{C}^2$ be an eigenvector of $A_1$ for the eigenvalue $a$, and let $v_2$ be a vector such that $\{v_1,v_2\}$ is a basis of $\mathbb{C}^2$.
Since $\operatorname{tr}A_1=0$, one has $A_1v_2=-av_2+cv_1$ for some $c\in\mathbb{C}$.
Analogously, there is a basis $\{w_1,w_2\}$ of $\mathbb{C}^2$ with $A_2w_1=bw_1$ and $A_2w_2=-bw_2+dw_1$ for some $d\in\mathbb{C}$.
Hence the matrix of $x$ in the basis $\{v_1\otimes w_1,v_1\otimes w_2,v_2\otimes w_1,v_2\otimes w_2\}$ of $\mathbb{C}^2\otimes\mathbb{C}^2$ is upper triangular, with diagonal entries $a+b$, $a-b$, $-a+b$ and $-a-b$, which shows Assertion~(i).

Since the bracket of $\mathfrak{so}(2,2)=\mathfrak{sl}(2,\mathbb{R})\oplus\mathfrak{sl}(2,\mathbb{R})$ is computed componentwise, $\operatorname{ad}(x)$ acts as $\operatorname{ad}(A_1)$ on the first factor and as $\operatorname{ad}(A_2)$ on the second one.
Let $P$ be the complex matrix whose columns are $v_1$ and $v_2$, so that $P^{-1}A_1P=aH+cN$.
Since the conjugation by $P$ is an automorphism of the Lie algebra of complex $2\times2$ matrices with vanishing trace, $\operatorname{ad}(A_1)$ has the same eigenvalues as $\operatorname{ad}(A)$, where $A=aH+cN$.
A direct calculation shows that the matrix of $\operatorname{ad}(A)$ in the basis $\{N,H,N'\}$ is upper triangular, with diagonal entries $2a$, $0$ and $-2a$, so the eigenvalues of $\operatorname{ad}(A_1)$ are $\{2a,0,-2a\}$.
Analogously, those of $\operatorname{ad}(A_2)$ are $\{2b,0,-2b\}$, which shows Assertion~(ii).
\end{proof}

\subsection{Derivations and generalized eigenspaces}\label{se:derivations}
We collect some standard facts on generalized eigenspaces, which are used in Sections~\ref{se:criterion},~\ref{se:hyperbolic},~\ref{se:elliptic} and~\ref{se:N1}.

Let $D$ be an endomorphism of a finite-dimensional real vector space $V$, and let $V^{\mathbb{C}}=V\otimes\mathbb{C}$ be the complexification of $V$, on which $D$ acts by complex linear extension.
For $\lambda\in\mathbb{C}$, the \emph{generalized eigenspace} of $D$ for $\lambda$ is
\[
V^\lambda=\{x\in V^{\mathbb{C}}:(D-\lambda\operatorname{Id})^kx=0\ \text{for some}\ k\geq1\} .
\]
It is non-zero if and only if $\lambda$ is an eigenvalue of $D$, and $V^{\mathbb{C}}$ is the direct sum of the generalized eigenspaces of $D$.
If $D$ is diagonalizable over $\mathbb{C}$, then $V^\lambda$ is the eigenspace of $D$ for $\lambda$.

If $\lambda$ is real, then $V^\lambda$ is the complexification of the subspace $V^\lambda\cap V$ of $V$, which is also called the generalized eigenspace of $D$ for $\lambda$.

For a derivation of a Lie algebra, the generalized eigenspaces behave with respect to the bracket as the eigenspaces do.

\begin{lemma}\label{le:derivation}
Let $D$ be a derivation of a finite-dimensional real Lie algebra $\mathfrak{g}$.
Then $[\mathfrak{g}^\lambda,\mathfrak{g}^\mu]\subset\mathfrak{g}^{\lambda+\mu}$ for all $\lambda,\mu\in\mathbb{C}$.
Hence $[\mathfrak{g}^\lambda,\mathfrak{g}^\mu]=0$ if $\lambda+\mu$ is not an eigenvalue of $D$.
\end{lemma}

\begin{proof}
The bracket of $\mathfrak{g}$ extends to a complex bilinear bracket on $\mathfrak{g}^{\mathbb{C}}$, for which $D$ is a derivation.
Hence, by induction on $k$, for $x,y\in\mathfrak{g}^{\mathbb{C}}$ and $k\geq1$ one has
\[
(D-(\lambda+\mu)\operatorname{Id})^k[x,y]=\sum_{j=0}^k\tbinom{k}{j}\big[(D-\lambda\operatorname{Id})^jx,(D-\mu\operatorname{Id})^{k-j}y\big] .
\]
If $x\in\mathfrak{g}^\lambda$ and $y\in\mathfrak{g}^\mu$, then every term on the right-hand side vanishes for $k$ large enough, so $[x,y]\in\mathfrak{g}^{\lambda+\mu}$.
\end{proof}

\subsection{Invariant metrics and the Nomizu map}\label{se:Nomizu}
The $G$-invariant metrics on $G/H$ are given by the $\operatorname{ad}(\mathfrak{h})$-invariant inner products on $\mathfrak{g}/\mathfrak{h}\cong T_o(G/H)$.
Since invariance only involves the action of the isotropy on $\mathfrak{g}/\mathfrak{h}$, pairs whose isotropy algebras act in the same way have the same invariant metrics.
We always write these metrics in terms of the products $u^i\circ u^j$, where $\{u^1,\dots,u^4\}$ is the basis of $(\mathfrak{g}/\mathfrak{h})^*$ dual to the images of $u_1,\dots,u_4$, for a basis $\{e_i,u_1,\dots,u_4\}$ of $\mathfrak{g}$ with $\mathfrak{h}=\operatorname{span}\{e_i\}$.

The letters $u_1,\dots,u_4$ denote both the basis of $\mathbb{R}^{2,2}$ fixed in Section~\ref{se:subalgebras} and elements of $\mathfrak{g}$ as above.
Unless otherwise stated, the images of $u_1,\dots,u_4$ in $\mathfrak{g}/\mathfrak{h}\cong T_oM$ are identified with the basis of Section~\ref{se:subalgebras}, so that the isotropy acts on them by the formulas given there.

If $\mathfrak{g}=\mathfrak{h}\oplus\mathfrak{m}$ with $[\mathfrak{h},\mathfrak{m}]\subset\mathfrak{m}$, i.e., if this decomposition is \emph{reductive}, then $d\pi_e$ identifies $\mathfrak{m}$ with $T_o(G/H)$, the invariant metrics are the $\operatorname{ad}(\mathfrak{h})$-invariant inner products $\langle\cdot,\cdot\rangle$ on $\mathfrak{m}$, and the Levi-Civita connection is encoded by the \emph{Nomizu map} $\Lambda\colon\mathfrak g\to\mathfrak{so}(\mathfrak m)$~\cite[Chapter~X, Theorem~3.3]{KN}, given by
\begin{equation}\label{eq:Nomizu}
\Lambda(X)Y=\tfrac12[X,Y]_{\mathfrak m}+U(X,Y),\quad X,Y\in\mathfrak m,\qquad\Lambda(X)=\operatorname{ad}(X)|_{\mathfrak m},\quad X\in\mathfrak h,
\end{equation}
with $U\colon\mathfrak m\times\mathfrak m\to\mathfrak m$ the symmetric bilinear map such that $2\langle U(X,Y),Z\rangle=\langle[Z,X]_{\mathfrak m},Y\rangle+\langle X,[Z,Y]_{\mathfrak m}\rangle$ for all $Z\in\mathfrak m$.
If $T$ is a $G$-invariant tensor field and $X\in\mathfrak m$, then $(\nabla_XT)_o=\Lambda(X)\cdot T_{o}$, with $\Lambda(X)$ acting as a derivation.

Our curvature tensor is $R(X,Y)=\nabla_{[X,Y]}-[\nabla_X,\nabla_Y]$, and the Ricci tensor is $\rho(X,Y)=\operatorname{tr}\{Z\mapsto R(X,Z)Y\}$.
In terms of the Nomizu map, for $X,Y,Z,W\in\mathfrak m$ we have
\begin{equation}\label{eq:curv}
R(X,Y)=\Lambda([X,Y]_{\mathfrak m})+\operatorname{ad}([X,Y]_{\mathfrak h})|_{\mathfrak m}-[\Lambda(X),\Lambda(Y)],
\end{equation}
\begin{equation}\label{eq:nablaR}
(\nabla_XR)(Y,Z)W=[\Lambda(X),R(Y,Z)]W-R(\Lambda(X)Y,Z)W-R(Y,\Lambda(X)Z)W .
\end{equation}
For instance, if $[\mathfrak m,\mathfrak m]\subset\mathfrak h$, then $\Lambda$ vanishes on $\mathfrak m$, hence $\nabla R=0$ by~\eqref{eq:nablaR} and $G/H$ is locally symmetric.

Finally, recall that a Killing vector field $X$ on a connected pseudo-Riemannian manifold which vanishes at a point $p$ is determined by $(\nabla X)_p\in\mathfrak{so}(T_pM)$, and that this endomorphism annihilates $R_p$, $(\nabla R)_p$ and the value at $p$ of every tensor field which is invariant under local isometries.
We shall use this fact to bound the dimension of the Lie algebra of Killing vector fields of several spaces.
For $h\in\mathfrak{h}$, the one-parameter group of isometries $\exp(th)$ fixes $o$, so its infinitesimal generator $X$ is a Killing vector field which vanishes at $o$, and $(\nabla X)_o$ is the isotropy action of $h$.
Hence the isotropy algebra $\mathfrak{h}\subset\mathfrak{so}(T_oM)$ annihilates $R_o$, $(\nabla R)_o$ and the values at $o$ of the Ricci and Weyl tensors.

\subsection{Admissible complements}\label{se:Lie}
We now describe two kinds of complements of $\mathfrak{h}$ in $\mathfrak{g}$ which show that $(M,g)$ is locally isometric to a neutral Lie group or locally symmetric, respectively.
Neither of them is assumed to be $\operatorname{ad}(\mathfrak{h})$-invariant.

Suppose first that $\mathfrak{h}$ has a complementary subalgebra $\tilde{\mathfrak{m}}$, i.e., $\mathfrak{g}=\mathfrak{h}\oplus\tilde{\mathfrak{m}}$ as vector spaces, and let $\tilde M\subset G$ be the connected Lie subgroup with Lie algebra $\tilde{\mathfrak{m}}$.
The map $\Phi=\pi|_{\tilde M}$ intertwines the left translations of $\tilde M$ with the action of $\tilde M$ on $G/H$, and its differential $d\Phi_e=d\pi_e|_{\tilde{\mathfrak{m}}}$ is bijective, since $\ker d\pi_e=\mathfrak{h}$.
Therefore $\Phi^*g$ is a left-invariant neutral metric on $\tilde M$ for which $\Phi$ is a local isometry.
Since $G$ acts transitively on $G/H$ by isometries, every point of $G/H$ has a neighborhood isometric to a neighborhood of $o=\Phi(e)$, so $(G/H,g)$ is locally isometric to the neutral Lie group $(\tilde M,\Phi^*g)$.

Conversely, if $(M,g)$ is locally isometric to a neutral Lie group, then the right-invariant vector fields of this group are Killing vector fields which are linearly independent at every point, and they form a four-dimensional Lie algebra.
Hence, to show that $(M,g)$ is not locally isometric to a neutral Lie group, it suffices to carry out the following two steps:
\begin{enumerate}
\item[1.] to show that $\mathfrak{g}$ contains all the Killing vector fields, even those which are only defined on an open subset;
\item[2.] to show that $\mathfrak{h}$ has no complementary subalgebra in $\mathfrak{g}$.
\end{enumerate}

On the other hand, by~\cite[Lemma~2.2]{GGRV}, every complement $\tilde{\mathfrak m}$ of $\mathfrak h$ with $[\tilde{\mathfrak m},\tilde{\mathfrak m}]\subset\mathfrak h$ is necessarily $\operatorname{ad}(\mathfrak h)$-invariant.
It is stated there in Lorentzian signature, but its proof, which we reproduce, only uses that the action of $\mathfrak{h}$ on $\mathfrak{g}/\mathfrak{h}$ is faithful and preserves an inner product, so it does not depend on the signature.

	\begin{lemma}\label{le: symmetric complement}
		Let $\tilde{\mathfrak{m}}$ be a vector space complement of $\mathfrak{h}$ in $\mathfrak{g}$ with $[\tilde{\mathfrak{m}},\tilde{\mathfrak{m}}]\subset\mathfrak{h}$.
Then $\tilde{\mathfrak{m}}$ is $\operatorname{ad}(\mathfrak{h})$-invariant, so $\mathfrak{g}=\mathfrak{h}\oplus\tilde{\mathfrak{m}}$ is a reductive decomposition and $(M,g)$ is locally symmetric.
	\end{lemma}

	\begin{proof}
		For $h\in\mathfrak{h}$ and $x\in\tilde{\mathfrak{m}}$ write $[h,x]=\phi_h(x)+c_h(x)$, with $\phi_h(x)\in\tilde{\mathfrak{m}}$ and $c_h(x)\in\mathfrak{h}$.
Then $\phi_h$ is the isotropy action of $h$ on $\mathfrak{g}/\mathfrak{h}\cong\tilde{\mathfrak{m}}$.
It is skew-adjoint with respect to the inner product on $\tilde{\mathfrak{m}}$ induced by $g$, and it vanishes only if $h=0$.
		Since $[\tilde{\mathfrak{m}},\tilde{\mathfrak{m}}]\subset\mathfrak{h}$, the $\tilde{\mathfrak{m}}$-component of the Jacobi identity $[h,[x,y]]=[[h,x],y]+[x,[h,y]]$, for $x,y\in\tilde{\mathfrak{m}}$, reduces to $\phi_{c_h(x)}(y)=\phi_{c_h(y)}(x)$.
		Hence $\langle\phi_{c_h(x)}(y),z\rangle$ is symmetric in $x,y$ and skew-symmetric in $y,z$, so it vanishes for all $x,y,z\in\tilde{\mathfrak{m}}$.
Therefore $\phi_{c_h(x)}=0$ and $c_h(x)=0$, i.e., $[\mathfrak{h},\tilde{\mathfrak{m}}]\subset\tilde{\mathfrak{m}}$, and $(M,g)$ is locally symmetric by Section~\ref{se:Nomizu}.
	\end{proof}

\begin{definition}\label{de:admissible}\rm
A complement $\tilde{\mathfrak{m}}$ of $\mathfrak{h}$ in $\mathfrak{g}$ is \emph{admissible} if it is a subalgebra or satisfies $[\tilde{\mathfrak{m}},\tilde{\mathfrak{m}}]\subset\mathfrak{h}$.
In the second case we call it a \emph{symmetric complement}.
A pair $(\mathfrak{g},\mathfrak{h})$ is \emph{admissible} if $\mathfrak{h}$ has an admissible complement in $\mathfrak{g}$, and \emph{reductive} if $\mathfrak{h}$ has an $\operatorname{ad}(\mathfrak{h})$-invariant complement in $\mathfrak{g}$, which, since $H$ is connected, means that $G/H$ is a reductive homogeneous space.
\end{definition}

Both admissibility and reductivity depend on the pair $(\mathfrak{g},\mathfrak{h})$ alone, and not on the choice of the $G$-invariant metric, nor on its signature.
Moreover, by the proof of Lemma~\ref{le: symmetric complement}, its first assertion holds for every pair.
By the above, if the pair is admissible, then $(M,g)$ is locally isometric to a neutral Lie group or locally symmetric.
In particular, if $\dim\mathfrak{h}=0$, then $\mathfrak{g}$ is a complementary subalgebra of $\mathfrak{h}$, and $(M,g)$ is locally isometric to a neutral Lie group.
Hence we shall focus on the case $\dim\mathfrak{h}\geq1$.

\medskip
\noindent{\bf Use of the results of~\cite{GGRV}.}
Besides Lemma~\ref{le: symmetric complement}, we shall use five results of~\cite{GGRV} on the existence of admissible complements (Propositions~\ref{pr:boost},~\ref{pr:boost-null},~\ref{pr:rotation},~\ref{pr:null-reductive} and~\ref{pr:null-non-reductive}).
They concern pairs whose isotropy acts on $\mathfrak{g}/\mathfrak{h}$ exactly as in the Lorentzian setting.
This is the case of the subalgebras of $\mathfrak{so}(2,2)$ spanned by $H_1+H_2$, by $J_1+J_2$ and by $N_1+N_2$, which are conjugate under $GL(4,\mathbb{R})$ to those spanned by a boost, a spatial rotation and a null rotation of $\mathfrak{so}(1,3)$, respectively.
It is also the case of $\spannew\{H_1+H_2,N_1+N_2\}$, which is conjugate to the subalgebra spanned by a boost and a null rotation.

These results are stated in~\cite{GGRV} for pairs with an invariant Lorentzian inner product on $\mathfrak{g}/\mathfrak{h}$.
They also hold for the pairs considered here, since each of these four subalgebras of $\mathfrak{so}(2,2)$ is conjugate to a subalgebra of $\mathfrak{so}(1,3)$, so it also preserves a Lorentzian inner product on $\mathbb{R}^4$, and the conclusions of these results only depend on the pair $(\mathfrak{g},\mathfrak{h})$.

\subsection{Homogeneous plane waves of neutral signature}\label{se:plane-waves-prelim}
Let $\langle\cdot,\cdot\rangle$ be an inner product of signature $(1,1)$ on $\mathbb{R}^2$, let $I\subset\mathbb{R}$ be an open interval, and let $A(x^+)$, $x^+\in I$, be a smooth curve of self-adjoint endomorphisms of $(\mathbb{R}^2,\langle\cdot,\cdot\rangle)$.
On $I\times\mathbb{R}^3$, with coordinates $(x^+,x^-,\vec x)$, where $\vec x=(x^1,x^2)$, we consider the metric
\begin{equation}\label{eq:pw-metric}
g=2\,dx^+\circ dx^-+\langle A(x^+)\vec x,\vec x\rangle\,dx^+\circ dx^++\langle d\vec x,d\vec x\rangle ,
\end{equation}
which has neutral signature.
Write $\partial_\pm=\partial_{x^\pm}$ and $\partial_i=\partial_{x^i}$.
As in the Lorentzian setting, the null vector field $\partial_-$ is parallel and the curvature tensor is determined by $A(x^+)$, so we call $g$ a \emph{plane wave} of neutral signature.
Plane waves of neutral signature have already been considered in the literature, for instance as particular cases of the generalized pp-waves of arbitrary signature studied by Anderson, Leistner, Lischewski and Nurowski~\cite[Definition~5.1]{ALLN}.
Moreover, Kath and Lyko~\cite{KL} studied all the simply connected, indecomposable and non-semisimple pseudo-Riemannian symmetric spaces of signature $(2,2)$.
They obtained the list of these spaces~\cite[Proposition~4.1]{KL} from the classification scheme of Kath and Olbrich, and gave explicit models for them~\cite[Proposition~4.11]{KL}.
Those of types $X_1$, $X_2$ and $Y$ in their classification are plane waves~\eqref{eq:pw-metric} with constant $A$.

Let $F$ and $A_0$ be endomorphisms of $(\mathbb{R}^2,\langle\cdot,\cdot\rangle)$, where $F$ is skew-adjoint and $A_0$ is self-adjoint.
By analogy with the homogeneous plane waves of Lorentzian signature described by Blau and O'{}Loughlin~\cite[Section~2.4]{BO03}, we say that the plane wave~\eqref{eq:pw-metric} is \emph{regular} or \emph{singular} if the interval $I$ and the endomorphism $A(x^+)$ are
\[
\begin{array}{lll}
I=\mathbb{R},&A(x^+)=e^{x^+F}A_0e^{-x^+F}&\text{(regular)},
\\
\noalign{\smallskip}
I=(0,\infty),&A(x^+)=\tfrac{1}{(x^+)^2}e^{\log(x^+)F}A_0e^{-\log(x^+)F}&\text{(singular)} .
\end{array}
\]
In both cases we say that the wave is \emph{determined by} $(F,A_0)$, and that $F$ is its \emph{transverse rotation}.
Note that $A(x_0)=A_0$, where $x_0=0$ for regular waves and $x_0=1$ for singular ones, so that $A_0$ is the value of $A$ at the base point $x^+=x_0$ used below.
If $A_0$ is a multiple of the identity, then $A(x^+)$ does not depend on $F$, so we always take $F=0$ in this case, although the Killing vector fields below and Lemma~\ref{le:pw-pair} are also valid for every skew-adjoint endomorphism $F$.
We set $\varepsilon=0$ for regular waves and $\varepsilon=1$ for singular ones.
The spaces in the Main Theorem~(a) are singular waves with $F=0$, where $\langle\vec x,\vec x\rangle=(x^1)^2-(x^2)^2$ and $h=\langle A_0\vec x,\vec x\rangle$.

A direct computation shows that the curvature tensor of the metric~\eqref{eq:pw-metric} is determined by
\begin{equation}\label{eq:pw-curvature}
g(R(\partial_+,v)\partial_+,v')=-\langle A(x^+)v,v'\rangle,\qquad v,v'\in\spannew\{\partial_1,\partial_2\}.
\end{equation}
Hence the Ricci tensor of the metric~\eqref{eq:pw-metric} is $\rho=-\operatorname{tr}A(x^+)\,dx^+\circ dx^+$, and a regular or singular wave is locally conformally flat if and only if $A_0$ is a multiple of the identity.
Moreover, for $F=0$ the curvature tensor satisfies
\begin{equation}\label{eq:pw-nablaR}
\nabla R=0\ \ \text{(regular)},\qquad \nabla R=-\tfrac{2}{x^+}\,dx^+\otimes R\ \ \text{(singular)} .
\end{equation}
Hence the regular waves with $F=0$ are locally symmetric, like the Cahen--Wallach spaces~\cite{Cahen-Wallach}, while the singular waves with $F=0$ and $A_0\neq0$ are not.

In particular, the regular wave determined by $F=0$ and $A_0=a\operatorname{Id}$, with $a\neq0$, is locally symmetric and locally conformally flat.
The change of coordinates $x^+=c\,y^+$, $x^-=c^{-1}y^-$, with $c=|a|^{-1/2}$, shows that it is isometric to the regular wave with $A_0=\operatorname{Id}$ if $a>0$, and with $A_0=-\operatorname{Id}$ if $a<0$.
After interchanging $x^1$ and $x^2$, these two waves are the symmetric spaces $X_1(1,-1,1)$ and $X_1(-1,1,1)$ of~\cite[Proposition~4.11]{KL}, respectively.
Maeta~\cite{Maeta} showed that, among the indecomposable symmetric spaces of signature $(2,2)$ whose transvection group is solvable and not nilpotent, these two spaces are the only ones which admit compact quotients by discrete groups of isometries.
Kath and Lyko showed that they are the only indecomposable non-semisimple symmetric spaces of signature $(2,2)$ with this property~\cite[Theorem~1.1]{KL}.
Moreover, $X_1(1,-1,1)$ is the hyperbolic oscillator group endowed with a bi-invariant metric~\cite[Remark~4.8]{KL}, in accordance with Proposition~\ref{pr:plane-waves}-(i).

The following Killing vector fields, which are those of~\cite[Section~7.1]{GGRV} with the Euclidean inner product replaced by $\langle\cdot,\cdot\rangle$, show that these plane waves are homogeneous.
Let $\mathcal S$ be the space, of dimension four, of solutions $\varphi\colon I\to\mathbb R^2$ of $\varphi''=A(x^+)\varphi$, where the prime denotes the derivative with respect to $x^+$.
Then $\partial_-$ and the fields
\[
X_\varphi=\textstyle\sum_i\varphi^i(x^+)\,\partial_i-\langle\varphi'(x^+),\vec x\rangle\,\partial_-,\qquad\varphi\in\mathcal S,
\]
are Killing, as a direct computation shows.
Moreover, the definition of $A(x^+)$ yields $A(x^++t)=e^{tF}A(x^+)e^{-tF}$ in the regular case and $A(e^tx^+)=e^{-2t}e^{tF}A(x^+)e^{-tF}$ in the singular case.
As $e^{tF}$ is an isometry of $\langle\cdot,\cdot\rangle$, it follows that $(x^+,x^-,\vec x)\mapsto(x^++t,x^-,e^{tF}\vec x)$ in the regular case, and $(x^+,x^-,\vec x)\mapsto(e^tx^+,e^{-t}x^-,e^{tF}\vec x)$ in the singular case, are one-parameter groups of isometries, so their infinitesimal generator
\[
\xi=\partial_++\textstyle\sum_i(F\vec x)^i\,\partial_i\ \ \text{(regular)},\qquad
\xi=x^+\partial_+-x^-\partial_-+\textstyle\sum_i(F\vec x)^i\,\partial_i\ \ \text{(singular)}
\]
is a Killing vector field.
These fields satisfy
\begin{equation}\label{eq:pw-brackets}
[X_\varphi,X_\psi]=\operatorname{Wr}(\varphi,\psi)\,\partial_-,\quad
[\partial_-,X_\varphi]=0,\quad
[\xi,X_\varphi]=X_{D\varphi},\quad
[\xi,\partial_-]=\varepsilon\,\partial_-,
\end{equation}
where the Wronskian $\operatorname{Wr}(\varphi,\psi)=\langle\psi,\varphi'\rangle-\langle\varphi,\psi'\rangle$ is a symplectic form on $\mathcal S$, and where $D\varphi=\varphi'-F\varphi$ in the regular case and $D\varphi=x^+\varphi'-F\varphi$ in the singular case.
In particular, $D$ maps $\mathcal S$ into itself.
Thus $\partial_-$ and the fields $X_\varphi$ span a five-dimensional Heisenberg algebra $\mathfrak{heis}$ with center $\mathbb R\partial_-$, which is an ideal of the six-dimensional Lie algebra $\mathfrak k=\mathfrak{heis}\oplus\mathbb R\xi$ of Killing vector fields.
The flows of all these fields can be written explicitly, so they are complete, and, as $\varphi\mapsto\varphi(x^+)$ maps $\mathcal S$ onto $\mathbb{R}^2$ for each $x^+\in I$, they span every tangent space.
Hence regular and singular plane waves are homogeneous.

We now describe the pair formed by $\mathfrak{k}$ and its isotropy algebra at a point.
It is used in Sections~\ref{se:null} and~\ref{se:N1} to recognize the homogeneous spaces corresponding to some pairs as plane waves, and in Section~\ref{se:ondas-planas-gl} to study which plane waves are locally isometric to neutral Lie groups.
At the point $p$ with $x^+=x_0$, $x^-=0$ and $\vec x=0$, the fields $\partial_-$, $\xi$ and $X_\varphi$ take the values $\partial_-$, $\partial_+$ and $\sum_i\varphi^i(x_0)\partial_i$, respectively, so the isotropy algebra of $\mathfrak k$ at $p$ is $\mathfrak k_p=\{X_\varphi:\varphi(x_0)=0\}$.
As the map $\mathcal S\to\mathbb R^2\times\mathbb R^2$, $\varphi\mapsto(\varphi(x_0),\varphi'(x_0))$, is an isomorphism, we may define, for $v,w\in\mathbb{R}^2$, the fields
\[
\begin{array}{l}
E_w=X_\varphi\ \ \text{with}\ \ (\varphi(x_0),\varphi'(x_0))=(0,w),
\\
\noalign{\smallskip}
U_v=X_\varphi\ \ \text{with}\ \ (\varphi(x_0),\varphi'(x_0))=(v,\varepsilon v-Fv) .
\end{array}
\]

\begin{lemma}\label{le:pw-pair}
Let $(M,g)$ be the regular or singular plane wave determined by $(F,A_0)$, and let $E_w$ and $U_v$ be the fields defined above.
Then $\mathfrak{k}_p=\{E_w:w\in\mathbb{R}^2\}$ and $\mathfrak{k}=\mathfrak{k}_p\oplus\mathfrak{m}$, where $\mathfrak{m}=\spannew\{\partial_-,\xi\}\oplus\{U_v:v\in\mathbb{R}^2\}$, and the non-zero brackets of these fields are determined by
\begin{equation}\label{eq:pw-pair}
\begin{array}{lll}
[E_w,U_v]=\langle v,w\rangle\,\partial_-,
&
[U_v,U_{v'}]=2\langle v,Fv'\rangle\,\partial_-,
&
[\xi,\partial_-]=\varepsilon\,\partial_-,
\\
\noalign{\smallskip}
[\xi,E_w]=U_w,
&
\multicolumn{2}{l}{[\xi,U_v]=U_{(\varepsilon\operatorname{Id}-2F)v}+E_{(A_0+\varepsilon F-F^2)v} .}
\end{array}
\end{equation}
Moreover, the values of $\partial_-$, $\xi$ and $U_v$ at $p$ are $\partial_-$, $\partial_+$ and $\sum_iv^i\partial_i$, so the inner product induced by $g_p$ on $\mathfrak{m}\cong\mathfrak{k}/\mathfrak{k}_p$ has non-zero products $\langle\partial_-,\xi\rangle=1$ and $\langle U_v,U_{v'}\rangle=\langle v,v'\rangle$.
\end{lemma}

\begin{proof}
Under the isomorphism $\varphi\mapsto(\varphi(x_0),\varphi'(x_0))$, the Wronskian is given by $\operatorname{Wr}\big((v,w),(v',w')\big)=\langle v',w\rangle-\langle v,w'\rangle$.
Moreover, the operator $D$ corresponds to $D(v,w)=(w-Fv,\varepsilon w+A_0v-Fw)$, since $\varphi''(x_0)=A_0\varphi(x_0)$.
Now the brackets follow from~\eqref{eq:pw-brackets} by a direct computation, using that $F$ is skew-adjoint.
Finally, the values at $p$ follow from the description of $\mathfrak{k}_p$ above.
\end{proof}

By Lemma~\ref{le:pw-pair}, the pair $(\mathfrak{k},\mathfrak{k}_p)$ is reductive, and it is determined by~\eqref{eq:pw-pair}.
Conversely, by Lemma~\ref{le:identify}, a homogeneous space whose pair is $(\mathfrak{k},\mathfrak{k}_p)$, or $(\mathfrak{l},\mathfrak{l}\cap\mathfrak{k}_p)$ for a subalgebra $\mathfrak{l}$ of $\mathfrak{k}$ whose fields span $T_pM$, with a multiple of the inner product induced by $g_p$, is locally homothetic to the plane wave determined by $(F,A_0)$.

\subsection{The reduction theorem}\label{se:reduction}
We can now state the reduction theorem, which is the main step towards the Main Theorem.

\begin{theorem}\label{main:homogeneous}
Let $(M,g)$ be a four-dimensional homogeneous manifold of neutral signature.
Then $(M,g)$ is locally isometric to a neutral Lie group or to a locally symmetric space, or it is locally homothetic to one of the following spaces:
\begin{enumerate}
\item[(i)] a regular or singular plane wave, determined by arbitrary $F$ and $A_0$;
\item[(ii)] one of the spaces $(\mathbb{R}^4,\hat g_0)$, $(\mathbb{R}^4,\hat g_+)$ and $(\mathbb{R}^4,\hat g_-)$;
\item[(iii)] $(\mathbb{R}^4_+,g_\kappa)$ with $\kappa\neq-1$.
\end{enumerate}
Here $\hat g_0$, $\hat g_\pm$ and $g_\kappa$ are the metrics in the Main Theorem.
\end{theorem}

The proof of Theorem~\ref{main:homogeneous} occupies Sections~\ref{se:criterion}--\ref{se:N1}.
It is organized according to the isotropy algebra, and its outcome is summarized in Table~\ref{ta:summary}.
There, ``Lie group'' means that $(M,g)$ is locally isometric to a neutral Lie group, ``symmetric'' means that it is locally symmetric, and ``plane wave'', ``$g_\kappa$'' and ``$\hat g_0$, $\hat g_\pm$'' mean that $(M,g)$ is locally homothetic to a space of the corresponding kind.
The plane waves which are neither locally symmetric nor locally isometric to neutral Lie groups are determined in Section~\ref{se:ondas-planas-gl}.

\begin{table}[H]
\centering
\footnotesize
\renewcommand{\arraystretch}{1.25}
\setlength{\tabcolsep}{5pt}
\begin{tabular}{@{}rlll@{}}
\hline
\multicolumn{2}{@{}l}{Isotropy on $\mathfrak{g}/\mathfrak{h}$} & Outcome & Reference\\
\hline
\multicolumn{2}{@{}l}{$\mathfrak{h}=0$} & Lie group & Sect.~\ref{se:Lie}\\
\multicolumn{2}{@{}l}{eigenvalue condition for some element} & symmetric & Prop.~\ref{pr:criterion}\\
\hline
\multicolumn{4}{@{}l}{\it Isotropy of dimension three}\\
(i) & stabilizer of a non-null vector & symmetric & Prop.~\ref{pr:stabilizer}\\
(ii) & $\spannew\{H_1+\lambda H_2,N_1,N_2\}$, $\lambda\in\{-3,1,3\}$ & constant sectional curvature & Prop.~\ref{pr:mixed-three}\\
 & $\spannew\{H_1+\lambda H_2,N_1,N_2\}$, $\lambda=-1$ & symmetric or plane wave & Prop.~\ref{pr:mixed-three}\\
\hline
\multicolumn{4}{@{}l}{\it Isotropy containing a hyperbolic element, of dimension at most two}\\
(iii) & $\spannew\{H_1+H_2\}$ & Lie group & Prop.~\ref{pr:boost}$^*$\\
 & $\spannew\{H_1+3H_2\}$ & Lie group & Prop.~\ref{pr:double-boost}\\
(iv) & $\spannew\{H_1+H_2,N_1+N_2\}$ & Lie group & Prop.~\ref{pr:boost-null}$^*$\\
(v) & $\spannew\{H_1+\lambda H_2,N_1\}$, $\lambda\in\{1,3,\frac13\}$ & Lie group & Prop.~\ref{pr:mixed}\\
\hline
\multicolumn{4}{@{}l}{\it Elliptic isotropy}\\
(vi) & $\spannew\{J_1+J_2\}$ & Lie group or symmetric & Props.~\ref{pr:rotation}$^*$,~\ref{pr:rotation-exceptional}\\
 & $\spannew\{J_1+3J_2\}$ & Lie group & Prop.~\ref{pr:double-rotation}\\
\hline
\multicolumn{4}{@{}l}{\it Nilpotent isotropy}\\
(vii) & $\spannew\{N_1+N_2\}$, reductive & Lie group or plane wave & Props.~\ref{pr:null-reductive}$^*$,~\ref{pr:null-family}\\
 & $\spannew\{N_1+N_2\}$, non-reductive & Lie group, symmetric or $g_\kappa$ & Props.~\ref{pr:null-non-reductive}$^*$,~\ref{pr:gkappa-realization}\\
(viii) & $\spannew\{N_1,N_2\}$, reductive & plane wave & Prop.~\ref{pr: two null admissible}\\
 & $\spannew\{N_1,N_2\}$, non-reductive & Lie group & Prop.~\ref{pr: two null admissible non-reductive}\\
(ix) & $\spannew\{N_1\}$, reductive & \begin{tabular}[t]{@{}l@{}}Lie group, symmetric,\\plane wave, $\hat g_0$, $\hat g_\pm$\end{tabular} & Props.~\ref{pr:N1-classification},~\ref{pr:N1-geometry}\\
 & $\spannew\{N_1\}$, non-reductive & Lie group & Prop.~\ref{pr:N1-non-reductive}\\
\hline
\end{tabular}
\medskip
\caption{Four-dimensional homogeneous manifolds of neutral signature by isotropy type.
The labels~(i)--(ix) are those of Lemma~\ref{le:list}, and an asterisk marks the results which are proved in~\cite{GGRV}.}\label{ta:summary}
\end{table}

\section{The eigenvalue criterion and the list of isotropy algebras}\label{se:criterion}
In this section we begin the proof of Theorem~\ref{main:homogeneous}.
First we show that $(M,g)$ is locally symmetric whenever some element of the isotropy algebra satisfies a condition on its eigenvalues (Proposition~\ref{pr:criterion}).
Then we determine the isotropy algebras which are not covered by this result (Lemma~\ref{le:list}).

\subsection{The eigenvalue criterion}\label{se:eigenvalue-criterion}
Let $(\mathfrak{g},\mathfrak{h})$ be a pair and let $h\in\mathfrak{h}$.
Recall that the isotropy action of $h$ is the endomorphism of $\mathfrak{g}/\mathfrak{h}$ induced by $\operatorname{ad}(h)$ (Section~\ref{se:preliminaries}).
It is an element of $\mathfrak{so}(\mathfrak{g}/\mathfrak{h})\cong\mathfrak{so}(2,2)$, so its eigenvalues are of the form $\{\alpha,-\alpha,\beta,-\beta\}$ by Lemma~\ref{le:eigenvalues}.

\begin{definition}\label{de:eigenvalue-condition}\rm
An element of $\mathfrak{so}(2,2)$ with eigenvalues $\{\alpha,-\alpha,\beta,-\beta\}$ is said to satisfy the \emph{eigenvalue condition} if
\[
\alpha\neq0,
\quad
\beta\neq0,
\quad
\alpha\neq\pm2\beta,
\quad
\beta\neq\pm2\alpha,
\]
i.e., if $0$ is not an eigenvalue and no eigenvalue is twice another eigenvalue.
\end{definition}

An element $h$ of $\mathfrak{h}$ is said to satisfy the eigenvalue condition if its isotropy action does.

The eigenvalue condition will be used in the following equivalent form.

\begin{lemma}\label{le:sums}
Let $\Sigma=\{\alpha,-\alpha,\beta,-\beta\}$ be the set of eigenvalues of an element $x$ of $\mathfrak{so}(2,2)$.
Then $x$ satisfies the eigenvalue condition if and only if no element of $\Sigma$ is the sum of two elements of $\Sigma$, which may coincide.
\end{lemma}

\begin{proof}
The sums of two elements of $\Sigma$ are $0$, $\pm2\alpha$, $\pm2\beta$, $\pm(\alpha+\beta)$ and $\pm(\alpha-\beta)$.
Comparing them with the elements of $\Sigma$, we see that some sum of two elements of $\Sigma$ belongs to $\Sigma$ if and only if $\alpha=0$, $\beta=0$, $\alpha=\pm2\beta$ or $\beta=\pm2\alpha$.
\end{proof}

\begin{proposition}\label{pr:criterion}
Let $(\mathfrak{g},\mathfrak{h})$ be a pair such that some element of $\mathfrak{h}$ satisfies the eigenvalue condition.
Then $\mathfrak{h}$ has a symmetric complement in $\mathfrak{g}$, so the corresponding homogeneous spaces are locally symmetric.
\end{proposition}

\begin{proof}
Let $h\in\mathfrak{h}$ be such an element, let $D=\operatorname{ad}(h)$, which is a derivation of $\mathfrak{g}$ preserving $\mathfrak{h}$, and let $\bar D$ be the isotropy action of $h$.
Let $\Sigma=\{\alpha,-\alpha,\beta,-\beta\}$ be the set of eigenvalues of $\bar D$.
Let $\pi\colon\mathfrak{g}^{\mathbb{C}}\to(\mathfrak{g}/\mathfrak{h})^{\mathbb{C}}$ be the projection, so that $\pi\circ D=\bar D\circ\pi$, and let $\mathfrak{g}^\lambda\subset\mathfrak{g}^{\mathbb{C}}$ be the generalized eigenspace of $D$ for $\lambda\in\mathbb{C}$ (Section~\ref{se:derivations}).
We proceed in four steps.

\subsubsection*{Step 1: the eigenvalues of $D$ on $\mathfrak{h}$ do not belong to $\Sigma$}
Let $\sigma\colon\mathfrak{h}\to\mathfrak{so}(\mathfrak{g}/\mathfrak{h})$ be the isotropy representation (Section~\ref{se:preliminaries}), so that $\sigma(h)=\bar D$.
It is injective, since the action of $\mathfrak{h}$ on $\mathfrak{g}/\mathfrak{h}$ is faithful.
For $h'\in\mathfrak{h}$ one has $\sigma(Dh')=\sigma([h,h'])=[\sigma(h),\sigma(h')]$.
Hence $\sigma$ identifies $\mathfrak{h}$ with a subspace of $\mathfrak{so}(\mathfrak{g}/\mathfrak{h})$ which is invariant under $\operatorname{ad}(\sigma(h))$, and $D|_{\mathfrak{h}}$ with the restriction of $\operatorname{ad}(\sigma(h))$ to this subspace.

Therefore the eigenvalues of $D|_{\mathfrak{h}}$ are eigenvalues of $\operatorname{ad}(\sigma(h))$ on $\mathfrak{so}(\mathfrak{g}/\mathfrak{h})$, so they belong to $\{0,\pm(\alpha+\beta),\pm(\alpha-\beta)\}$ by Lemma~\ref{le:eigenvalues}.
All the elements of this set are sums of two elements of $\Sigma$, so none of them belongs to $\Sigma$ by Lemma~\ref{le:sums}.

\subsubsection*{Step 2: a complement of $\mathfrak{h}^{\mathbb{C}}$}
Let $\mathfrak{m}^{\mathbb{C}}$ be the sum of the generalized eigenspaces $\mathfrak{g}^\lambda$ of $D$ with $\lambda\in\Sigma$, and let $\mathfrak{l}$ be the sum of those with $\lambda\notin\Sigma$, so that $\mathfrak{g}^{\mathbb{C}}=\mathfrak{l}\oplus\mathfrak{m}^{\mathbb{C}}$.
Since $\pi\circ D=\bar D\circ\pi$, the projection $\pi$ maps $\mathfrak{g}^\lambda$ into the generalized eigenspace of $\bar D$ for $\lambda$, which is zero if $\lambda\notin\Sigma$.
Hence $\mathfrak{g}^\lambda\subset\ker\pi=\mathfrak{h}^{\mathbb{C}}$ for $\lambda\notin\Sigma$, and thus $\mathfrak{l}\subset\mathfrak{h}^{\mathbb{C}}$.

On the other hand, $\mathfrak{h}^{\mathbb{C}}$ is the direct sum of the generalized eigenspaces of $D|_{\mathfrak{h}}$, i.e., of the subspaces $\mathfrak{g}^\lambda\cap\mathfrak{h}^{\mathbb{C}}$, where $\lambda$ runs over the eigenvalues of $D|_{\mathfrak{h}}$.
By Step~1 none of these eigenvalues belongs to $\Sigma$, so $\mathfrak{h}^{\mathbb{C}}\subset\mathfrak{l}$.
Hence $\mathfrak{l}=\mathfrak{h}^{\mathbb{C}}$ and $\mathfrak{g}^{\mathbb{C}}=\mathfrak{h}^{\mathbb{C}}\oplus\mathfrak{m}^{\mathbb{C}}$.

\subsubsection*{Step 3: a real complement of $\mathfrak{h}$}
Since $D$ is a real endomorphism, the complex conjugation of $\mathfrak{g}^{\mathbb{C}}$ maps $\mathfrak{g}^\lambda$ onto $\mathfrak{g}^{\bar\lambda}$ for every $\lambda\in\mathbb{C}$.
Moreover, $\Sigma$ is invariant under conjugation, since it is the set of roots of a real polynomial.
Hence $\mathfrak{m}^{\mathbb{C}}$ is invariant under conjugation, so it is the complexification of the real subspace $\mathfrak{m}=\mathfrak{m}^{\mathbb{C}}\cap\mathfrak{g}$, and Step~2 gives $\mathfrak{g}=\mathfrak{h}\oplus\mathfrak{m}$.

\subsubsection*{Step 4: the brackets of $\mathfrak{m}$}
Let $\lambda,\mu\in\Sigma$.
By Lemma~\ref{le:derivation}, $[\mathfrak{g}^\lambda,\mathfrak{g}^\mu]\subset\mathfrak{g}^{\lambda+\mu}$, and $\lambda+\mu\notin\Sigma$ by Lemma~\ref{le:sums}, so that $\mathfrak{g}^{\lambda+\mu}\subset\mathfrak{l}=\mathfrak{h}^{\mathbb{C}}$.
Thus $[\mathfrak{m}^{\mathbb{C}},\mathfrak{m}^{\mathbb{C}}]\subset\mathfrak{h}^{\mathbb{C}}$, and therefore $[\mathfrak{m},\mathfrak{m}]\subset\mathfrak{h}$.
Hence $\mathfrak{m}$ is a symmetric complement of $\mathfrak{h}$, and the result follows from Lemma~\ref{le: symmetric complement}.
\end{proof}

Note that Proposition~\ref{pr:criterion} does not require $\operatorname{ad}(h)$ to be diagonalizable, which is why generalized eigenspaces are used in its proof.
Nor is the pair assumed to be reductive.
In fact, every pair with an element which satisfies the eigenvalue condition is reductive, since the symmetric complement given by Proposition~\ref{pr:criterion} is $\operatorname{ad}(\mathfrak{h})$-invariant by Lemma~\ref{le: symmetric complement}.

\subsection{Elementary facts on $\mathfrak{sl}(2,\mathbb{R})$}\label{se:sl2}
By Proposition~\ref{pr:criterion}, it only remains to consider the isotropy algebras none of whose elements satisfies the eigenvalue condition.
In order to determine them we need the following elementary facts on the elements, the subalgebras and the automorphisms of $\mathfrak{sl}(2,\mathbb{R})$.
Recall that $\mathfrak{n}=\spannew\{N\}$ and $\mathfrak{b}=\spannew\{H,N\}$, and that elliptic, hyperbolic and nilpotent elements are defined in Section~\ref{se:subalgebras}.

\begin{lemma}\label{le:sl2}
The following assertions hold for the Lie algebra $\mathfrak{sl}(2,\mathbb{R})$:
\begin{enumerate}
\item[(i)] Every elliptic, hyperbolic or nilpotent element is conjugate under $GL(2,\mathbb{R})$ to a non-zero multiple of $J$, of $H$ or of $N$, respectively.
Moreover, $J$ is conjugate to $-J$, $H$ is conjugate to $-H$, and $N$ is conjugate to all its non-zero multiples.
\item[(ii)] If $\mathfrak{s}$ is a subalgebra such that $[N,x]\in\mathfrak{n}$ for all $x\in\mathfrak{s}$, then $\mathfrak{s}\subset\mathfrak{b}$.
\item[(iii)] Every two-dimensional subalgebra is conjugate to $\mathfrak{b}$, and $\mathfrak{b}$ is the only two-dimensional subalgebra which contains $N$.
\item[(iv)] Every automorphism is the conjugation by an element of $GL(2,\mathbb{R})$.
\end{enumerate}
\end{lemma}

\begin{proof}
These facts are well known, so we only sketch their proofs.
Assertion~(i) follows from the real Jordan form, together with the fact that the conjugations by $\operatorname{diag}[1,-1]$, by $J$ and by $\operatorname{diag}[c,1]$ map $J$ to $-J$, $H$ to $-H$ and $N$ to $cN$, respectively.
Assertion~(ii) follows from the identity $[N,sH+tN+rN']=-2sN+rH$, where $N'$ is the transpose of $N$.

For~(iii), note that the elements which commute with a non-zero element $A$ are the multiples of $A$, as one checks directly for $H$, $N$ and $J$, which suffices by~(i).
Hence a two-dimensional subalgebra $\mathfrak{s}$ is not abelian, so $[\mathfrak{s},\mathfrak{s}]$ is spanned by some $n\neq0$, and $[h,n]=cn$ for some $c\neq0$ if $h\in\mathfrak{s}$ is not a multiple of $n$.
Then $c\operatorname{tr}(n^2)=\operatorname{tr}(n[h,n])=0$, and $n$ is nilpotent, since $n^2=-\det(n)\operatorname{Id}$.
If $[\mathfrak{s},\mathfrak{s}]=\mathfrak{n}$, then $[N,x]\in[\mathfrak{s},\mathfrak{s}]=\mathfrak{n}$ for all $x\in\mathfrak{s}$, and hence $\mathfrak{s}=\mathfrak{b}$ by~(ii).
Since $n$ is conjugate to a multiple of $N$ by~(i), it follows that $\mathfrak{s}$ is conjugate to $\mathfrak{b}$.
Moreover, the nilpotent elements of $\mathfrak{b}$ are those of $\mathfrak{n}=[\mathfrak{b},\mathfrak{b}]$, since $\det(pH+qN)=-p^2$, so the nilpotent elements of $\mathfrak{s}$ belong to $[\mathfrak{s},\mathfrak{s}]$, as $\mathfrak{s}$ is conjugate to $\mathfrak{b}$.
Hence $[\mathfrak{s},\mathfrak{s}]=\mathfrak{n}$ if $N\in\mathfrak{s}$, and then $\mathfrak{s}=\mathfrak{b}$.

For~(iv), let $\phi$ be an automorphism of $\mathfrak{sl}(2,\mathbb{R})$.
If $A\in\mathfrak{sl}(2,\mathbb{R})$ has eigenvalues $\pm a$, then $\operatorname{ad}(A)$ has eigenvalues $\{-2a,0,2a\}$, by Lemma~\ref{le:eigenvalues}-(ii) applied to $(A,0)$, whose adjoint action is $\operatorname{ad}(A)$ on the first factor and zero on the second one.
Since $\operatorname{ad}(\phi(H))=\phi\circ\operatorname{ad}(H)\circ\phi^{-1}$ has the same eigenvalues as $\operatorname{ad}(H)$, i.e., $\{-2,0,2\}$, it follows that $\phi(H)$ has eigenvalues $\pm1$.
Hence $\phi(H)$ is conjugate to $H$ by~(i), and composing $\phi$ with a conjugation we may assume $\phi(H)=H$.
Then $\phi(N)$ and $\phi(N')$ are eigenvectors of $\operatorname{ad}(H)$ for the eigenvalues $2$ and $-2$ with $[\phi(N),\phi(N')]=H$, so $\phi(N)=cN$ and $\phi(N')=c^{-1}N'$ for some $c\neq0$, and $\phi$ is the conjugation by $\operatorname{diag}[c,1]$.
\end{proof}

\subsection{The elements which do not satisfy the eigenvalue condition}\label{se:elements}
We first describe the elements of $\mathfrak{so}(2,2)$ which do not satisfy the eigenvalue condition in terms of their two components.

\begin{lemma}\label{le:elements}
Let $x=(A_1,A_2)$ be a non-zero element of $\mathfrak{so}(2,2)$, and let $\pm a$ and $\pm b$ be the eigenvalues of $A_1$ and $A_2$, respectively.
Then $x$ does not satisfy the eigenvalue condition if and only if
\[
b=\pm a,
\quad
b=\pm3a
\quad\text{or}\quad
a=\pm3b .
\]
This happens exactly in the following cases:
\begin{enumerate}
\item[(i)] $A_1$ and $A_2$ are nilpotent or zero (not both zero);
\item[(ii)] $A_1$ and $A_2$ are elliptic, and $x$ is conjugate to a non-zero multiple of $J_1+\mu J_2$ with $\mu\in\{1,3,\frac13\}$;
\item[(iii)] $A_1$ and $A_2$ are hyperbolic, and $x$ is conjugate to a non-zero multiple of $H_1+\lambda H_2$ with $\lambda\in\{1,3,\frac13\}$.
\end{enumerate}
\end{lemma}

\begin{proof}
By Lemma~\ref{le:eigenvalues}-(i), the eigenvalues of $x$ are $\{\alpha,-\alpha,\beta,-\beta\}$ with $\alpha=a+b$ and $\beta=a-b$.
Hence, by Definition~\ref{de:eigenvalue-condition}, $x$ does not satisfy the eigenvalue condition if and only if $\alpha=0$, $\beta=0$, $\alpha=\pm2\beta$ or $\beta=\pm2\alpha$.
Now $\alpha=0$ or $\beta=0$ if and only if $b=\pm a$.
Moreover, the equalities $\alpha=2\beta$, $\alpha=-2\beta$, $\beta=2\alpha$ and $\beta=-2\alpha$ are equivalent to $a=3b$, $b=3a$, $a=-3b$ and $b=-3a$, respectively, which shows the first statement.

Assume now that $x$ does not satisfy the eigenvalue condition.
If $a=0$ or $b=0$, then $a=b=0$, which is case~(i).
Otherwise, $b=ra$ with $r\in\{\pm1,\pm3,\pm\frac13\}$, so $\det A_1=-a^2$ and $\det A_2=-r^2a^2$ are non-zero and have the same sign, i.e., $A_1$ and $A_2$ are both elliptic or both hyperbolic.

If they are elliptic, then $a=ic$ with $c\in\mathbb{R}$, and Lemma~\ref{le:sl2}-(i) shows that $A_1$ is conjugate to $cJ$ and that $A_2$ is conjugate to $rcJ$ and to $-rcJ$.
Hence $x$ is conjugate to $c(J_1+|r|J_2)$, which is case~(ii).
If they are hyperbolic, then $a\in\mathbb{R}$, and the same argument shows that $x$ is conjugate to $a(H_1+|r|H_2)$, which is case~(iii).

Conversely, in case~(i) one has $a=b=0$, and in cases~(ii) and~(iii) one has $b=\pm\mu a$ and $b=\pm\lambda a$, respectively, since conjugation does not change the eigenvalues of $A_1$ and $A_2$.
As $\mu,\lambda\in\{1,3,\frac13\}$, it follows from the first statement that $x$ does not satisfy the eigenvalue condition.
\end{proof}

\subsection{The list of isotropy algebras}\label{se:list}
We now determine the subalgebras of $\mathfrak{so}(2,2)$ to which Proposition~\ref{pr:criterion} does not apply.

\begin{lemma}\label{le:list}
Let $\mathfrak{h}\neq0$ be a subalgebra of $\mathfrak{so}(2,2)$.
Then none of the elements of $\mathfrak{h}$ satisfies the eigenvalue condition if and only if, up to conjugation and interchange of the factors (Section~\ref{se:subalgebras}), $\mathfrak{h}$ is one of the following:
\begin{enumerate}
\item[(i)] the stabilizer of a non-null vector, which is isomorphic to $\mathfrak{sl}(2,\mathbb{R})$;
\item[(ii)] $\spannew\{H_1+\lambda H_2,N_1,N_2\}$ with $\lambda\in\{-3,-1,1,3\}$;
\item[(iii)] $\spannew\{H_1+\lambda H_2\}$ with $\lambda\in\{1,3\}$;
\item[(iv)] $\spannew\{H_1+H_2,N_1+N_2\}$;
\item[(v)] $\spannew\{H_1+\lambda H_2,N_1\}$ with $\lambda\in\{1,3,\frac13\}$;
\item[(vi)] $\spannew\{J_1+\mu J_2\}$ with $\mu\in\{1,3\}$;
\item[(vii)] $\spannew\{N_1+N_2\}$;
\item[(viii)] $\spannew\{N_1,N_2\}$;
\item[(ix)] $\spannew\{N_1\}$.
\end{enumerate}
\end{lemma}

\begin{proof}
Assume first that none of the elements of $\mathfrak{h}$ satisfies the eigenvalue condition.
Let $\mathfrak{h}_1$ and $\mathfrak{h}_2$ be the projections of $\mathfrak{h}$ onto the two factors $\mathfrak{sl}(2,\mathbb{R})$, and consider
\[
\mathfrak{c}_1=\{x_1\in\mathfrak{sl}(2,\mathbb{R}):(x_1,0)\in\mathfrak{h}\},
\quad
\mathfrak{c}_2=\{x_2\in\mathfrak{sl}(2,\mathbb{R}):(0,x_2)\in\mathfrak{h}\},
\]
which describe the elements of $\mathfrak{h}$ with only one non-zero component.
We first show three general properties of these subspaces.

\subsubsection*{Property 1: $\mathfrak{c}_1$ is an ideal of $\mathfrak{h}_1$ and $\mathfrak{c}_2$ is an ideal of $\mathfrak{h}_2$}
If $x_1\in\mathfrak{c}_1$ and $y_1\in\mathfrak{h}_1$, then there exists $y_2$ such that $(y_1,y_2)\in\mathfrak{h}$, and $[(y_1,y_2),(x_1,0)]=([y_1,x_1],0)$ belongs to $\mathfrak{h}$, so that $[y_1,x_1]\in\mathfrak{c}_1$.
The same argument applies to $\mathfrak{c}_2$.

\subsubsection*{Property 2: each of $\mathfrak{c}_1$ and $\mathfrak{c}_2$ is either zero or conjugate to $\mathfrak{n}$}
If $x_1$ is a non-zero element of $\mathfrak{c}_1$, then $(x_1,0)$ does not satisfy the eigenvalue condition, so $x_1$ is nilpotent by Lemma~\ref{le:elements}.
Thus $\mathfrak{c}_1$ is a subalgebra of $\mathfrak{sl}(2,\mathbb{R})$ all of whose elements are nilpotent.
Since $\mathfrak{sl}(2,\mathbb{R})$ and all its two-dimensional subalgebras contain hyperbolic elements by Lemma~\ref{le:sl2}-(iii), it follows that $\dim\mathfrak{c}_1\leq1$, and that $\mathfrak{c}_1$ is conjugate to $\mathfrak{n}$ if it is not zero, by Lemma~\ref{le:sl2}-(i).
The same argument applies to $\mathfrak{c}_2$.

\subsubsection*{Property 3: $\dim\mathfrak{h}=\dim\mathfrak{h}_1+\dim\mathfrak{c}_2=\dim\mathfrak{h}_2+\dim\mathfrak{c}_1$}
This follows from the fact that the kernel of the projection of $\mathfrak{h}$ onto $\mathfrak{h}_1$ consists of the elements $(0,x_2)$ with $x_2\in\mathfrak{c}_2$, and analogously for the projection onto $\mathfrak{h}_2$.

\medskip

We now consider two cases, according to whether $\mathfrak{c}_1$ and $\mathfrak{c}_2$ vanish or not.
The first one leads to the subalgebras~(i),~(iii),~(iv),~(vi) and~(vii), and the second one to~(ii),~(v),~(viii) and~(ix).

\subsubsection*{Case 1: $\mathfrak{c}_1=\mathfrak{c}_2=0$}
By Property~3, the projections of $\mathfrak{h}$ onto $\mathfrak{h}_1$ and onto $\mathfrak{h}_2$ are bijective.
Hence for each $x_1\in\mathfrak{h}_1$ there is a unique $\phi(x_1)\in\mathfrak{h}_2$ such that $(x_1,\phi(x_1))\in\mathfrak{h}$, and $\phi\colon\mathfrak{h}_1\to\mathfrak{h}_2$ is an isomorphism of Lie algebras, since $\mathfrak{h}$ is a subalgebra and the bracket is computed componentwise.
Thus
\[
\mathfrak{h}=\{(x_1,\phi(x_1)):x_1\in\mathfrak{h}_1\},
\]
and $\dim\mathfrak{h}=\dim\mathfrak{h}_1=\dim\mathfrak{h}_2$ is $1$, $2$ or $3$.

\smallskip

If $\dim\mathfrak{h}=1$, then $\mathfrak{h}$ is spanned by an element $x=(x_1,x_2)$ with $x_1\neq0$ and $x_2\neq0$, to which Lemma~\ref{le:elements} applies.
If $x_1$ and $x_2$ are elliptic, then, up to conjugation, $\mathfrak{h}=\spannew\{J_1+\mu J_2\}$ with $\mu\in\{1,3,\frac13\}$.
The interchange of the factors maps this subalgebra to $\spannew\{J_1+\mu^{-1}J_2\}$, so we may assume $\mu\in\{1,3\}$, and we get~(vi).
The same argument gives~(iii) if $x_1$ and $x_2$ are hyperbolic.
Finally, if $x_1$ and $x_2$ are nilpotent, then each of them is conjugate to $N$ by Lemma~\ref{le:sl2}-(i), and we get~(vii).

\smallskip

If $\dim\mathfrak{h}=2$, then $\mathfrak{h}_1$ and $\mathfrak{h}_2$ are two-dimensional subalgebras of $\mathfrak{sl}(2,\mathbb{R})$.
By Lemma~\ref{le:sl2}-(iii), conjugating each factor we may assume $\mathfrak{h}_1=\mathfrak{h}_2=\mathfrak{b}$, so that $\phi$ is an automorphism of $\mathfrak{b}$.
Since $[\mathfrak{b},\mathfrak{b}]=\mathfrak{n}$, one has $\phi(N)=p N$ with $p\neq0$.
Writing $\phi(H)=q H+r N$ and applying $\phi$ to $[H,N]=2N$, we get $2qp N=2p N$, so that $q=1$.

Now, a direct calculation shows that the conjugation by
$
T=\operatorname{diag}[p^{-1},1]\left(\begin{smallmatrix}1&r/2\\0&1\end{smallmatrix}\right)
$
maps $H+r N$ to $H$ and $p N$ to $N$.
Hence, conjugating the second factor by $T$, we get $\phi=\operatorname{Id}$, so that $\mathfrak{h}=\{(x,x):x\in\mathfrak{b}\}=\spannew\{H_1+H_2,N_1+N_2\}$, which is~(iv).

\smallskip

If $\dim\mathfrak{h}=3$, then $\mathfrak{h}_1=\mathfrak{h}_2=\mathfrak{sl}(2,\mathbb{R})$, and $\phi$ is the conjugation by some $T\in GL(2,\mathbb{R})$ by Lemma~\ref{le:sl2}-(iv).
Conjugating the second factor by $T^{-1}$, we get $\mathfrak{h}=\{(x,x):x\in\mathfrak{sl}(2,\mathbb{R})\}$, which is spanned by $H_1+H_2$, $N_1+N_2$ and $N_1'+N_2'$, where $N'$ is the transpose of $N$.
A direct calculation shows that these three elements annihilate the vector $u_2-u_3$, which is non-null, since $\langle u_2-u_3,u_2-u_3\rangle=2$.
Since the stabilizer of a non-null vector $v$ in $\mathfrak{so}(2,2)$ is $\mathfrak{so}(v^\perp)$, which has dimension three, $\mathfrak{h}$ is the stabilizer of $u_2-u_3$, and we get~(i).

\subsubsection*{Case 2: $\mathfrak{c}_1\neq0$ or $\mathfrak{c}_2\neq0$}
Interchanging the factors, if necessary, we may assume $\mathfrak{c}_1\neq0$, and conjugating the first factor we may assume $\mathfrak{c}_1=\mathfrak{n}$ by Property~2, i.e., $N_1\in\mathfrak{h}$.
Since $\mathfrak{n}$ is an ideal of $\mathfrak{h}_1$ by Property~1, Lemma~\ref{le:sl2}-(ii) gives $\mathfrak{h}_1\subset\mathfrak{b}$, so that $\mathfrak{h}_1$ is either $\mathfrak{n}$ or $\mathfrak{b}$.

\smallskip

If $\mathfrak{h}_1=\mathfrak{n}$, then for every $(x_1,x_2)\in\mathfrak{h}$ one has $x_1\in\mathfrak{n}=\mathfrak{c}_1$, so that $(x_1,0)$ and $(0,x_2)$ belong to $\mathfrak{h}$.
Hence $\mathfrak{h}$ consists of the elements $(x_1,x_2)$ with $x_1\in\mathfrak{n}$ and $x_2\in\mathfrak{c}_2$.
If $\mathfrak{c}_2=0$, we get~(ix).
Otherwise, by Property~2, conjugating the second factor we may assume $\mathfrak{c}_2=\mathfrak{n}$, and we get~(viii).

\smallskip

If $\mathfrak{h}_1=\mathfrak{b}$, then there exists $x_2$ such that $(H,x_2)\in\mathfrak{h}$.
Since $H$ is hyperbolic, with eigenvalues $\pm1$, Lemma~\ref{le:elements} shows that $x_2$ is hyperbolic, with eigenvalues $\pm\lambda$ for some $\lambda\in\{1,3,\frac13\}$.
Moreover, every element of $\mathfrak{h}$ is of the form
\[
s(H,x_2)+tN_1+(0,y),\qquad s,t\in\mathbb{R},\ y\in\mathfrak{c}_2 .
\]
Indeed, if $(x_1,y_2)\in\mathfrak{h}$, then $x_1=sH+tN$ for some $s,t\in\mathbb{R}$, since $\mathfrak{h}_1=\mathfrak{b}$, and $(x_1,y_2)-s(H,x_2)-tN_1$ is an element of $\mathfrak{h}$ whose first component vanishes, i.e., it is $(0,y)$ for some $y\in\mathfrak{c}_2$.

If $\mathfrak{c}_2=0$, then $\mathfrak{h}=\spannew\{(H,x_2),N_1\}$.
By Lemma~\ref{le:sl2}-(i), $x_2$ is conjugate to $\lambda H$, so conjugating the second factor we get~(v).

If $\mathfrak{c}_2\neq0$, then, conjugating the second factor, we may assume $\mathfrak{c}_2=\mathfrak{n}$ by Property~2, i.e., $N_2\in\mathfrak{h}$.
This conjugation does not change the eigenvalues of $x_2$.
Since $\mathfrak{n}$ is an ideal of $\mathfrak{h}_2$ by Property~1, Lemma~\ref{le:sl2}-(ii) gives $\mathfrak{h}_2\subset\mathfrak{b}$, so that $x_2=\lambda'H+\beta N$ with $\lambda'=\pm\lambda$.
Hence $(H,x_2)-\beta N_2=H_1+\lambda'H_2$ belongs to $\mathfrak{h}$, and $\mathfrak{h}=\spannew\{H_1+\lambda'H_2,N_1,N_2\}$ with $\lambda'\in\{\pm1,\pm3,\pm\frac13\}$.
Finally, the interchange of the factors maps this subalgebra to $\spannew\{H_1+(\lambda')^{-1}H_2,N_1,N_2\}$, so we may assume $\lambda'\in\{-3,-1,1,3\}$, and we get~(ii).

Conversely, since conjugation and the interchange of the factors do not change the eigenvalues of the elements of $\mathfrak{so}(2,2)$, it suffices to consider the subalgebras~(i)--(ix) themselves.
In the notation of Lemma~\ref{le:elements}, their elements satisfy \mbox{$a=b=0$} for~(vii),~(viii) and~(ix), $b=\pm a$ for~(i) and~(iv), and $b=\pm\mu a$ or $b=\pm\lambda a$ for~(ii),~(iii),~(v) and~(vi), so none of them satisfies the eigenvalue condition by the first statement of Lemma~\ref{le:elements}.
\end{proof}

\begin{remark}\label{re:list}\rm
Conjugation and the interchange of the factors explain the ranges of the parameters in Lemma~\ref{le:list}.
In~(iii) and~(vi) the interchange maps $\lambda$ and $\mu$ to their inverses, which leaves $\{1,3\}$, and the sign is irrelevant, since $H$ and $-H$, and $J$ and $-J$, are conjugate.
In~(v) the interchange is not available, since $N_1\in\mathfrak{h}$ but $N_2\notin\mathfrak{h}$, and this is why $\lambda=\frac13$ remains.
In~(ii) both $N_1$ and $N_2$ belong to $\mathfrak{h}$, so the interchange is available, but the sign of $\lambda$ cannot be changed.
Indeed, a conjugation which maps $\mathfrak{h}$ to another subalgebra $\spannew\{H_1+\lambda'H_2,N_1,N_2\}$ of the form~(ii) preserves $[\mathfrak{h},\mathfrak{h}]=\spannew\{N_1,N_2\}$, so it is given by two upper triangular matrices, since these are the matrices whose conjugation preserves $\mathfrak{n}$.
Such a conjugation does not change the diagonal entries, so it maps $H_1+\lambda H_2$ to itself modulo $\spannew\{N_1,N_2\}$, and hence $\lambda'=\lambda$.
The interchange of the factors maps $\lambda$ to $\lambda^{-1}$, which has the same sign.
\end{remark}

\section{Isotropy of dimension three}\label{se:dim-three}
In this section the isotropy acts on $\mathfrak{g}/\mathfrak{h}$ as one of the subalgebras~(i) and~(ii) of Lemma~\ref{le:list}, which are the ones of dimension three.
As in~\cite[Section~3]{GGRV}, we avoid the study of the Lie algebra $\mathfrak{g}$.
Instead, we use that the curvature tensor at $o$ is invariant under the isotropy algebra, which forces the Weyl tensor to vanish and the Ricci tensor to be a combination of the metric and at most one more term.
The space is then recognized by means of its curvature.

\subsection{The curvature tensor and the isotropy}\label{se:curvature-isotropy}
Let $R(x,y,z,w)=\langle R(x,y)z,w\rangle$ be the curvature tensor of $(M,g)$ at the point $o$, where $T_oM$ is identified with $\mathbb{R}^{2,2}$ as in Section~\ref{se:subalgebras}.
To show that the Weyl tensor vanishes, we regard $R$ and its Weyl part $W$ as bilinear forms on $\mathfrak{so}(2,2)$, in the following standard way.
For $x,y\in\mathbb{R}^{2,2}$, let $x\wedge y$ denote the skew-adjoint endomorphism $z\mapsto\langle y,z\rangle x-\langle x,z\rangle y$.
These endomorphisms span $\mathfrak{so}(2,2)=\mathfrak{sl}(2,\mathbb{R})\oplus\mathfrak{sl}(2,\mathbb{R})$, and, by the symmetries of $R$, the curvature tensor defines a symmetric bilinear form on $\mathfrak{so}(2,2)$, determined by $(x\wedge y,z\wedge w)\mapsto R(x,y,z,w)$, and so does $W$.

Recall that the two factors of $\mathfrak{so}(2,2)$ correspond to the eigenspaces of the Hodge star operator, and that the Weyl tensor splits accordingly as $W=W^++W^-$ (see~\cite[Section~1.3.8]{BGGNV}).
Throughout this section, a bilinear form $B$ on a vector space $V$ is said to be \emph{invariant} under an endomorphism $A$ of $V$ if $B(Ax,y)+B(x,Ay)=0$ for all $x,y\in V$, and it is invariant under a set of endomorphisms if it is invariant under each of them.
We shall use the following two facts:
\begin{enumerate}
\item[(i)] $W^+$ and $W^-$ are symmetric bilinear forms on the first and on the second factor $\mathfrak{sl}(2,\mathbb{R})$, respectively, and both are trace-free with respect to the bilinear form $(A,C)\mapsto\operatorname{tr}(AC)$, which is a multiple of the inner product induced on each factor by that of $\mathbb{R}^{2,2}$.
\item[(ii)] If an element $(A_1,A_2)$ of $\mathfrak{so}(2,2)$ annihilates the Weyl tensor, then $W^+$ is invariant under $\operatorname{ad}(A_1)$ and $W^-$ is invariant under $\operatorname{ad}(A_2)$, since $(A_1,A_2)$ acts on the first factor as $\operatorname{ad}(A_1)$ and on the second one as $\operatorname{ad}(A_2)$.
\end{enumerate}

\begin{lemma}\label{le:invariant-weyl}
Let $B$ be a symmetric bilinear form on $\mathfrak{sl}(2,\mathbb{R})$ which is invariant under $\operatorname{ad}(H)$ and $\operatorname{ad}(N)$.
Then $B$ is a multiple of the bilinear form $(A,C)\mapsto\operatorname{tr}(AC)$.
In particular, $B=0$ if $B$ is trace-free with respect to this form.
\end{lemma}

\begin{proof}
Let $\{H,N,N'\}$ be the basis of $\mathfrak{sl}(2,\mathbb{R})$ of Section~\ref{se:subalgebras}, whose elements are eigenvectors of $\operatorname{ad}(H)$ for the eigenvalues $\{0,2,-2\}$, respectively.
If $x$ and $y$ are eigenvectors of $\operatorname{ad}(H)$ for the eigenvalues $p$ and $q$, then the invariance under $\operatorname{ad}(H)$ gives $(p+q)B(x,y)=0$.
Hence
\[
B(H,N)=B(H,N')=B(N,N)=B(N',N')=0 .
\]
Moreover, the invariance under $\operatorname{ad}(N)$ for the elements $H$ and $N'$ gives
\[
B([N,H],N')+B(H,[N,N'])=-2B(N,N')+B(H,H)=0 .
\]
Thus $B$ is determined by $B(N,N')$, and $B(H,H)=2B(N,N')$.
Since $\operatorname{tr}(H^2)=2$, $\operatorname{tr}(NN')=1$ and $\operatorname{tr}(HN)=\operatorname{tr}(HN')=\operatorname{tr}(N^2)=\operatorname{tr}(N'^2)=0$, it follows that $B(A,C)=B(N,N')\operatorname{tr}(AC)$ for all $A,C\in\mathfrak{sl}(2,\mathbb{R})$.
Finally, the trace of this form with respect to $(A,C)\mapsto\operatorname{tr}(AC)$ is $3B(N,N')$, so it is trace-free only if $B=0$.
\end{proof}

As a consequence, we obtain a condition on the isotropy algebra which forces the Weyl tensor to vanish.
It applies to the two kinds of isotropy algebras considered in this section.

\begin{lemma}\label{le:lcf}
Let $(M,g)$ be a four-dimensional homogeneous manifold of neutral signature, and assume that, up to conjugation, both projections $\mathfrak{h}_1$ and $\mathfrak{h}_2$ of the isotropy algebra $\mathfrak{h}\subset\mathfrak{so}(2,2)$ contain $\mathfrak{b}=\spannew\{H,N\}$.
Then $(M,g)$ is locally conformally flat.
\end{lemma}

\begin{proof}
The isotropy algebra annihilates the Weyl tensor at $o$ (Section~\ref{se:Nomizu}).
By hypothesis, $\mathfrak{h}$ contains elements whose first components are $H$ and $N$, so $W^+$ is invariant under $\operatorname{ad}(H)$ and $\operatorname{ad}(N)$ by fact~(ii) above.
Since $W^+$ is trace-free by fact~(i), Lemma~\ref{le:invariant-weyl} gives $W^+=0$ at $o$.
The same argument, applied to the second components, gives $W^-=0$ at $o$.
Hence the Weyl tensor vanishes at $o$ and, since $(M,g)$ is homogeneous, it vanishes identically.
In dimension four this means that $(M,g)$ is locally conformally flat.
\end{proof}

\subsection{The stabilizer of a non-null vector}\label{se:stabilizer}
By Lemma~\ref{le:list}-(i) and its proof, we may identify $T_oM$ with $\mathbb{R}^{2,2}$ in such a way that the isotropy algebra is
\[
\mathfrak{h}=\{(x,x):x\in\mathfrak{sl}(2,\mathbb{R})\},
\]
which is the stabilizer of the non-null vector $v=u_2-u_3$.
Let $v^\flat=\langle v,\cdot\,\rangle$, so that $v^\flat=u^2-u^3$ in terms of the basis $\{u^1,\dots,u^4\}$ dual to $\{u_1,\dots,u_4\}$.

\begin{lemma}\label{le:invariant-ricci}
The symmetric bilinear forms on $\mathbb{R}^{2,2}$ which are invariant under the stabilizer $\mathfrak{h}$ of $v=u_2-u_3$ are the linear combinations of the inner product and $v^\flat\otimes v^\flat$.
\end{lemma}

\begin{proof}
The inner product and $v^\flat\otimes v^\flat$ are invariant, since $\mathfrak{h}$ consists of skew-adjoint endomorphisms which annihilate $v$.
Conversely, let $S$ be an invariant symmetric bilinear form, and write $S_{ij}=S(u_i,u_j)$.

The element $H_1+H_2$ of $\mathfrak{h}$ is diagonal in the basis $\{u_1,u_2,u_3,u_4\}$, with eigenvalues $\{2,0,0,-2\}$ (Section~\ref{se:subalgebras}).
If $u_i$ and $u_j$ are eigenvectors of $H_1+H_2$ for the eigenvalues $p$ and $q$, then the invariance of $S$ under $H_1+H_2$ gives $(p+q)S_{ij}=0$.
Hence $S_{ij}=0$ unless $p+q=0$, so the only components which may be different from zero are $S_{14}$, $S_{22}$, $S_{23}$ and $S_{33}$.

The element $A=N_1+N_2$ of $\mathfrak{h}$ satisfies $Au_2=Au_3=u_1$ and $Au_4=u_2+u_3$.
Thus the invariance for the pairs $(u_2,u_4)$ and $(u_3,u_4)$ gives
\[
S_{14}+S_{22}+S_{23}=0,
\quad
S_{14}+S_{23}+S_{33}=0 ,
\]
so that $S_{22}=S_{33}$ and $S_{14}=-S_{22}-S_{23}$.
Since the non-zero components of the inner product are $1$ for $(u_1,u_4)$ and $-1$ for $(u_2,u_3)$, and those of $v^\flat\otimes v^\flat$ are $1$ for $(u_2,u_2)$ and $(u_3,u_3)$ and $-1$ for $(u_2,u_3)$, it follows that
\[
S=-(S_{22}+S_{23})\langle\cdot,\cdot\rangle+S_{22}\,v^\flat\otimes v^\flat ,
\]
which finishes the proof.
\end{proof}

\begin{proposition}\label{pr:stabilizer}
Let $(M,g)$ be a four-dimensional homogeneous manifold of neutral signature whose isotropy algebra acts as the stabilizer of a non-null vector.
Then $(M,g)$ is locally conformally flat and locally symmetric.
\end{proposition}

\begin{proof}
Both projections of $\mathfrak{h}=\{(x,x):x\in\mathfrak{sl}(2,\mathbb{R})\}$ onto the two factors are $\mathfrak{sl}(2,\mathbb{R})$, so $(M,g)$ is locally conformally flat by Lemma~\ref{le:lcf}.

The Ricci tensor at $o$ is also invariant under the isotropy algebra (Section~\ref{se:Nomizu}), so $\rho=\alpha g+\beta v^\flat\otimes v^\flat$ at $o$ for some $\alpha,\beta\in\mathbb{R}$ by Lemma~\ref{le:invariant-ricci}.
Hence the Ricci operator satisfies $\operatorname{Ric}(v)=(\alpha+\beta\langle v,v\rangle)v$ and $\operatorname{Ric}(x)=\alpha x$ for all $x$ orthogonal to $v$.
Since $v$ is non-null, it follows that the Ricci operator is diagonal in any orthonormal basis of $T_oM$ which contains a multiple of $v$, and the same holds at every point, as $(M,g)$ is homogeneous.

Now, a locally conformally flat homogeneous pseudo-Riemannian manifold whose Ricci operator is diagonalizable with respect to an orthonormal basis either has constant sectional curvature or is locally a product of two manifolds of constant sectional curvature, one of which may be one-dimensional~\cite[Theorem~2.3]{Honda-Tsukada}.
In both cases it is locally symmetric, which finishes the proof.
\end{proof}

\subsection{The algebras $\spannew\{H_1+\lambda H_2,N_1,N_2\}$}\label{se:mixed-three}
Let $\mathfrak{h}_\lambda=\spannew\{H_1+\lambda H_2,N_1,N_2\}$ with $\lambda\in\{-3,-1,1,3\}$.
In the basis of Section~\ref{se:subalgebras}, the null vector $\ell=u_1$ is annihilated by $N_1$ and $N_2$, and $(H_1+\lambda H_2)\ell=(1+\lambda)\ell$.
Thus $\mathfrak{h}_{-1}$ is the stabilizer of the null vector $\ell$ in $\mathfrak{so}(2,2)$, while for $\lambda\neq-1$ the algebra $\mathfrak{h}_\lambda$ only preserves the null line spanned by $\ell$.
As a consequence, the Ricci tensor may contain the term $\ell^\flat\otimes\ell^\flat$ only if $\lambda=-1$ (Lemma~\ref{le:invariant-forms}), and this is the only case in which the space need not have constant sectional curvature (Proposition~\ref{pr:mixed-three}).

\begin{lemma}\label{le:invariant-forms}
Let $\mathfrak{h}_\lambda=\spannew\{H_1+\lambda H_2,N_1,N_2\}$ with $\lambda\in\{-3,-1,1,3\}$, and let $\ell^\flat=\langle\ell,\cdot\,\rangle$.
The bilinear forms on $\mathbb{R}^{2,2}$ which are invariant under $\mathfrak{h}_\lambda$ are the multiples of the inner product if $\lambda\neq-1$, and the linear combinations of the inner product and $\ell^\flat\otimes\ell^\flat$ if $\lambda=-1$.
\end{lemma}

\begin{proof}
Let $S$ be a bilinear form which is invariant under $\mathfrak{h}_\lambda$, and write $S_{ij}=S(u_i,u_j)$.
The element $H_1+\lambda H_2$ is diagonal in the basis $\{u_1,u_2,u_3,u_4\}$, with eigenvalues $\{1+\lambda,1-\lambda,-1+\lambda,-1-\lambda\}$ (Section~\ref{se:subalgebras}).
If $u_i$ and $u_j$ are eigenvectors of $H_1+\lambda H_2$ for the eigenvalues $p$ and $q$, then the invariance of $S$ under $H_1+\lambda H_2$ gives $(p+q)S_{ij}=0$.
Hence $S_{ij}=0$ unless $p+q=0$.
Since $\lambda\in\{-3,-1,1,3\}$, the only components which may be different from zero are $S_{14}$, $S_{41}$, $S_{23}$ and $S_{32}$, together with $S_{22}$ and $S_{33}$ if $\lambda=1$, and with $S_{11}$ and $S_{44}$ if $\lambda=-1$.

The element $N_1$ satisfies $N_1u_3=u_1$ and $N_1u_4=u_2$, and it annihilates $u_1$ and $u_2$.
Thus the invariance under $N_1$ for the pairs $(u_3,u_1)$, $(u_4,u_2)$, $(u_3,u_4)$ and $(u_4,u_3)$ gives
\[
S_{11}=0,\qquad S_{22}=0,\qquad S_{14}+S_{32}=0,\qquad S_{23}+S_{41}=0 .
\]
Analogously, $N_2$ satisfies $N_2u_2=u_1$ and $N_2u_4=u_3$, and it annihilates $u_1$ and $u_3$, so the invariance under $N_2$ for the pairs $(u_4,u_3)$ and $(u_2,u_4)$ gives
\[
S_{33}=0,\qquad S_{14}+S_{23}=0 .
\]
Hence $S_{23}=S_{32}=-S_{14}$ and $S_{41}=S_{14}$, so that
\[
S=S_{14}\big(u^1\otimes u^4+u^4\otimes u^1-u^2\otimes u^3-u^3\otimes u^2\big)+S_{44}u^4\otimes u^4,
\]
where $S_{44}=0$ if $\lambda\neq-1$.
Since the non-zero products of the basis are $\langle u_1,u_4\rangle=1$ and $\langle u_2,u_3\rangle=-1$, the first term is $S_{14}$ times the inner product, and $u^4=\ell^\flat$.

Conversely, the inner product is invariant under $\mathfrak{so}(2,2)$, and $\ell^\flat\otimes\ell^\flat$ is invariant under $\mathfrak{h}_{-1}$, since the elements of $\mathfrak{h}_{-1}$ are skew-adjoint and annihilate $\ell$.
\end{proof}

\begin{proposition}\label{pr:mixed-three}
Let $(M,g)$ be a four-dimensional homogeneous manifold of neutral signature whose isotropy algebra acts as $\spannew\{H_1+\lambda H_2,N_1,N_2\}$ with $\lambda\in\{-3,-1,1,3\}$.
Then $(M,g)$ is locally conformally flat.
Moreover, if $\lambda\neq-1$, then $(M,g)$ has constant sectional curvature, and if $\lambda=-1$, then $(M,g)$ is either locally symmetric or locally isometric to the singular plane wave determined by $F=0$ and $A_0=a\operatorname{Id}$ for some $a\neq0$ (Section~\ref{se:plane-waves-prelim}).
\end{proposition}

\begin{proof}
The projections of $\mathfrak{h}_\lambda$ onto the two factors of $\mathfrak{so}(2,2)$ are $\spannew\{H,N\}$ and $\spannew\{\lambda H,N\}$, which coincide with $\mathfrak{b}$, since $\lambda\neq0$.
Hence $(M,g)$ is locally conformally flat by Lemma~\ref{le:lcf}.
Moreover, the Ricci tensor is invariant under the isotropy algebra at each point (Section~\ref{se:Nomizu}).
Thus, by Lemma~\ref{le:invariant-forms}, it satisfies $\rho=\alpha g+\beta\ell^\flat\otimes\ell^\flat$ at each point, where $\ell$ spans the null line fixed by the isotropy and $\beta=0$ if $\lambda\neq-1$.
The function $\alpha$ is constant, since the scalar curvature $\tau=4\alpha$ is constant, and, by homogeneity, $\beta$ vanishes either everywhere or nowhere.
In the first case $(M,g)$ has constant sectional curvature, being Einstein and locally conformally flat.

Assume now that $\lambda=-1$ and $\beta\neq0$.
Rescaling $\ell$, we may then write $\rho-\alpha g=\sigma\ell^\flat\otimes\ell^\flat$ locally, where $\sigma=\pm1$ and $\ell$ is a smooth null vector field, unique up to sign.
We proceed in three steps.
The first two adapt the argument of~\cite[Section~3]{GGRV} for the isotropy algebra $\mathfrak{e}(2)$ in Lorentzian signature.

\subsubsection*{Step 1: the vector field $\ell$ is recurrent}
Let $X$ be a Killing vector field on an open set.
From $\mathcal{L}_X\rho=0$ and $\mathcal{L}_Xg=0$ we get $\mathcal{L}_X(\ell^\flat\otimes\ell^\flat)=0$, so $\mathcal{L}_X\ell^\flat=0$ and, as $\mathcal{L}_X$ commutes with $\nabla$, also $\mathcal{L}_X(\nabla\ell^\flat)=0$.
If $X$ vanishes at a point $p$, then $(\mathcal{L}_XT)_p=A_X\cdot T_p$ for every tensor field $T$, with $A_X\in\operatorname{End}(T_pM)$ given by $A_X(Y)=[X,Y]_p$.
Consequently, at each point $p$ the bilinear form $(\nabla\ell^\flat)_p$ is invariant under the isotropy algebra, and Lemma~\ref{le:invariant-forms} gives $(\nabla\ell^\flat)_p=c_1g_p+c_2\ell_p^\flat\otimes\ell_p^\flat$ with $c_1,c_2\in\mathbb{R}$.
Moreover, $c_1=0$, since $(\nabla\ell^\flat)(Y,\ell)=g(\nabla_Y\ell,\ell)=\tfrac12Y\big(g(\ell,\ell)\big)=0$ for every vector field $Y$.
Thus
\begin{equation}\label{eq:l-recurrent}
\nabla\ell^\flat=f\ell^\flat\otimes\ell^\flat
\end{equation}
for a smooth function $f$.
Moreover, local isometries preserve $\ell$ up to sign, so they preserve $f^2$, and $f$ is constant, since $(M,g)$ is homogeneous.

\subsubsection*{Step 2: the curvature tensor}
By~\eqref{eq:l-recurrent}, the one-form $\ell^\flat$ is closed and $\nabla_X\ell=f\ell^\flat(X)\ell$, so that $R(X,Y)\ell=0$ for all $X,Y$, since $f$ is constant.
On the other hand, $(M,g)$ is locally conformally flat, so, with the sign convention of Section~\ref{se:Nomizu}, its curvature is given in terms of the Schouten tensor $P=\tfrac12\big(\rho-\tfrac{\tau}{6}g\big)=\tfrac12\big(\sigma\ell^\flat\otimes\ell^\flat+\tfrac{\alpha}{3}g\big)$ and the associated endomorphism $\mathcal{P}$ by
\[
R(X,Y)Z=P(X,Z)Y+g(X,Z)\mathcal{P}Y-g(Y,Z)\mathcal{P}X-P(Y,Z)X ,
\]
so that $R(X,Y)\ell=\tfrac{\alpha}{3}\big(\ell^\flat(X)Y-\ell^\flat(Y)X\big)$.
Taking $X$ with $\ell^\flat(X)=1$ and a non-zero vector $Y$ orthogonal to $\ell$, it follows that $\alpha=0$.
Consequently $\rho=\sigma\ell^\flat\otimes\ell^\flat$ and
\begin{equation}\label{eq:R-lcf}
R(X,Y)Z=\tfrac{\sigma}{2}\Big(\ell^\flat(X)\ell^\flat(Z)Y-\ell^\flat(Y)\ell^\flat(Z)X+g(X,Z)\ell^\flat(Y)\ell-g(Y,Z)\ell^\flat(X)\ell\Big),
\end{equation}
which is linear in $\ell^\flat\otimes\ell^\flat$, with coefficients that only involve $g$.
Hence $\nabla R=2f\ell^\flat\otimes R$, since $\nabla_X(\ell^\flat\otimes\ell^\flat)=2f\ell^\flat(X)\ell^\flat\otimes\ell^\flat$ by~\eqref{eq:l-recurrent}.

\subsubsection*{Step 3: identification}
If $f=0$, then $\nabla R=0$ and $(M,g)$ is locally symmetric.
Assume $f\neq0$.
By~\eqref{eq:l-recurrent},~\eqref{eq:R-lcf} and $\nabla R=2f\ell^\flat\otimes R$, the curvature tensor and all its covariant derivatives at a point $p$ are determined by $g_p$, $\ell_p$, $\sigma$ and $f$.

Let $(M',g')$ be the singular plane wave determined by $F=0$ and $A_0=-\frac{\sigma}{2f^2}\operatorname{Id}$ (Section~\ref{se:plane-waves-prelim}).
It is locally conformally flat, its Ricci tensor is $\rho'=\frac{\sigma}{f^2(x^+)^2}dx^+\circ dx^+=\sigma\ell'^\flat\otimes\ell'^\flat$, where $\ell'^\flat=-\frac{1}{fx^+}dx^+$, and $\nabla\ell'^\flat=f\ell'^\flat\otimes\ell'^\flat$, since $dx^+$ is parallel.
Hence the arguments in Step~2 apply to $(M',g')$, with the same constants $\sigma$ and $f$.

Therefore a linear isometry from $T_pM$ onto a tangent space of $M'$ which maps $\ell$ to $\ell'$ maps the curvature tensor of $g$ and all its covariant derivatives to those of $g'$.
Since both manifolds are homogeneous, and hence real analytic, such a linear isometry is the differential of an affine diffeomorphism between neighborhoods of the two points~\cite[Chapter~VI, Theorem~7.2]{KN1}, which is an isometry, as the metric tensors are parallel.
Thus $(M,g)$ is locally isometric to $(M',g')$, which finishes the proof.
\end{proof}

Summarizing, the isotropy algebras of dimension three only give rise to locally symmetric spaces and neutral Lie groups.
Indeed, the singular plane waves in Proposition~\ref{pr:mixed-three} are locally isometric to neutral Lie groups by Proposition~\ref{pr:plane-waves}-(i), which is proved in Section~\ref{se:ondas-planas-gl}.

\section{Isotropy containing a hyperbolic element}\label{se:hyperbolic}
In this section the isotropy acts on $\mathfrak{g}/\mathfrak{h}$ as one of the subalgebras~(iii),~(iv) and~(v) of Lemma~\ref{le:list}.
They have dimension at most two, and each of them contains an element which acts on $\mathfrak{g}/\mathfrak{h}$ as a diagonal endomorphism with real eigenvalues, namely as $H_1+\lambda H_2$, where $\lambda=1$ for~(iv).
As in~\cite[Section~4]{GGRV}, we use the decomposition of $\mathfrak{g}$ into generalized eigenspaces of the adjoint action of such an element, for which the bracket adds the eigenvalues (Lemma~\ref{le:derivation}).
Thus only a few brackets may be different from zero, and this leads to a complementary subalgebra of $\mathfrak{h}$ in all cases, so that $(M,g)$ is locally isometric to a neutral Lie group (Section~\ref{se:Lie}).

\subsection{One generator: the algebras $\spannew\{H_1+\lambda H_2\}$}\label{se:hyperbolic-one}
Let $\mathfrak{h}=\spannew\{e_1\}$, where $e_1$ acts on $\mathfrak{g}/\mathfrak{h}$ as $\frac12(H_1+\lambda H_2)$ with $\lambda\in\{1,3\}$.
By Section~\ref{se:subalgebras}, this endomorphism is diagonal in the basis $\{u_1,u_2,u_3,u_4\}$, with eigenvalues $\{1,0,0,-1\}$ if $\lambda=1$ and $\{2,-1,1,-2\}$ if $\lambda=3$.
We consider the two values of $\lambda$ separately.

If $\lambda=1$, then the isotropy acts on $\mathfrak{g}/\mathfrak{h}$ as a boost of $\mathfrak{so}(1,3)$, and the following result of~\cite{GGRV} applies (see Section~\ref{se:Lie}).

\begin{proposition}[{\cite[Proposition~4.2]{GGRV}}]\label{pr:boost}
Let $(\mathfrak{g},\mathfrak{h})$ be a pair such that $\mathfrak{h}$ is spanned by an element $e_1$ which acts on $\mathfrak{g}/\mathfrak{h}$ as a diagonalizable endomorphism with eigenvalues $\{1,0,0,-1\}$.
Then there exists a subalgebra $\tilde{\mathfrak{m}}$ of $\mathfrak{g}$ such that $\mathfrak{g}=\mathfrak{h}\oplus\tilde{\mathfrak{m}}$.
\end{proposition}

If $\lambda=3$, the isotropy has no Lorentzian counterpart, but the same method as in~\cite[Proposition~4.2]{GGRV}, based on the eigenspaces of $\operatorname{ad}(e_1)$ and on adding multiples of $e_1$ to the elements of the basis, gives the same conclusion.

\begin{proposition}\label{pr:double-boost}
Let $(\mathfrak{g},\mathfrak{h})$ be a pair with $\mathfrak{h}=\spannew\{e_1\}$, where $e_1$ acts on $\mathfrak{g}/\mathfrak{h}$ as $\frac12(H_1+3H_2)$, i.e., as a diagonalizable endomorphism with eigenvalues $\{2,-1,1,-2\}$.
Then there exists a subalgebra $\tilde{\mathfrak{m}}$ of $\mathfrak{g}$ such that $\mathfrak{g}=\mathfrak{h}\oplus\tilde{\mathfrak{m}}$.
\end{proposition}

\begin{proof}
The eigenvalues of $\operatorname{ad}(e_1)$ on $\mathfrak{g}$ are $0$, with eigenvector $e_1$, together with the eigenvalues $\{2,-1,1,-2\}$ of the isotropy action, since $\mathfrak{h}$ is $\operatorname{ad}(e_1)$-invariant.
Since these five eigenvalues are different, $\operatorname{ad}(e_1)$ is diagonalizable and each of its eigenspaces $\mathfrak{g}^k$ is one-dimensional.
Let $u_1$, $u_2$, $u_3$ and $u_4$ be eigenvectors for the eigenvalues $\{2,-1,1,-2\}$, respectively, so that $\{e_1,u_1,u_2,u_3,u_4\}$ is a basis of $\mathfrak{g}$.

By Lemma~\ref{le:derivation}, the bracket $[u_i,u_j]$ belongs to the eigenspace whose eigenvalue is the sum of those of $u_i$ and $u_j$, and it vanishes if this sum is not an eigenvalue.
Since $3$ and $-3$ are not eigenvalues, and the eigenspaces for $1$, $0$ and $-1$ are spanned by $u_3$, $e_1$ and $u_2$, respectively, the non-zero brackets $[u_i,u_j]$ are determined by
\[
[u_1,u_2]=\alpha u_3,
\quad
[u_1,u_4]=\beta e_1,
\quad
[u_2,u_3]=\gamma e_1,
\quad
[u_3,u_4]=\delta u_2,
\]
for some $\alpha,\beta,\gamma,\delta\in\mathbb{R}$.
The Jacobi identity for $(u_2,u_3,u_4)$ reduces to $\gamma[e_1,u_4]=-2\gamma u_4=0$, so that $\gamma=0$.

Thus $\spannew\{u_2,u_3\}$ is an abelian ideal of $\mathfrak{g}$.
Let $\tilde u_1=u_1+e_1$ and $\tilde u_4=u_4-\frac14\beta e_1$, so that $[\tilde u_1,\tilde u_4]=\beta e_1+\frac12\beta u_1-2u_4=\frac12\beta\tilde u_1-2\tilde u_4$.
Then $\spannew\{\tilde u_1,\tilde u_4\}$ is a subalgebra, and hence so is $\tilde{\mathfrak{m}}=\spannew\{\tilde u_1,u_2,u_3,\tilde u_4\}$, as $\spannew\{u_2,u_3\}$ is an ideal.
Moreover, $\mathfrak{g}=\mathfrak{h}\oplus\tilde{\mathfrak{m}}$.
\end{proof}

By Section~\ref{se:Lie}, Propositions~\ref{pr:boost} and~\ref{pr:double-boost} show that, if the isotropy acts on $\mathfrak{g}/\mathfrak{h}$ as $\spannew\{H_1+\lambda H_2\}$ with $\lambda\in\{1,3\}$, then $(M,g)$ is locally isometric to a neutral Lie group.

\subsection{Two generators: a hyperbolic and a nilpotent element}\label{se:hyperbolic-two}
The remaining subalgebras of this section, i.e.,~(iv) and~(v) of Lemma~\ref{le:list}, have dimension two.

If the isotropy acts on $\mathfrak{g}/\mathfrak{h}$ as $\spannew\{H_1+H_2,N_1+N_2\}$, then it acts as the subalgebra of $\mathfrak{so}(1,3)$ spanned by a boost and a null rotation.
Indeed, in the basis $\{2u_1,u_2+u_3,u_4,u_2-u_3\}$ of $\mathbb{R}^{2,2}$, where $\{u_1,u_2,u_3,u_4\}$ is the basis of Section~\ref{se:subalgebras}, the endomorphisms $\frac12(H_1+H_2)$ and $N_1+N_2$ act as the boost and the null rotation considered in~\cite[Section~4.4]{GGRV}.
Hence the following result of~\cite{GGRV} applies (see Section~\ref{se:Lie}).

\begin{proposition}[{\cite[Proposition~4.5]{GGRV}}]\label{pr:boost-null}
Let $(\mathfrak{g},\mathfrak{h})$ be a pair such that $\mathfrak{h}$ is spanned by two elements $e_1$ and $e_2$ which act on $\mathfrak{g}/\mathfrak{h}$ as $\frac12(H_1+H_2)$ and $N_1+N_2$, respectively.
Then there exists a subalgebra $\tilde{\mathfrak{m}}$ of $\mathfrak{g}$ such that $\mathfrak{g}=\mathfrak{h}\oplus\tilde{\mathfrak{m}}$.
\end{proposition}

The algebras $\spannew\{H_1+\lambda H_2,N_1\}$ with $\lambda\in\{1,3,\frac13\}$ have no Lorentzian counterpart.

\begin{proposition}\label{pr:mixed}
Let $(\mathfrak{g},\mathfrak{h})$ be a pair whose isotropy acts on $\mathfrak{g}/\mathfrak{h}$ as $\spannew\{H_1+\lambda H_2,N_1\}$ with $\lambda\in\{1,3,\frac13\}$.
Then there exists a subalgebra $\tilde{\mathfrak{m}}$ of $\mathfrak{g}$ such that $\mathfrak{g}=\mathfrak{h}\oplus\tilde{\mathfrak{m}}$.
\end{proposition}

\begin{proof}
Let $\mathfrak{h}=\spannew\{e_1,e_2\}$, where $e_1$ and $e_2$ act on $\mathfrak{g}/\mathfrak{h}$ as $\nu(H_1+\lambda H_2)$ and $N_1$, respectively, with $\nu=\frac32$ if $\lambda=\frac13$ and $\nu=\frac12$ otherwise, so that all the eigenvalues of $\operatorname{ad}(e_1)$ below are integers.
Since the isotropy representation is faithful, one has $[e_1,e_2]=2\nu e_2$.
In the basis $\{\bar u_1,\bar u_2,\bar u_3,\bar u_4\}$ of $\mathfrak{g}/\mathfrak{h}$ corresponding to the basis of Section~\ref{se:subalgebras}, the endomorphism induced by $\operatorname{ad}(e_1)$ is diagonal, with eigenvalues $\{\nu(1+\lambda),\nu(1-\lambda),\nu(-1+\lambda),\nu(-1-\lambda)\}$ on $\bar u_1$, $\bar u_2$, $\bar u_3$ and $\bar u_4$, respectively, and the one induced by $\operatorname{ad}(e_2)$ is determined by $\bar u_3\mapsto\bar u_1$, $\bar u_4\mapsto\bar u_2$.

Since $\mathfrak{h}$ is $\operatorname{ad}(e_1)$-invariant, the eigenvalues of $\operatorname{ad}(e_1)$ on $\mathfrak{g}$ are $\{0,2\nu\}$, with eigenvectors $e_1$ and $e_2$, together with the four eigenvalues above.
They are all real, so $\mathfrak{g}$ is the direct sum of the generalized eigenspaces $\mathfrak{g}^k$ of $\operatorname{ad}(e_1)$, with $k\in\mathbb{R}$ (Section~\ref{se:derivations}).
The projection of $\mathfrak{g}$ onto $\mathfrak{g}/\mathfrak{h}$ intertwines $\operatorname{ad}(e_1)$ with the isotropy action of $e_1$, which is diagonalizable.
Hence, since the projection is surjective, it maps each $\mathfrak{g}^k$ onto the eigenspace of this action for the eigenvalue $k$.

Let $u_3\in\mathfrak{g}^{\nu(-1+\lambda)}$ and $u_4\in\mathfrak{g}^{\nu(-1-\lambda)}$ be elements whose images in $\mathfrak{g}/\mathfrak{h}$ are $\bar u_3$ and $\bar u_4$, and let $u_1=[e_2,u_3]$ and $u_2=[e_2,u_4]$.
Since $e_2\in\mathfrak{g}^{2\nu}$, Lemma~\ref{le:derivation} gives $u_1\in\mathfrak{g}^{\nu(1+\lambda)}$ and $u_2\in\mathfrak{g}^{\nu(1-\lambda)}$.
Their images in $\mathfrak{g}/\mathfrak{h}$ are $\bar u_1$ and $\bar u_2$, so $\{e_1,e_2,u_1,u_2,u_3,u_4\}$ is a basis of $\mathfrak{g}$ formed by elements of the subspaces $\mathfrak{g}^k$.
The values of $k$ for these elements are as follows:
\[
\begin{array}{c|cccccc}
 & e_1 & e_2 & u_1 & u_2 & u_3 & u_4
\\
\hline
\noalign{\smallskip}
\lambda=\frac13 & 0 & 3 & 2 & 1 & -1 & -2
\\
\lambda=3 & 0 & 1 & 2 & -1 & 1 & -2
\\
\lambda=1 & 0 & 1 & 1 & 0 & 0 & -1
\end{array}
\]
Each subspace $\mathfrak{g}^k$ is spanned by the elements of this basis with value $k$.
Hence, by Lemma~\ref{le:derivation}, the bracket of two of them is a linear combination of those whose value is the sum of their values.
In particular, it vanishes if this sum does not appear in the corresponding row.

\subsubsection*{Case 1: $\lambda=\frac13$ ($\nu=\frac32$) or $\lambda=3$ ($\nu=\frac12$)}
In both cases $[e_2,u_1]=0$, since $5$ and $3$, respectively, do not appear in the corresponding rows.
If $\lambda=\frac13$, then also $[e_2,u_2]=0$, since $4$ does not appear in the row.
If $\lambda=3$, then $[e_2,u_2]=\beta e_1$ for some $\beta\in\mathbb{R}$.
Since $[u_2,u_4]=0$ and $[e_1,u_4]=-2u_4$, the Jacobi identity for $(e_2,u_2,u_4)$ gives $-2\beta u_4=0$, so $\beta=0$.
Thus $[e_2,u_2]=0$ in both cases.

Since the values of $e_1$ and $e_2$ are $0$ and $2\nu$, the only brackets $[u_i,u_j]$ which may have a component in $\mathfrak{h}$ are $[u_1,u_2]$, $[u_1,u_4]$ and $[u_2,u_3]$.
Let $\alpha_1e_2$, $\alpha_2e_1$ and $\alpha_3e_1$ be these components.
The components in $\mathfrak{h}$ of the Jacobi identity for $(e_2,u_3,u_4)$, $(e_2,u_2,u_3)$ and $(e_2,u_1,u_4)$ give $\alpha_2=\alpha_3$, $\alpha_1=2\nu\alpha_3$ and $\alpha_1=-2\nu\alpha_2$, respectively.
Hence $\alpha_1=\alpha_2=\alpha_3=0$, and $\tilde{\mathfrak{m}}=\spannew\{u_1,u_2,u_3,u_4\}$ is a subalgebra of $\mathfrak{g}$ with $\mathfrak{g}=\mathfrak{h}\oplus\tilde{\mathfrak{m}}$.

\subsubsection*{Case 2: $\lambda=1$ ($\nu=\frac12$)}
Here $[e_1,u_4]=-u_4$, since $\mathfrak{g}^{-1}=\spannew\{u_4\}$, and $[e_2,u_1]=0$, since $2$ does not appear in the row.
The isotropy action of $e_1$ annihilates $\bar u_3$, and $\operatorname{ad}(e_2)$ induces on $\mathfrak{g}/\mathfrak{h}$ an endomorphism which annihilates $\bar u_2$.
Hence $[e_1,u_3]\in\mathfrak{g}^0\cap\mathfrak{h}$ and $[e_2,u_2]\in\mathfrak{g}^1\cap\mathfrak{h}$, so $[e_1,u_3]=\alpha_1e_1$ and $[e_2,u_2]=\alpha_2e_2$ for some $\alpha_1,\alpha_2\in\mathbb{R}$.
Moreover, $[u_3,u_4]=\beta u_4$ for some $\beta\in\mathbb{R}$.
Replacing $u_3$ by $u_3+\beta e_1$, and hence $u_1$ by $u_1-\beta e_2$, we may assume $\beta=0$.
A straightforward calculation shows that the Jacobi identity implies $\alpha_1=0$ and
\[
\begin{array}{l}
[e_1,u_1]=u_1,
\quad
[e_1,u_2]=0,
\quad
[u_1,u_2]=\tfrac12\alpha_2u_1,
\quad
[u_2,u_4]=\alpha_2u_4,
\\
\noalign{\smallskip}
[u_1,u_3]=\alpha_3(\alpha_3-\alpha_4)e_2+\alpha_4u_1,
\\
\noalign{\smallskip}
[u_1,u_4]=[u_2,u_3]=\alpha_2\alpha_3e_1+\alpha_3u_2+\tfrac12\alpha_2u_3,
\end{array}
\]
for some $\alpha_3,\alpha_4\in\mathbb{R}$ with $\alpha_2(\alpha_4-\alpha_3)=0$.
It follows that $\tilde{\mathfrak{m}}=\spannew\{u_1+(\alpha_3-\alpha_4)e_2,u_2+\frac12\alpha_2e_1,u_3+\alpha_3e_1,u_4\}$ is a subalgebra of $\mathfrak{g}$ with $\mathfrak{g}=\mathfrak{h}\oplus\tilde{\mathfrak{m}}$.
\end{proof}

By Section~\ref{se:Lie}, Propositions~\ref{pr:boost-null} and~\ref{pr:mixed} show that, if the isotropy acts on $\mathfrak{g}/\mathfrak{h}$ as $\spannew\{H_1+H_2,N_1+N_2\}$ or as $\spannew\{H_1+\lambda H_2,N_1\}$ with $\lambda\in\{1,3,\frac13\}$, then $(M,g)$ is locally isometric to a neutral Lie group.

\section{Elliptic isotropy}\label{se:elliptic}
In this section the isotropy acts on $\mathfrak{g}/\mathfrak{h}$ as the subalgebra~(vi) of Lemma~\ref{le:list}.
Thus $\mathfrak{h}$ is spanned by an element $e_1$ which acts on $\mathfrak{g}/\mathfrak{h}$ as $\frac12(J_1+\mu J_2)$ with $\mu\in\{1,3\}$.
By Lemma~\ref{le:eigenvalues}, the eigenvalues of this endomorphism are $\{i,0,0,-i\}$ if $\mu=1$ and $\{2i,-i,i,-2i\}$ if $\mu=3$.

\subsection{The algebra $\spannew\{J_1+J_2\}$}\label{se:rotation}
If $\mu=1$, then the isotropy acts on $\mathfrak{g}/\mathfrak{h}$ as a spatial rotation of $\mathfrak{so}(1,3)$, and the following result of~\cite{GGRV} applies (see Section~\ref{se:Lie}).

\begin{proposition}[{\cite[Proposition~5.1]{GGRV}}]\label{pr:rotation}
Let $(\mathfrak{g},\mathfrak{h})$ be a pair such that $\mathfrak{h}$ is spanned by an element $e_1$ which acts on $\mathfrak{g}/\mathfrak{h}$ as an endomorphism which is diagonalizable over $\mathbb{C}$ with eigenvalues $\{i,0,0,-i\}$.
Assume that $(\mathfrak{g},\mathfrak{h})$ is not isomorphic to the pair with $\mathfrak{h}=\spannew\{e_1\}$ and $\mathfrak{g}$ determined in a basis $\{e_1,u_1,u_2,u_3,u_4\}$ by
\begin{equation}\label{eq: rotation exceptional}
[e_1,u_1]=u_3,
\quad
[e_1,u_3]=-u_1,
\quad
[u_1,u_3]=e_1,
\quad
[u_2,u_4]=u_2 .
\end{equation}
Then the pair $(\mathfrak{g},\mathfrak{h})$ is admissible.
\end{proposition}

The basis in~\eqref{eq: rotation exceptional} is adapted to the rotation, and it is not the one of Section~\ref{se:subalgebras}.
Indeed, if $\{u_1,u_2,u_3,u_4\}$ denotes for a moment the basis of $\mathbb{R}^{2,2}$ fixed there, then $\frac12(J_1+J_2)$ maps $u_1-u_4$ to $u_2+u_3$ and $u_2+u_3$ to $-(u_1-u_4)$, and it annihilates $u_2-u_3$ and $u_1+u_4$.
Hence the isotropy acts on the images in $\mathfrak{g}/\mathfrak{h}$ of the elements $u_1$, $u_2$, $u_3$ and $u_4$ of~\eqref{eq: rotation exceptional} as $\frac12(J_1+J_2)$ acts on $u_1-u_4$, $u_2-u_3$, $u_2+u_3$ and $u_1+u_4$, respectively.

The pair given by~\eqref{eq: rotation exceptional} (the pair $1.1^2(6)$ in Komrakov's list~\cite{Komrakov}) is not covered by Proposition~\ref{pr:rotation}, so it must be considered separately.
It is also considered in~\cite[Remark~5.2]{GGRV}, in Lorentzian signature.
The invariant metrics are given by the same formula, with different conditions on the parameters, and the conclusion is the same.

\begin{proposition}\label{pr:rotation-exceptional}
Let $(\mathfrak{g},\mathfrak{h})$ be the pair with $\mathfrak{h}=\spannew\{e_1\}$ and $\mathfrak{g}$ determined by~\eqref{eq: rotation exceptional}.
Then every homogeneous space of neutral signature corresponding to $(\mathfrak{g},\mathfrak{h})$ is locally isometric to a product of two surfaces of constant curvature, so it is locally symmetric.
\end{proposition}

\begin{proof}
The isotropy is determined by $[e_1,u_1]=u_3$ and $[e_1,u_3]=-u_1$, so it acts on $\mathfrak{g}/\mathfrak{h}$ as a rotation in the plane spanned by the images of $u_1$ and $u_3$, and it annihilates the images of $u_2$ and $u_4$.
Hence the $G$-invariant metrics are
\[
g=a(u^1\circ u^1+u^3\circ u^3)+b\,u^2\circ u^2+2c\,u^2\circ u^4+d\,u^4\circ u^4,
\]
and they have neutral signature if and only if $bd-c^2>0$ and $ab<0$, i.e., if the two planes $\spannew\{u_1,u_3\}$ and $\spannew\{u_2,u_4\}$ are definite, with opposite signs.

Now, $\mathfrak{g}$ is the direct sum of the ideals $\spannew\{e_1,u_1,u_3\}$, which is isomorphic to $\mathfrak{so}(3)$, and $\spannew\{u_2,u_4\}$, and $\mathfrak{h}$ is contained in the first one.
Since the planes $\spannew\{u_1,u_3\}$ and $\spannew\{u_2,u_4\}$ are orthogonal with respect to $g$, the corresponding homogeneous space is locally isometric to a product of two surfaces with definite metrics.
The first one is a sphere with a metric of constant curvature, which is the homogeneous space of the pair $(\mathfrak{so}(3),\mathfrak{h})$, and the second one is a two-dimensional Lie group with a left-invariant metric.
Every such metric on a two-dimensional Lie group has constant curvature, so both factors are surfaces of constant curvature, and their product is locally symmetric.
\end{proof}

\subsection{The algebra $\spannew\{J_1+3J_2\}$}\label{se:double-rotation}
If $\mu=3$, the isotropy has no Lorentzian counterpart.
As in Proposition~\ref{pr:double-boost}, the eigenvalues of the isotropy action are in the proportion $1:2$, and the proof is analogous, with complex eigenvectors.

\begin{proposition}\label{pr:double-rotation}
Let $(\mathfrak{g},\mathfrak{h})$ be a pair with $\mathfrak{h}=\spannew\{e_1\}$, where $e_1$ acts on $\mathfrak{g}/\mathfrak{h}$ as $\frac12(J_1+3J_2)$, i.e., as an endomorphism which is diagonalizable over $\mathbb{C}$ with eigenvalues $\{2i,-i,i,-2i\}$.
Then there exists a subalgebra $\tilde{\mathfrak{m}}$ of $\mathfrak{g}$ such that $\mathfrak{g}=\mathfrak{h}\oplus\tilde{\mathfrak{m}}$.
\end{proposition}

\begin{proof}
As in the proof of Proposition~\ref{pr:double-boost}, the eigenvalues of $\operatorname{ad}(e_1)$ on $\mathfrak{g}$ are $\{0,2i,-i,i,-2i\}$.
Since they are different, $\operatorname{ad}(e_1)$ is diagonalizable over $\mathbb{C}$, each eigenspace $\mathfrak{g}^\lambda\subset\mathfrak{g}^{\mathbb{C}}$ is one-dimensional, and $\mathfrak{g}^0=\mathfrak{h}^{\mathbb{C}}$.
Let $z\in\mathfrak{g}^i$ and $w\in\mathfrak{g}^{2i}$ be non-zero elements.
Since $\operatorname{ad}(e_1)$ is a real endomorphism, their conjugates satisfy $\bar z\in\mathfrak{g}^{-i}$ and $\bar w\in\mathfrak{g}^{-2i}$, so $\{e_1,z,\bar z,w,\bar w\}$ is a basis of $\mathfrak{g}^{\mathbb{C}}$.

By Lemma~\ref{le:derivation}, $[z,w]=[\bar z,\bar w]=0$, the brackets $[z,\bar z]$ and $[w,\bar w]$ are multiples of $e_1$, and $[z,\bar w]=c\bar z$ for some $c\in\mathbb{C}$.
Moreover, since $\overline{[x,y]}=[\bar x,\bar y]$, we have $[\bar z,w]=\bar cz$, and the conjugate of $[z,\bar z]$ is $-[z,\bar z]$, so $[z,\bar z]$ is an imaginary multiple of the real element $e_1$, and the same holds for $[w,\bar w]$.
Therefore the non-zero brackets of these elements are determined by
\[
[z,\bar z]=iae_1,
\quad
[w,\bar w]=ibe_1,
\quad
[z,\bar w]=c\bar z,
\quad
[\bar z,w]=\bar cz,
\]
for some $a,b\in\mathbb{R}$.
The Jacobi identity for $(z,\bar z,w)$ reduces to $ia[e_1,w]=-2aw=0$, and for $(z,w,\bar w)$ to $ib[e_1,z]-c[\bar z,w]=-(b+|c|^2)z=0$, so that $a=0$ and $b=-|c|^2$.

Thus $\spannew_{\mathbb{C}}\{z,\bar z\}$ is an abelian ideal of $\mathfrak{g}^{\mathbb{C}}$.
If $c=0$, then $[w,\bar w]=0$, and we let $\tilde w=w$.
If $c\neq0$, replacing $w$ by $\bar c^{-1}w$ we may assume $c=1$, and then $b=-1$.
In this case we let $\tilde w=w+\frac12e_1$, whose conjugate is $\bar{\tilde w}=\bar w+\frac12e_1$, so that $[\tilde w,\bar{\tilde w}]=-ie_1-iw-i\bar w=-i(\tilde w+\bar{\tilde w})$.
In both cases, $\spannew_{\mathbb{C}}\{\tilde w,\bar{\tilde w}\}$ is a subalgebra, and hence so is $\spannew_{\mathbb{C}}\{z,\bar z,\tilde w,\bar{\tilde w}\}$, as $\spannew_{\mathbb{C}}\{z,\bar z\}$ is an ideal.
This subalgebra of $\mathfrak{g}^{\mathbb{C}}$ is invariant under conjugation and complementary to $\mathfrak{h}^{\mathbb{C}}$, so its real points form a subalgebra $\tilde{\mathfrak{m}}$ of $\mathfrak{g}$ with $\mathfrak{g}=\mathfrak{h}\oplus\tilde{\mathfrak{m}}$.
\end{proof}

By Section~\ref{se:Lie}, Propositions~\ref{pr:rotation},~\ref{pr:rotation-exceptional} and~\ref{pr:double-rotation} show that, if the isotropy acts on $\mathfrak{g}/\mathfrak{h}$ as $\spannew\{J_1+\mu J_2\}$ with $\mu\in\{1,3\}$, then $(M,g)$ is locally isometric to a neutral Lie group or locally symmetric.

\section{Nilpotent isotropy: the algebras $\spannew\{N_1+N_2\}$ and $\spannew\{N_1,N_2\}$}\label{se:null}
It remains to consider the subalgebras~(vii),~(viii) and~(ix) of Lemma~\ref{le:list}, i.e., $\spannew\{N_1+N_2\}$, $\spannew\{N_1,N_2\}$ and $\spannew\{N_1\}$, all of whose elements are nilpotent.
All the exceptional spaces of the Main Theorem arise from these isotropy algebras.
The first two are considered in this section, and the third one, which has no Lorentzian counterpart, in Section~\ref{se:N1}.

\subsection{The algebra $\spannew\{N_1+N_2\}$}\label{se:141}
Let $\mathfrak{h}=\spannew\{e_1\}$, where $e_1$ acts on $\mathfrak{g}/\mathfrak{h}$ as $N_1+N_2$, i.e., as a nilpotent endomorphism with Jordan blocks of sizes $3$ and $1$.
Thus the isotropy acts on $\mathfrak{g}/\mathfrak{h}$ as a null rotation of $\mathfrak{so}(1,3)$, and the following two results of~\cite{GGRV} apply (see Section~\ref{se:Lie}).

\begin{proposition}[{\cite[Proposition~6.2 and Lemma~6.1]{GGRV}}]\label{pr:null-reductive}
Let $(\mathfrak{g},\mathfrak{h})$ be a reductive pair such that $\mathfrak{h}$ is spanned by an element $e_1$ which acts on $\mathfrak{g}/\mathfrak{h}$ as a nilpotent endomorphism with Jordan blocks of sizes $3$ and $1$.
Then either $\mathfrak{h}$ admits a complementary subalgebra, or $\mathfrak{g}$ is determined in a basis $\{e_1,u_1,u_2,u_3,u_4\}$ by
\begin{equation}\label{eq: null family}
\begin{array}{lll}
[e_1,u_2]=u_1,
&
[e_1,u_3]=u_2,
&
[u_1,u_3]=\eta_1u_1,
\\
\noalign{\smallskip}
\multicolumn{2}{l}{[u_2,u_3]=re_1+\eta_1u_2+\gamma_1u_4,}
&
[u_3,u_4]=\gamma_3u_1+pu_4,
\end{array}
\end{equation}
for some $r,p,\eta_1,\gamma_1,\gamma_3\in\mathbb{R}$.
\end{proposition}

\begin{proposition}[{\cite[Proposition~6.3]{GGRV}}]\label{pr:null-non-reductive}
Let $(\mathfrak{g},\mathfrak{h})$ be a non-reductive pair such that $\mathfrak{h}$ is spanned by an element $e_1$ which acts on $\mathfrak{g}/\mathfrak{h}$ as a nilpotent endomorphism with Jordan blocks of sizes $3$ and $1$.
Then either the pair $(\mathfrak{g},\mathfrak{h})$ is admissible, or $\mathfrak{g}$ is determined in a basis $\{e_1,u_1,u_2,u_3,u_4\}$ by
\begin{equation}\label{eq: null non-reductive}
\begin{array}{lll}
[e_1,u_2]=u_1, & [e_1,u_3]=u_2, & [e_1,u_4]=e_1,\\
\noalign{\smallskip}
[u_1,u_4]=2u_1, & [u_2,u_3]=-e_1, & [u_2,u_4]=u_2 .
\end{array}
\end{equation}
\end{proposition}

In Propositions~\ref{pr:null-reductive} and~\ref{pr:null-non-reductive}, the basis $\{e_1,u_1,u_2,u_3,u_4\}$ of $\mathfrak{g}$ is adapted to the Jordan form of the isotropy action, and it is not the one of Section~\ref{se:subalgebras}.
Indeed, if $\{u_1,u_2,u_3,u_4\}$ denotes for a moment the basis of $\mathbb{R}^{2,2}$ fixed there, then $N_1+N_2$ maps $u_4$ to $u_2+u_3$ and $u_2+u_3$ to $2u_1$, and it annihilates $u_1$ and $u_2-u_3$.
Hence the isotropy acts on the images $\bar u_1$, $\bar u_2$, $\bar u_3$ and $\bar u_4$ in $\mathfrak{g}/\mathfrak{h}$ of the elements $u_1$, $u_2$, $u_3$ and $u_4$ as $N_1+N_2$ acts on $2u_1$, $u_2+u_3$, $u_4$ and $u_2-u_3$, respectively, which is the same basis as in Section~\ref{se:hyperbolic-two}.

By Propositions~\ref{pr:null-reductive} and~\ref{pr:null-non-reductive}, it only remains to consider the pairs given by~\eqref{eq: null family} and by~\eqref{eq: null non-reductive}.
In both cases the endomorphism of $\mathfrak{g}/\mathfrak{h}$ induced by $\operatorname{ad}(e_1)$ is determined by $\bar u_2\mapsto\bar u_1$ and $\bar u_3\mapsto\bar u_2$, so the $G$-invariant metrics of neutral signature are
\begin{equation}\label{eq:null-metrics}
g=a(2u^1\circ u^3-u^2\circ u^2)+b\,u^3\circ u^3+2c\,u^3\circ u^4+d\,u^4\circ u^4,
\end{equation}
with $ad>0$.
In the proof of~\cite[Lemma~6.1]{GGRV}, the Lorentzian metrics are given by the same formula, with $a<0<d$.
Hence the corresponding homogeneous spaces must be identified again.

\subsubsection{The reductive pairs}\label{se:141-reductive}
We first consider the pairs given by~\eqref{eq: null family}.

\begin{proposition}\label{pr:null-family}
Let $(\mathfrak{g},\mathfrak{h})$ be one of the pairs given by~\eqref{eq: null family}.
\begin{enumerate}
\item[(i)] The isotropy algebra $\mathfrak{h}$ admits a complementary subalgebra in $\mathfrak{g}$ if and only if $\gamma_1\neq0$ or $\eta_1^2+4r\geq0$.
\item[(ii)] If $\gamma_1=0$ and $\eta_1^2+4r<0$, then the corresponding homogeneous spaces are locally homothetic to
\[
g=2\,dx^+\circ dx^-+\frac{a_1(x^1)^2-a_2(x^2)^2}{(x^+)^{2\varepsilon}}\,dx^+\circ dx^++dx^1\circ dx^1-dx^2\circ dx^2 ,
\]
which is a regular plane wave on $\mathbb{R}^4$ with $(\varepsilon,a_1,a_2)=(0,r,p^2)$ if $\eta_1=0$, and a singular plane wave on $x^+>0$ with $(\varepsilon,a_1,a_2)=\big(1,\eta_1^{-2}r,\eta_1^{-2}p(p+\eta_1)\big)$ if $\eta_1\neq0$ (Section~\ref{se:plane-waves-prelim}).
\end{enumerate}
\end{proposition}

\begin{proof}
Let $\tilde{\mathfrak m}$ be a complement of $\mathfrak{h}$.
Since $\dim\tilde{\mathfrak m}=4$ and $\tilde{\mathfrak m}\cap\mathfrak{h}=0$, for $i=1,\dots,4$ there is a unique $t_i\in\mathbb{R}$ such that $\tilde u_i=u_i+t_ie_1$ belongs to $\tilde{\mathfrak m}$.
These elements span $\tilde{\mathfrak m}$.
If $\tilde{\mathfrak m}$ is a subalgebra, then it contains $[\tilde u_1,\tilde u_2]=t_1u_1$.
Hence it also contains $t_1\tilde u_1-t_1u_1=t_1^2e_1$, so $t_1=0$.
In this case, a straightforward calculation shows that the brackets $[\tilde u_i,\tilde u_j]$ belong to $\tilde{\mathfrak m}$ if and only if
\[
t_2^2+\eta_1t_2+\gamma_1t_4=r,
\quad
t_4(t_2-p)=0 .
\]
If $\gamma_1\neq0$, then $t_2=p$ and $t_4=\gamma_1^{-1}(r-p^2-\eta_1p)$ is a solution.
If $\gamma_1=0$, then the first equation has a real solution $t_2$ if and only if $\eta_1^2+4r\geq0$, and then $t_4=0$ satisfies the second one.
This shows~(i).

To prove~(ii), assume that $\gamma_1=0$ and $\eta_1^2+4r<0$.
The linear maps which fix $e_1$, $u_1$, $u_2$ and $u_4$ and map $u_3$ to $u_3+xu_1+yu_4$, with $x,y\in\mathbb{R}$, are automorphisms of $\mathfrak{g}$ which preserve $\mathfrak{h}$.
They transform the metric~\eqref{eq:null-metrics} into the one with parameters $(a,b+2ax+2cy+dy^2,c+dy,d)$.
Hence every $G$-invariant metric is locally isometric to one with $b=c=0$.

Let $\varepsilon$, $a_1$ and $a_2$ be as in the statement, and let $\varrho=1$ if $\eta_1=0$ and $\varrho=\eta_1$ if $\eta_1\neq0$.
In both cases $\eta_1=\varepsilon\varrho$, $a_1=\varrho^{-2}r$ and $a_2=\varrho^{-2}p(p+\varepsilon\varrho)$.
Let $\{n_1,n_2\}$ be the standard basis of $\mathbb{R}^2$, so that $\langle n_1,n_1\rangle=1$, $\langle n_2,n_2\rangle=-1$ and $\langle n_1,n_2\rangle=0$, and let $A_0n_1=a_1n_1$ and $A_0n_2=a_2n_2$.
Then $\langle A_0\vec x,\vec x\rangle=a_1(x^1)^2-a_2(x^2)^2$, so the metric in~(ii) is the regular or singular wave determined by $F=0$ and $A_0$.
Let $\mathfrak{k}$ be the Lie algebra of Killing vector fields in Lemma~\ref{le:pw-pair} for this wave.
Since $F=0$, by~\eqref{eq:pw-pair} the non-zero brackets of the fields $\partial_-$, $\xi$, $E_{n_i}$ and $U_{n_i}$ are determined by
\[
\begin{array}{ll}
[E_{n_1},U_{n_1}]=-[E_{n_2},U_{n_2}]=\partial_-,
&
[\xi,\partial_-]=\varepsilon\,\partial_-,
\\
\noalign{\smallskip}
[\xi,E_{n_i}]=U_{n_i},
&
[\xi,U_{n_i}]=\varepsilon\,U_{n_i}+a_iE_{n_i},\quad i=1,2 .
\end{array}
\]
Let $\zeta=\varrho\,(a^{-1}d)^{1/2}$, and consider the linear map $\psi\colon\mathfrak{g}\to\mathfrak{k}$ given by
\[
\begin{array}{lll}
\psi(e_1)=E_{n_1},
&
\psi(u_1)=\varrho\,\partial_-,
&
\psi(u_2)=\varrho\,U_{n_1},
\\
\noalign{\smallskip}
\psi(u_3)=-\varrho\,\xi-\zeta^{-1}\gamma_3\varrho E_{n_2},
&
\multicolumn{2}{l}{\psi(u_4)=\zeta\big(U_{n_2}-(\varepsilon+\varrho^{-1}p)E_{n_2}\big) .}
\end{array}
\]
These brackets and~\eqref{eq: null family} show that $\psi$ is a homomorphism of Lie algebras, and it is injective by Lemma~\ref{le:pw-pair}.
Moreover, $\psi(e_1)$ belongs to the isotropy algebra $\mathfrak{k}_p$, and the values at $p$ of $\psi(u_1),\dots,\psi(u_4)$ are $\varrho\,\partial_-$, $\varrho\,\partial_1$, $-\varrho\,\partial_+$ and $\zeta\,\partial_2$.
Hence they span the tangent space, and, by Lemma~\ref{le:pw-pair}, the inner product induced by $\psi$ on $\mathfrak{g}/\mathfrak{h}$ is $-\varrho^2(2u^1\circ u^3-u^2\circ u^2)-\zeta^2u^4\circ u^4$.
Since $\zeta^2=\varrho^2a^{-1}d$, this is $-\varrho^2a^{-1}$ times the metric~\eqref{eq:null-metrics} with $b=c=0$, and~(ii) follows from Lemma~\ref{le:identify}.
\end{proof}

By Section~\ref{se:plane-waves-prelim}, the regular plane waves in Proposition~\ref{pr:null-family}-(ii) are locally symmetric.
For the singular ones, $a_1+\frac14=\frac{\eta_1^2+4r}{4\eta_1^2}<0$ and $a_2+\frac14=\big(\eta_1^{-1}p+\frac12\big)^2\geq0$, so $a_1\neq a_2$ and $\min\{a_1,a_2\}=a_1<-\frac14$.
Hence the singular plane waves in Proposition~\ref{pr:null-family}-(ii) are spaces in the Main Theorem~(a), with $h=a_1(x^1)^2-a_2(x^2)^2$ and $a_1<-\frac14\leq a_2$.

\subsubsection{The non-reductive pair}\label{se:gkappa}
Let now $(\mathfrak{g},\mathfrak{h})$ be the pair given by~\eqref{eq: null non-reductive} (the pair $1.4^1(4)$ in Komrakov's list~\cite{Komrakov}).
Under the change of basis $(z_1,z_2,z_3,z_4,z_5)=(-u_1,u_2,e_1,u_4,u_3)$, it becomes the pair A3 with $\varepsilon=1$ of~\cite[Theorem~2.3]{FR}, with isotropy algebra $\spannew\{z_3\}$.
For every $\kappa\in\mathbb{R}$, consider on the half-space $\mathbb{R}^4_+=\{x^2>0\}$ of $\mathbb{R}^4$, with coordinates $(x^+,x^-,x^1,x^2)$, the metric
\begin{equation}\label{eq:gkappa}
g_\kappa=\frac{1}{(x^2)^2}\Big(2dx^+\circ dx^-+\big((x^1)^2+\kappa(x^2)^2\big)dx^+\circ dx^+-dx^1\circ dx^1+dx^2\circ dx^2\Big),
\end{equation}
which is the metric of the Main Theorem~(c) when $\kappa\neq-1$.

\begin{proposition}\label{pr:gkappa-realization}
Let $(\mathfrak{g},\mathfrak{h})$ be the pair given by~\eqref{eq: null non-reductive}.
Every homogeneous space of neutral signature corresponding to $(\mathfrak{g},\mathfrak{h})$ is locally homothetic to $(\mathbb{R}^4_+,g_\kappa)$ for some $\kappa\in\mathbb{R}$, where $g_\kappa$ is the metric~\eqref{eq:gkappa}.
Conversely, for every $\kappa\in\mathbb{R}$, $(\mathbb{R}^4_+,g_\kappa)$ is a homogeneous space corresponding to this pair.
\end{proposition}

\begin{proof}
We adapt the proof of~\cite[Proposition~8.1]{GGRV}, where the same pair is considered with Lorentzian metrics.
The maps
\begin{equation}\label{eq:gkappa-automorphisms}
\begin{array}{l}
(e_1,u_1,u_2,u_3,u_4)\mapsto\bigl(\alpha e_1,\ \sigma\alpha^2u_1,\ \sigma\alpha(u_2+\gamma u_1),
\\
\noalign{\smallskip}
\phantom{(e_1,u_1,u_2,u_3,u_4)\mapsto\bigl(}
\sigma(u_3+\gamma u_2+\tfrac12\gamma^2u_1),\ u_4+\gamma e_1+\beta u_1\bigr),
\end{array}
\end{equation}
with $\alpha\neq0$, $\sigma=\pm1$ and $\beta,\gamma\in\mathbb{R}$, are automorphisms of $\mathfrak{g}$ preserving $\mathfrak{h}$, as one checks directly.
Each of them induces a linear map of $\mathfrak{g}/\mathfrak{h}$ which transforms the metric~\eqref{eq:null-metrics} with parameters $(a,b,c,d)$ into the one with parameters $(\alpha^2a,b,\sigma(c+\beta a),d)$.
As the metric is locally determined by the pair and by the inner product on $\mathfrak{g}/\mathfrak{h}$ (Section~\ref{se:preliminaries}), the corresponding homogeneous spaces are locally isometric.
For $\sigma=1$, $\gamma=0$, $\beta=-a^{-1}c$ and $\alpha=\sqrt{a^{-1}d}$, the latter parameters are $(d,b,0,d)$, and this metric is $d$ times the one with parameters $(1,\kappa,0,1)$, where $\kappa=d^{-1}b$.
Hence every homogeneous space corresponding to $(\mathfrak{g},\mathfrak{h})$ is locally homothetic to one whose metric has parameters $(1,\kappa,0,1)$ for some $\kappa\in\mathbb{R}$.

It remains to show that, for every $\kappa\in\mathbb{R}$, $(\mathbb{R}^4_+,g_\kappa)$ is a homogeneous space corresponding to $(\mathfrak{g},\mathfrak{h})$ whose metric has parameters $(1,\kappa,0,1)$.
Consider on $\mathbb{R}^4_+$ the vector fields
\[
\begin{array}{ll}
e_1=\sin x^+\,\partial_1+x^1\cos x^+\,\partial_-,
&
u_2=-\cos x^+\,\partial_1+x^1\sin x^+\,\partial_-,
\\
\noalign{\smallskip}
u_1=\partial_-,\qquad u_3=\partial_+,
&
u_4=2x^-\partial_-+x^1\partial_1+x^2\partial_2 .
\end{array}
\]
They are Killing vector fields of $g_\kappa$.
Indeed, $u_1$ and $u_3$ are Killing vector fields, since the coefficients of $g_\kappa$ do not depend on $x^-$ and $x^+$, and so is $u_4$, as its flow is given by the dilations $(x^+,x^-,x^1,x^2)\mapsto(x^+,e^{2t}x^-,e^tx^1,e^tx^2)$, which preserve $g_\kappa$.
Finally, $e_1$ and $u_2$ are the Killing vector fields $X_\varphi$ of Section~\ref{se:plane-waves-prelim}, with $\varphi=(\sin x^+,0)$ and $\varphi=(-\cos x^+,0)$, for the regular plane wave $(x^2)^2g_\kappa$.
They preserve the function $x^2$, so they are also Killing vector fields of $g_\kappa$.
Their brackets are those of~\eqref{eq: null non-reductive}, which justifies the notation, and we identify $\mathfrak{g}$ with their span.

These fields are complete, since their flows can be written explicitly.
They also span every tangent space, since $\sin x^+\,e_1-\cos x^+\,u_2=\partial_1$ and $x^2>0$, so $(\mathbb{R}^4_+,g_\kappa)$ is homogeneous.
Moreover, $e_1$ vanishes at $p=(0,0,0,1)$, where $u_1$, $u_2$, $u_3$ and $u_4$ are equal to $\partial_-$, $-\partial_1$, $\partial_+$ and $\partial_2$, respectively.
These four vectors are linearly independent, so the isotropy algebra of $\mathfrak{g}$ at $p$ is $\mathfrak{h}=\spannew\{e_1\}$.
Hence $(\mathbb{R}^4_+,g_\kappa)$ is a homogeneous space corresponding to $(\mathfrak{g},\mathfrak{h})$, whose metric is the invariant metric with $(a,b,c,d)=(1,\kappa,0,1)$.
\end{proof}

\begin{remark}\label{re:gkappa}\rm
Up to the conformal factor $(x^2)^{-2}$, the metric $g_\kappa$ is the regular plane wave
\[
2\,dx^+\circ dx^-+\big((x^1)^2+\kappa(x^2)^2\big)dx^+\circ dx^+-dx^1\circ dx^1+dx^2\circ dx^2 ,
\]
determined by $F=0$ and the endomorphism $A_0$ with $\langle A_0\vec x,\vec x\rangle=(x^1)^2+\kappa(x^2)^2$, where $\langle\vec x,\vec x\rangle=-(x^1)^2+(x^2)^2$.
This wave is locally symmetric, and it is locally conformally flat exactly when $\kappa=-1$ (Section~\ref{se:plane-waves-prelim}), so $g_\kappa$ is locally conformally flat exactly when $\kappa=-1$.
A direct calculation gives the Ricci tensor $\rho=-3g_\kappa+(\kappa+1)dx^+\circ dx^+$.
As $dx^+$ is null, $g_\kappa$ has scalar curvature $\tau=-12$, and it is Einstein precisely when $\kappa=-1$.
Then it is also locally conformally flat, and hence it has constant sectional curvature.
\end{remark}

Summarizing, if the isotropy acts on $\mathfrak{g}/\mathfrak{h}$ as $\spannew\{N_1+N_2\}$, then $(M,g)$ is locally isometric to a neutral Lie group, or it is locally symmetric, or it is locally homothetic to a plane wave or to $(\mathbb{R}^4_+,g_\kappa)$ for some $\kappa\neq-1$.

\subsection{The algebra $\spannew\{N_1,N_2\}$}\label{se:N1N2}
Let $\mathfrak{h}=\spannew\{e_1,e_2\}$, where $e_1$ and $e_2$ act on $\mathfrak{g}/\mathfrak{h}$ as $N_1$ and $N_2$, respectively, so that $\mathfrak{h}$ is abelian.
In the basis $\{\bar u_1,\bar u_2,\bar u_3,\bar u_4\}$ of $\mathfrak{g}/\mathfrak{h}$ corresponding to the basis of Section~\ref{se:subalgebras}, the endomorphisms induced by $\operatorname{ad}(e_1)$ and $\operatorname{ad}(e_2)$ are determined by $\bar u_3\mapsto\bar u_1$, $\bar u_4\mapsto\bar u_2$ and by $\bar u_2\mapsto\bar u_1$, $\bar u_4\mapsto\bar u_3$, respectively.
In particular, the first one annihilates $\bar u_1$ and $\bar u_2$, and the second one annihilates $\bar u_1$ and $\bar u_3$.
Hence the $G$-invariant metrics are
\begin{equation}\label{eq:two-null-metrics}
g=2a(u^1\circ u^4-u^2\circ u^3)+d\,u^4\circ u^4,
\end{equation}
with $a\neq0$, and all of them have neutral signature.
Reductive and non-reductive pairs are treated separately.

\subsubsection{Reductive pairs}\label{se:N1N2-reductive}
\begin{proposition}\label{pr: two null admissible}
Let $(\mathfrak{g},\mathfrak{h})$ be a reductive pair whose isotropy acts on $\mathfrak{g}/\mathfrak{h}$ as $\spannew\{N_1,N_2\}$.
Then the corresponding homogeneous spaces are locally homothetic to regular or singular plane waves.
Conversely, the pair $(\mathfrak{k},\mathfrak{k}_p)$ of every regular or singular plane wave (Lemma~\ref{le:pw-pair}) is reductive, and its isotropy acts on $\mathfrak{k}/\mathfrak{k}_p$ as $\spannew\{N_1,N_2\}$.
\end{proposition}

\begin{proof}
We first determine the brackets of $\mathfrak{g}$ in a suitable basis, and then we identify $(\mathfrak{g},\mathfrak{h})$ with the pair $(\mathfrak{k},\mathfrak{k}_p)$ of a regular or singular plane wave (Lemma~\ref{le:pw-pair}), in such a way that the metric of the wave corresponds to a multiple of the given invariant metric.

Let $\mathfrak{m}$ be an $\operatorname{ad}(\mathfrak{h})$-invariant complement of $\mathfrak{h}$, so that $\operatorname{ad}(e_1)$ and $\operatorname{ad}(e_2)$ act on $\mathfrak{m}\cong\mathfrak{g}/\mathfrak{h}$ as on $\mathfrak{g}/\mathfrak{h}$.
Lifting $\bar u_1,\dots,\bar u_4$ to $u_1,\dots,u_4\in\mathfrak{m}$, we obtain a basis $\{e_1,e_2,u_1,\dots,u_4\}$ of $\mathfrak{g}$ in which the non-zero brackets of $e_1$ and $e_2$ with $\mathfrak{m}$ are
\begin{equation}\label{eq: two null isotropy}
[e_1,u_3]=u_1,
\quad
[e_1,u_4]=u_2,
\quad
[e_2,u_2]=u_1,
\quad
[e_2,u_4]=u_3 .
\end{equation}

As $\operatorname{ad}(e_1)$ and $\operatorname{ad}(e_2)$ are derivations, \eqref{eq: two null isotropy} gives
\[
\begin{array}{ll}
[e_1,[u_2,u_4]]=0,
&
[e_2,[u_2,u_4]]=[u_1,u_4]+[u_2,u_3],
\\
\noalign{\smallskip}
[e_2,[u_3,u_4]]=0,
&
[e_1,[u_3,u_4]]=[u_1,u_4]-[u_2,u_3] .
\end{array}
\]
Hence $[u_2,u_4]$ belongs to the kernel of $\operatorname{ad}(e_1)$, which is $\mathfrak{h}\oplus\spannew\{u_1,u_2\}$, and $[u_3,u_4]$ belongs to the kernel of $\operatorname{ad}(e_2)$, which is $\mathfrak{h}\oplus\spannew\{u_1,u_3\}$.
Replacing $u_4$ by $u_4+x_1e_1+x_2e_2$ for suitable $x_1,x_2\in\mathbb{R}$, which does not affect~\eqref{eq: two null isotropy}, we may further assume that $[u_2,u_4]$ and $[u_3,u_4]$ have no $u_1$-component.
Thus $[u_2,u_4]=\alpha_1e_1+\alpha_2e_2+su_2$ and $[u_3,u_4]=\beta_1e_1+\beta_2e_2+tu_3$ for some $s,t,\alpha_i,\beta_i\in\mathbb{R}$, and the identities above give $[u_1,u_4]=\frac12(s+t)u_1$ and $[u_2,u_3]=\frac12(s-t)u_1$.
Applying $\operatorname{ad}(e_1)$ and $\operatorname{ad}(e_2)$ to $[u_1,u_4]$, it follows that $[u_1,u_2]=[u_1,u_3]=0$.

If $s+t\neq0$, replacing each $u_i$ by $2(s+t)^{-1}u_i$, which preserves~\eqref{eq: two null isotropy} and the form of the brackets above, and multiplies the parameters $a$ and $d$ of the metrics~\eqref{eq:two-null-metrics} by the positive constant $4(s+t)^{-2}$, we may assume $s+t=2$.
Let $\varepsilon=\frac12(s+t)$ and $f=\frac14(t-s)$, so that $\varepsilon=0$ if $s+t=0$ and $\varepsilon=1$ otherwise.
Then $s=\varepsilon-2f$ and $t=\varepsilon+2f$, so the non-zero brackets of the elements of the basis are
\begin{equation}\label{eq:two-null-brackets}
\begin{array}{ll}
\multicolumn{2}{l}{[e_1,u_3]=u_1,\quad[e_1,u_4]=u_2,\quad[e_2,u_2]=u_1,\quad[e_2,u_4]=u_3,}
\\
\noalign{\smallskip}
[u_1,u_4]=\varepsilon u_1,
&
[u_2,u_4]=\alpha_1e_1+\alpha_2e_2+(\varepsilon-2f)u_2,
\\
\noalign{\smallskip}
[u_2,u_3]=-2fu_1,
&
[u_3,u_4]=\beta_1e_1+\beta_2e_2+(\varepsilon+2f)u_3,
\end{array}
\end{equation}
and the Jacobi identity for $(u_2,u_3,u_4)$ gives $\alpha_1-\beta_2=2\varepsilon f$.

Let $\{f_1,f_2\}$ be a basis of $\mathbb{R}^2$ whose only non-zero product is $\langle f_1,f_2\rangle=1$.
Let $F$ and $B$ be the endomorphisms of $\mathbb{R}^2$ given by $Ff_1=ff_1$, $Ff_2=-ff_2$, $Bf_1=\alpha_1f_1+\alpha_2f_2$ and $Bf_2=\beta_1f_1+\beta_2f_2$, and let $A_0=B-\varepsilon F+F^2$.
Then $F$ is skew-adjoint, and $A_0$ is self-adjoint, since $\alpha_1-\beta_2=2\varepsilon f$ and $F^2=f^2\operatorname{Id}$.

Let $\mathfrak{k}$ be the Lie algebra of Killing vector fields in Lemma~\ref{le:pw-pair} for the plane wave determined by $(F,A_0)$, which is regular if $\varepsilon=0$ and singular if $\varepsilon=1$.
If $A_0$ is a multiple of the identity, we keep the endomorphism $F$ above in the definition of $\mathfrak{k}$ (Section~\ref{se:plane-waves-prelim}).
Consider the linear map $\psi\colon\mathfrak{g}\to\mathfrak{k}$ given by
\[
\psi(e_i)=E_{f_i},
\quad
\psi(u_1)=\partial_-,
\quad
\psi(u_2)=U_{f_1},
\quad
\psi(u_3)=U_{f_2},
\quad
\psi(u_4)=-\xi+\tfrac{d}{2a}\partial_-.
\]
By~\eqref{eq:pw-pair}, $[U_{f_1},U_{f_2}]=-2f\,\partial_-$, $[\xi,U_{f_1}]=(\varepsilon-2f)U_{f_1}+E_{Bf_1}$ and $[\xi,U_{f_2}]=(\varepsilon+2f)U_{f_2}+E_{Bf_2}$.
It follows from~\eqref{eq:pw-pair} that the images under $\psi$ of the elements of the basis satisfy the brackets~\eqref{eq:two-null-brackets}, and by Lemma~\ref{le:pw-pair} they form a basis of $\mathfrak{k}$.
Hence $\psi$ is an isomorphism of Lie algebras which maps $\mathfrak{h}$ onto $\mathfrak{k}_p$.
Moreover, by Lemma~\ref{le:pw-pair}, the inner product induced by $\psi$ on $\mathfrak{g}/\mathfrak{h}$ is $-2(u^1\circ u^4-u^2\circ u^3)-\frac da\,u^4\circ u^4$, which is a multiple of the metric~\eqref{eq:two-null-metrics}.
Hence the first assertion follows from Lemma~\ref{le:identify}.
Conversely, by~\eqref{eq:pw-pair}, for every regular or singular plane wave the complement $\mathfrak{m}$ of $\mathfrak{k}_p$ in Lemma~\ref{le:pw-pair} is $\operatorname{ad}(\mathfrak{k}_p)$-invariant, and $E_{f_1}$ and $E_{f_2}$ act on it as $N_1$ and $N_2$ in the basis $\{\partial_-,U_{f_1},U_{f_2},-\xi\}$.
\end{proof}

\subsubsection{Non-reductive pairs}\label{se:N1N2-non-reductive}
\begin{proposition}\label{pr: two null admissible non-reductive}
Let $(\mathfrak{g},\mathfrak{h})$ be a non-reductive pair whose isotropy acts on $\mathfrak{g}/\mathfrak{h}$ as $\spannew\{N_1,N_2\}$.
Then there exists a subalgebra $\tilde{\mathfrak{m}}$ of $\mathfrak{g}$ such that $\mathfrak{g}=\mathfrak{h}\oplus\tilde{\mathfrak{m}}$.
\end{proposition}

\begin{proof}
As $\mathfrak{h}$ is abelian, $\operatorname{ad}(e_1)$ and $\operatorname{ad}(e_2)$ are commuting derivations of $\mathfrak{g}$ vanishing on $\mathfrak{h}$.
Choose $u_4\in\mathfrak{g}$ projecting onto $\bar u_4$, and put $u_2=[e_1,u_4]$, $u_3=[e_2,u_4]$ and $u_1=[e_1,u_3]=[e_2,u_2]$.
By the isotropy action described in Section~\ref{se:N1N2}, $u_1$, $u_2$ and $u_3$ project onto $\bar u_1$, $\bar u_2$ and $\bar u_3$, and $[e_1,u_2]$ and $[e_2,u_3]$ belong to $\mathfrak{h}$.
Hence $[e_1,u_1]=[e_1,[e_2,u_2]]=[e_2,[e_1,u_2]]=0$ and $[e_2,u_1]=[e_2,[e_1,u_3]]=[e_1,[e_2,u_3]]=0$.

Now write $[e_1,u_2]=\alpha e_1+\beta e_2$.
Then $[e_1,[u_2,u_4]]=[[e_1,u_2],u_4]+[u_2,[e_1,u_4]]=\alpha u_2+\beta u_3$, since $[e_1,u_4]=u_2$ and $[e_2,u_4]=u_3$.
On the other hand, since $\operatorname{ad}(e_1)$ vanishes on $\mathfrak{h}$ and on $u_1$, its image is spanned by $[e_1,u_2]\in\mathfrak{h}$, $[e_1,u_3]=u_1$ and $[e_1,u_4]=u_2$.
As $\alpha u_2+\beta u_3$ belongs to this image, $\beta=0$, so $[e_1,u_2]$ is a multiple of $e_1$.
Analogously, $[e_2,u_3]$ is a multiple of $e_2$.
Hence, in the basis $\{e_1,e_2,u_1,\dots,u_4\}$ of $\mathfrak{g}$, the possibly non-zero brackets of $e_1$ and $e_2$ with $u_1,\dots,u_4$ are
\begin{equation}\label{eq: two null isotropy non-reductive}
\begin{array}{lll}
[e_1,u_2]=2\zeta_1e_1,
&
[e_1,u_3]=u_1,
&
[e_1,u_4]=u_2,
\\
\noalign{\smallskip}
[e_2,u_2]=u_1,
&
[e_2,u_3]=2\zeta_2e_2,
&
[e_2,u_4]=u_3,
\end{array}
\end{equation}
for some $\zeta_1,\zeta_2\in\mathbb{R}$.
Moreover, $\zeta_1$ and $\zeta_2$ cannot both vanish, since otherwise $\spannew\{u_1,u_2,u_3,u_4\}$ would be an $\operatorname{ad}(\mathfrak{h})$-invariant complement of $\mathfrak{h}$ and the pair would be reductive.

Interchanging $e_1$ with $e_2$ and $u_2$ with $u_3$ preserves~\eqref{eq: two null isotropy non-reductive}, up to interchanging $\zeta_1$ and $\zeta_2$.
Since $(\zeta_1,\zeta_2)\neq(0,0)$, we may thus assume $\zeta_1\neq0$.
The Jacobi identity for the triples which contain $e_1$ or $e_2$, together with $(u_1,u_2,u_4)$, gives
\[
\begin{array}{ll}
[u_1,u_2]=2\zeta_1\zeta_2e_1+\zeta_1u_1,
&
[u_1,u_3]=2\zeta_1\zeta_2e_2+\zeta_2u_1,
\\
\noalign{\smallskip}
[u_1,u_4]=\zeta_2u_2+\zeta_1u_3,
&
[u_2,u_3]=-\zeta_2u_2+\zeta_1u_3,
\\
\noalign{\smallskip}
[u_2,u_4]=a_1e_1+a_2e_2+a_3u_1+2\zeta_1u_4,
&
[u_3,u_4]=b_1e_1+b_2e_2+b_3u_1+2\zeta_2u_4,
\end{array}
\]
for some $a_i,b_i\in\mathbb{R}$.
Replacing $u_4$ by $u_4+x_0u_1+x_1e_1+x_2e_2$, with $x_i\in\mathbb{R}$, does not change $u_1$, $u_2$ and $u_3$, and it preserves~\eqref{eq: two null isotropy non-reductive} and the form of the brackets above.
It changes $a_1$, $a_2$ and $a_3$ into $a_1-2\zeta_1(\zeta_2x_0+2x_1)$, $a_2-2\zeta_1x_2$ and $a_3-3\zeta_1x_0-x_2$, so we may assume $a_1=a_2=a_3=0$.
Then the Jacobi identity for $(u_2,u_3,u_4)$ gives $\zeta_1b_2=0$, $b_2+4\zeta_1b_3=0$ and $\zeta_1(5b_1+2\zeta_2b_3)=0$, so $b_1=b_2=b_3=0$.
Hence $\spannew\{u_2,u_3,u_4\}$ is a subalgebra of $\mathfrak{g}$, and, by~\eqref{eq: two null isotropy non-reductive} and the brackets above, $\tilde u_1=u_1-\zeta_2e_1-\zeta_1e_2$ commutes with $u_2$, $u_3$ and $u_4$.
Therefore $\tilde{\mathfrak{m}}=\spannew\{\tilde u_1,u_2,u_3,u_4\}$ is a subalgebra of $\mathfrak{g}$ with $\mathfrak{g}=\mathfrak{h}\oplus\tilde{\mathfrak{m}}$.
\end{proof}

Summarizing, if the isotropy acts on $\mathfrak{g}/\mathfrak{h}$ as $\spannew\{N_1,N_2\}$, then $(M,g)$ is locally isometric to a neutral Lie group or locally homothetic to a plane wave.

\section{Nilpotent isotropy: the algebra $\spannew\{N_1\}$}\label{se:N1}
In this section the isotropy acts on $\mathfrak{g}/\mathfrak{h}$ as the subalgebra~(ix) of Lemma~\ref{le:list}, i.e., as $\spannew\{N_1\}$.
This isotropy algebra has no Lorentzian counterpart.
It gives rise to the three spaces in the Main Theorem~(b), and also to some locally symmetric spaces, singular plane waves and neutral Lie groups.
Finally, in Section~\ref{se:proof-reduction} we collect the results of Sections~\ref{se:criterion}--\ref{se:N1} and complete the proof of Theorem~\ref{main:homogeneous}.

Let $\mathfrak{h}=\spannew\{e_1\}$, where $e_1$ acts on $\mathfrak{g}/\mathfrak{h}$ as $N_1$, i.e., the endomorphism of $\mathfrak{g}/\mathfrak{h}$ induced by $\operatorname{ad}(e_1)$ has rank two and its square vanishes.
In the basis $\{\bar u_1,\bar u_2,\bar u_3,\bar u_4\}$ of $\mathfrak{g}/\mathfrak{h}$ corresponding to the basis of Section~\ref{se:subalgebras}, this endomorphism is determined by $\bar u_3\mapsto\bar u_1$, $\bar u_4\mapsto\bar u_2$.
In particular, it annihilates $\bar u_1$ and $\bar u_2$.
Hence the $G$-invariant metrics are
\begin{equation}\label{eq:N1-metrics}
g=2a(u^1\circ u^4-u^2\circ u^3)+b\,u^3\circ u^3+2c\,u^3\circ u^4+d\,u^4\circ u^4,
\end{equation}
with $a\neq0$, and all of them have neutral signature.
As in Section~\ref{se:N1N2}, reductive and non-reductive pairs are treated separately.

\subsection{Reductive pairs}\label{se:N1-reductive}
For a reductive pair, let $\mathfrak{m}$ be an $\operatorname{ad}(\mathfrak{h})$-invariant complement of $\mathfrak{h}$, on which $\operatorname{ad}(e_1)$ acts as on $\mathfrak{g}/\mathfrak{h}$.
Choose $u_3,u_4\in\mathfrak{m}$ projecting onto $\bar u_3$ and $\bar u_4$, and put $u_1=[e_1,u_3]$ and $u_2=[e_1,u_4]$.
In the resulting basis $\{e_1,u_1,u_2,u_3,u_4\}$ of $\mathfrak{g}$, the non-zero brackets of $e_1$ are
\begin{equation}\label{eq: N1 isotropy}
[e_1,u_3]=u_1,
\quad
[e_1,u_4]=u_2 .
\end{equation}

The structure of these pairs is governed by the following fact.

\begin{lemma}\label{le:N1-ideal}
Let $(\mathfrak{g},\mathfrak{h})$ be a pair, with $\mathfrak{h}=\spannew\{e_1\}$, for which $\mathfrak{g}$ has a basis $\{e_1,u_1,u_2,u_3,u_4\}$ satisfying~\eqref{eq: N1 isotropy}.
Then $\mathfrak{a}=\spannew\{e_1,u_1,u_2\}$ is an abelian ideal of $\mathfrak{g}$.
\end{lemma}

\begin{proof}
The derivation $A=\operatorname{ad}(e_1)$ satisfies $A^2=0$ and $\ker A=\mathfrak{a}$, by~\eqref{eq: N1 isotropy}.
Hence, for all $x,y\in\mathfrak{g}$, the Leibniz rule gives $2[Ax,Ay]=A^2[x,y]=0$ and $A[Ax,y]=[Ax,Ay]=0$.
For $x=u_3$ and $y=u_4$, the first identity gives $[u_1,u_2]=0$, and, for $x=u_3$ or $x=u_4$, the second one shows that $[u_1,y]$ and $[u_2,y]$ belong to $\ker A=\mathfrak{a}$.
Since $[e_1,y]=Ay$ also belongs to $\mathfrak{a}$, it follows that $\mathfrak{a}$ is an ideal.
It is abelian, as $\mathfrak{a}=\ker A$ and $[u_1,u_2]=0$.
\end{proof}

There exist $\sigma_1,\sigma_2\in\mathbb{R}$ and $w\in\mathfrak{a}$ such that
\begin{equation}\label{eq:N1-w}
[u_3,u_4]=w+\sigma_1 u_3+\sigma_2 u_4,
\end{equation}
and, by Lemma~\ref{le:N1-ideal}, $P=\operatorname{ad}(u_3)|_{\mathfrak{a}}$ and $Q=\operatorname{ad}(u_4)|_{\mathfrak{a}}$ are endomorphisms of $\mathfrak{a}$ with $Pe_1=-u_1$ and $Qe_1=-u_2$.
Since $\mathfrak{a}$ is an abelian ideal, the Jacobi identity holds for every triple with two elements in $\mathfrak{a}$, and for $(x,u_3,u_4)$ with $x\in\mathfrak{a}$ it reads $[P,Q]x=\sigma_1 Px+\sigma_2 Qx$.
Hence the Jacobi identity is equivalent to
\begin{equation}\label{eq:N1-PQ}
[P,Q]=\sigma_1 P+\sigma_2 Q .
\end{equation}
Thus the pair is determined by $P$, $Q$, $w$, $\sigma_1$ and $\sigma_2$.
Note that replacing $u_3$ and $u_4$ by $u_3+x$ and $u_4+y$, with $x,y\in\mathfrak{a}$, preserves~\eqref{eq: N1 isotropy}, $P$ and $Q$, and it replaces $w$ by $w+Py-Qx-\sigma_1 x-\sigma_2 y$.

\begin{lemma}\label{le:N1-criterion}
Let $(\mathfrak{g},\mathfrak{h})$ be a pair, with $\mathfrak{h}=\spannew\{e_1\}$, for which $\mathfrak{g}$ has a basis $\{e_1,u_1,u_2,u_3,u_4\}$ satisfying~\eqref{eq: N1 isotropy} and~\eqref{eq:N1-w}.
For $s,t\in\mathbb{R}$ let $\Pi_{s,t}=\spannew\{u_1+se_1,u_2+te_1\}$, and say that a plane $\Pi\subset\mathfrak{a}$ is \emph{invariant} if $P(\Pi)\subset \Pi$ and $Q(\Pi)\subset \Pi$.
\begin{enumerate}
\item[(i)] The planes of $\mathfrak{a}$ which do not contain $e_1$ are the planes $\Pi_{s,t}$, and every invariant plane is of this form.
If $\Pi_{s,t}$ is invariant, then $P$ and $Q$ induce on the line $\mathfrak{a}/\Pi_{s,t}$ the multiplications by $s$ and $t$, respectively.
\item[(ii)] The subalgebra $\mathfrak{h}$ admits a complementary subalgebra in $\mathfrak{g}$ if and only if there exists an invariant plane $\Pi_{s,t}$ such that $(s,t)\neq(\sigma_2,-\sigma_1)$ or $w\in \Pi_{s,t}$.
\end{enumerate}
\end{lemma}

\begin{proof}
(i) A plane of $\mathfrak{a}=\spannew\{e_1,u_1,u_2\}$ which does not contain $e_1$ projects isomorphically onto $\spannew\{u_1,u_2\}$, so it is of the form $\Pi_{s,t}$.
An invariant plane does not contain $e_1$, since otherwise it would contain $e_1$, $Pe_1=-u_1$ and $Qe_1=-u_2$, which span the three-dimensional space $\mathfrak{a}$.
Hence it is of the form $\Pi_{s,t}$.
Moreover, if $\Pi_{s,t}$ is invariant, then $P$ and $Q$ induce endomorphisms of the line $\mathfrak{a}/\Pi_{s,t}$, which is spanned by the image of $e_1$.
Since $Pe_1=-u_1$ and $Qe_1=-u_2$ are congruent to $se_1$ and $te_1$ modulo $\Pi_{s,t}$, these endomorphisms are the multiplications by $s$ and $t$, respectively.

(ii) Let $\tilde{\mathfrak{m}}$ be a complement of $\mathfrak{h}$.
Since $\mathfrak{h}=\spannew\{e_1\}$, there exist $s,t,\lambda,\mu\in\mathbb{R}$ such that $u_1+se_1$, $u_2+te_1$, $u_3+\lambda e_1$ and $u_4+\mu e_1$ belong to $\tilde{\mathfrak{m}}$, and these elements span $\tilde{\mathfrak{m}}$.
Hence $\tilde{\mathfrak{m}}=\Pi_{s,t}\oplus\spannew\{u_3+\lambda e_1,u_4+\mu e_1\}$ and $\tilde{\mathfrak{m}}\cap\mathfrak{a}=\Pi_{s,t}$, and every choice of $s,t,\lambda,\mu$ gives a complement of $\mathfrak{h}$ in this way.
Since $\mathfrak{a}$ is an abelian ideal, $\operatorname{ad}(u_3+\lambda e_1)$ and $\operatorname{ad}(u_4+\mu e_1)$ map $\mathfrak{a}$ into itself, and they act on it as $P$ and $Q$.
Hence $\tilde{\mathfrak{m}}$ is a subalgebra if and only if $\Pi_{s,t}$ is invariant and $\tilde{\mathfrak{m}}$ contains the bracket of $u_3+\lambda e_1$ and $u_4+\mu e_1$.
Let $\vartheta\colon\mathfrak{a}\to\mathbb{R}$ be the linear form with kernel $\Pi_{s,t}$ and $\vartheta(e_1)=1$, so that $\vartheta(u_1)=-s$ and $\vartheta(u_2)=-t$.
Since
\[
[u_3+\lambda e_1,u_4+\mu e_1]=\sigma_1(u_3+\lambda e_1)+\sigma_2(u_4+\mu e_1)+w+\lambda u_2-\mu u_1-(\sigma_1\lambda+\sigma_2\mu)e_1,
\]
and the last four terms belong to $\mathfrak{a}$, this bracket belongs to $\tilde{\mathfrak{m}}$ if and only if $\vartheta(w)=\lambda(\sigma_1+t)+\mu(\sigma_2-s)$.
Thus $\mathfrak{h}$ admits a complementary subalgebra if and only if there exist an invariant plane $\Pi_{s,t}$ and $\lambda,\mu\in\mathbb{R}$ satisfying this equation.
For a given $(s,t)$, this equation has a solution $(\lambda,\mu)$ if and only if $(s,t)\neq(\sigma_2,-\sigma_1)$ or $\vartheta(w)=0$, i.e., $w\in \Pi_{s,t}$.
\end{proof}

Lemma~\ref{le:N1-criterion} allows us to determine the pairs without complementary subalgebras.

\begin{proposition}\label{pr:N1-classification}
Let $(\mathfrak{g},\mathfrak{h})$ be a reductive pair whose isotropy acts on $\mathfrak{g}/\mathfrak{h}$ as $\spannew\{N_1\}$.
Then either $\mathfrak{h}$ admits a complementary subalgebra, or $\mathfrak{g}$ is determined in a basis $\{e_1,u_1,u_2,u_3,u_4\}$ by~\eqref{eq: N1 isotropy} and one of the following sets of brackets:
\begin{enumerate}
\item[(i)] $[u_3,u_4]=e_1$;
\item[(ii)] $[u_1,u_3]=-u_2$, $[u_3,u_4]=e_1$;
\item[(iii)] $[u_1,u_3]=-e_1-2u_1$, $[u_1,u_4]=-u_2$, $[u_2,u_3]=-2u_2$, $[u_3,u_4]=e_1+u_4$;
\item[(iv)] $[u_1,u_3]=-u_1$, $[u_1,u_4]=-u_2$, $[u_2,u_3]=-u_2$, $[u_2,u_4]=u_1$, $[u_3,u_4]=e_1$;
\item[(v)] $[u_1,u_3]=-3e_1-4u_1$, $[u_1,u_4]=-u_2$, $[u_2,u_3]=-2u_2$, $[u_2,u_4]=-\delta(e_1+u_1)$, $[u_3,u_4]=e_1+u_4$, with $\delta=\pm1$.
\end{enumerate}
Moreover, none of the pairs~{\rm(i)--(v)} admits a complementary subalgebra.
\end{proposition}

\begin{proof}
Let $\{e_1,u_1,u_2,u_3,u_4\}$ be a basis as in~\eqref{eq: N1 isotropy}, and assume that $\mathfrak{h}$ admits no complementary subalgebra.
Let $\mathfrak{a}=\spannew\{e_1,u_1,u_2\}$, which is an abelian ideal by Lemma~\ref{le:N1-ideal}, and let $P$, $Q$, $w$, $\sigma_1$ and $\sigma_2$ be as in~\eqref{eq:N1-w} and~\eqref{eq:N1-PQ}.
Since $[u_3,x]=Px$ and $[u_4,x]=Qx$ for $x\in\mathfrak{a}$, and $Pe_1=-u_1$ and $Qe_1=-u_2$, the brackets of $\mathfrak{g}$ are determined by $[u_1,u_3]=-Pu_1$, $[u_2,u_3]=-Pu_2$, $[u_1,u_4]=-Qu_1$, $[u_2,u_4]=-Qu_2$ and $[u_3,u_4]=w+\sigma_1u_3+\sigma_2u_4$.
By Lemma~\ref{le:N1-criterion}, every invariant plane is equal to $\Pi_{\sigma_2,-\sigma_1}$, and it does not contain $w$.
This holds for every basis as above, so it is preserved by the changes of basis used below.

Moreover, if $\Pi_{\sigma_2,-\sigma_1}$ is invariant, then we may assume $w=e_1$ without changing $P$ and $Q$.
Indeed, as noted after~\eqref{eq:N1-PQ}, replacing $u_3$ and $u_4$ by $u_3+\lambda e_1$ and $u_4+\mu e_1$, with $\lambda,\mu\in\mathbb{R}$, replaces $w$ by $w+\lambda(u_2-\sigma_1e_1)-\mu(u_1+\sigma_2e_1)$.
Since these two vectors span $\Pi_{\sigma_2,-\sigma_1}$, which contains neither $e_1$ nor $w$, in this way $w$ becomes a non-zero multiple of $e_1$, and multiplying $e_1$, $u_1$ and $u_2$ by the same constant we get $w=e_1$.
We analyze the cases $(\sigma_1,\sigma_2)=(0,0)$ and $(\sigma_1,\sigma_2)\neq(0,0)$ separately.

\subsubsection*{Case 1: $(\sigma_1,\sigma_2)=(0,0)$}
In this case $P$ and $Q$ commute by~\eqref{eq:N1-PQ}, so $Q$ preserves the generalized eigenspaces of $P$.
Hence $\mathfrak{a}^{\mathbb{C}}$ is the direct sum of the joint generalized eigenspaces of $P$ and $Q$, i.e., of the non-zero subspaces $\{x\in\mathfrak{a}^{\mathbb{C}}:(P-s\operatorname{Id})^kx=(Q-t\operatorname{Id})^kx=0\ \text{for some}\ k\geq1\}$ with $s,t\in\mathbb{C}$.
The pairs $(s,t)$ which occur are the pairs of joint eigenvalues.
Let $(s,t)\in\mathbb{R}^2$ be a pair of real joint eigenvalues, and let $E$ and $F$ be the real subspaces of $\mathfrak{a}$ whose complexifications are the joint generalized eigenspace for $(s,t)$ and the sum of the other ones, respectively.
Then $\mathfrak{a}=E\oplus F$, both subspaces are invariant under $P$ and $Q$, and $P-s\operatorname{Id}$ and $Q-t\operatorname{Id}$ restrict to commuting nilpotent endomorphisms of $E$.
Hence the transposes of these restrictions annihilate a non-zero linear form on $E$, and we let $\vartheta$ be the linear form on $\mathfrak{a}$ which extends it and vanishes on $F$.
Since $E$ and $F$ are invariant, $\vartheta(Px)=s\vartheta(x)$ and $\vartheta(Qx)=t\vartheta(x)$ for $x\in\mathfrak{a}$, and $\vartheta(e_1)\neq0$, since otherwise $\vartheta$ would vanish on $u_1=-Pe_1$ and $u_2=-Qe_1$.
Hence the kernel of $\vartheta$ is the invariant plane $\Pi_{s,t}$, and therefore $(s,t)=(0,0)$.

Since $\mathfrak{a}$ has odd dimension and the non-real pairs of joint eigenvalues occur in conjugate pairs, $(0,0)$ is a pair of joint eigenvalues.
Hence $V=\Pi_{0,0}=\spannew\{u_1,u_2\}$ is an invariant plane, $w\notin V$, and the joint eigenvalues of $P$ and $Q$ on $V$ are either non-real or zero.
Note also that $Pu_2=Qu_1$, since $[P,Q]e_1=0$.
Since the joint eigenvalues of $P$ and $Q$ on $V$ are either non-real or zero, we consider separately the cases in which they are not real and in which $P|_V$ and $Q|_V$ are nilpotent.

\subsubsection*{Case 1.1: the joint eigenvalues of $P$ and $Q$ on $V$ are not real}
In this case one of $P|_V$ and $Q|_V$ has non-real eigenvalues, so it is of the form $\lambda_1\operatorname{Id}+\lambda_2I$, where $\lambda_2\neq0$ and $I$ is a complex structure on $V$, and the other one commutes with $I$.
Hence $P|_V=p_1\operatorname{Id}+p_2I$ and $Q|_V=q_1\operatorname{Id}+q_2I$ for some $p_i,q_i\in\mathbb{R}$.
These endomorphisms are invertible unless they vanish, since $\det(p_1\operatorname{Id}+p_2I)=p_1^2+p_2^2$.
In particular, $(p_1,p_2)\neq(0,0)$, since otherwise $Qu_1=Pu_2=0$ and $Q|_V$ would also vanish.
Moreover, the matrix with rows $(p_1,p_2)$ and $(q_1,q_2)$ is invertible, since otherwise $Q|_V=cP|_V$ for some $c\in\mathbb{R}$, and $Pu_2=Qu_1$ would give $P(u_2-cu_1)=0$, with $u_2-cu_1\neq0$.
Hence, replacing $u_3$ and $u_4$ by suitable linear combinations of them, and $u_1$ and $u_2$ accordingly, we may assume $P|_V=\operatorname{Id}$ and $Q|_V=I$, and then $Pu_2=Qu_1$ gives $u_2=Iu_1$, so $Pu_1=-Qu_2=u_1$ and $Pu_2=Qu_1=u_2$.
Finally, we may assume $w=e_1$, which gives the pair~(iv).

\subsubsection*{Case 1.2: $P$ and $Q$ are nilpotent on $V$}
Since $P$ and $Q$ commute, $P|_V$ and $Q|_V$ are multiples of the same nilpotent endomorphism.
If both vanish, then $Pu_1=Pu_2=Qu_1=Qu_2=0$, and we may assume $w=e_1$, which gives the pair~(i).
Otherwise, replacing $u_3$ and $u_4$ by suitable linear combinations of them, and $u_1$ and $u_2$ accordingly, we may assume $P|_V\neq0$ and $Q|_V=0$.
Then $Qu_1=Qu_2=0$, and $Pu_2=0$, since $Pu_2=Qu_1$.
As $P|_V$ is nilpotent and non-zero, it follows that $Pu_1$ is a non-zero multiple of $u_2$.
Multiplying $u_4$ and $u_2$ by the same constant, we get $Pu_1=u_2$.
Finally, we may assume $w=e_1$, which gives the pair~(ii).

\subsubsection*{Case 2: $(\sigma_1,\sigma_2)\neq(0,0)$}
Replacing $u_3$ and $u_4$ by suitable linear combinations of them, and $u_1$ and $u_2$ accordingly, we may assume $\sigma_1=0$ and $\sigma_2=1$.
Then $[P,Q]=Q$ by~\eqref{eq:N1-PQ}, so that $[P,Q^k]=kQ^k$ for all $k\geq1$.
Hence $\operatorname{tr}Q^k=0$ for all $k\geq1$, so $Q$ is nilpotent, with $Q\neq0$, since $Qe_1=-u_2$.
Moreover, $PQ^k=Q^k(P+k\operatorname{Id})$, so $P$ preserves the kernel and the image of every power of $Q$.
Hence, if one of these subspaces is a plane, then it is equal to $\Pi_{1,0}=\spannew\{z,u_2\}$, where $z=e_1+u_1$.
Since $Pe_1=e_1-z$ and $Qe_1=-u_2$, applying $[P,Q]=Q$ to $e_1$ we get $Pu_2=2u_2+Qz$.
Note also that replacing $u_3$ by $u_3+xu_4$, with $x\in\mathbb{R}$, preserves these conditions and replaces $P$ by $P+xQ$, $u_1$ by $u_1+xu_2$ and $z$ by $z+xu_2$.
Since $Q$ is nilpotent and non-zero, either $Q^2\neq0$ or $Q^2=0$, and we consider these two cases separately.

\subsubsection*{Case 2.1: $Q^2\neq0$}
In this case $Q^3=0\neq Q^2$, so $Q$ has rank two and $\ker Q=\operatorname{Im}Q^2$ is a line.
Thus $\operatorname{Im}Q$ is a plane, so that $\operatorname{Im}Q=\Pi_{1,0}$ and $Q(\Pi_{1,0})=\ker Q$.
Since $Q^2$ vanishes on $\operatorname{Im}Q$ and $e_1\notin\operatorname{Im}Q$, we have $Q^2e_1\neq0$, so $Qu_2=-Q^2e_1$ spans $\ker Q$.
Hence $Qz=-xQu_2$ for some $x\in\mathbb{R}$, and replacing $u_3$ by $u_3+xu_4$ we may assume $Qz=0$.
Then $\ker Q=\spannew\{z\}$, so $Qu_2=cz$ for some $c\neq0$, and $Pu_2=2u_2+Qz=2u_2$.
Applying $[P,Q]=Q$ to $u_2$ we get $cPz-2cz=cz$, i.e., $Pz=3z$.
Multiplying $u_4$ and $u_2$ by a constant $k\neq0$ multiplies $c$ by $k^2$, so we may assume $c=\delta$ with $\delta=\pm1$.
Since $u_1=z-e_1$, it follows that
\[
Pu_1=3e_1+4u_1,
\quad
Pu_2=2u_2,
\quad
Qu_1=u_2,
\quad
Qu_2=\delta(e_1+u_1) .
\]
Finally, we may assume $w=e_1$, which gives the pair~(v).

\subsubsection*{Case 2.2: $Q^2=0$}
In this case $\operatorname{Im}Q\subset\ker Q$, so $Q$ has rank one and $\ker Q$ is a plane.
Hence $\ker Q=\Pi_{1,0}$, i.e., $Qz=Qu_2=0$, and therefore $Pu_2=2u_2+Qz=2u_2$.
Since $P$ preserves $\Pi_{1,0}$, we have $Pz=\alpha z+\beta u_2$ for some $\alpha,\beta\in\mathbb{R}$.
If $\alpha\neq1$, then $v=e_1+(\alpha-1)^{-1}z$ satisfies $Pv=v+(\alpha-1)^{-1}\beta u_2$ and $Qv=-u_2$, so $\spannew\{v,u_2\}$ would be an invariant plane different from $\Pi_{1,0}$.
Hence $\alpha=1$, and replacing $u_3$ by $u_3-\beta u_4$ we may assume $Pz=z$.
Since $u_1=z-e_1$, it follows that $Pu_1=e_1+2u_1$, $Pu_2=2u_2$, $Qu_1=u_2$ and $Qu_2=0$.
Finally, we may assume $w=e_1$, which gives the pair~(iii).

\subsubsection*{The converse}
The brackets~(i)--(v) satisfy~\eqref{eq:N1-PQ}, so they define Lie algebras.
A plane $\Pi_{s,t}$ is invariant if and only if the linear form $\vartheta$ on $\mathfrak{a}$ with kernel $\Pi_{s,t}$ and $\vartheta(e_1)=1$ satisfies $\vartheta(Px)=s\vartheta(x)$ and $\vartheta(Qx)=t\vartheta(x)$ for $x\in\mathfrak{a}$, since $\vartheta(Pe_1)=s$ and $\vartheta(Qe_1)=t$.
As $\vartheta(u_1)=-s$ and $\vartheta(u_2)=-t$, these conditions read $\vartheta(Pu_1)=-s^2$, $\vartheta(Pu_2)=\vartheta(Qu_1)=-st$ and $\vartheta(Qu_2)=-t^2$.
For the pairs~(i)--(v), their only real solution is $(s,t)=(\sigma_2,-\sigma_1)$, and $w=e_1$ does not belong to $\Pi_{s,t}$.
Hence none of them admits a complementary subalgebra by Lemma~\ref{le:N1-criterion}.
\end{proof}

In Komrakov's list~\cite{Komrakov}, the pairs~(i), (ii), (iii) and~(iv) are $1.3^1(31)$, $1.3^1(17)$, $1.3^1(13)$ with $\lambda=\frac12$ and $1.3^1(6)$, respectively, and the pairs~(v) with $\delta=1$ and $\delta=-1$ are $1.3^1(26)$ and $1.3^1(27)$.

We now describe the homogeneous spaces corresponding to the pairs in Proposition~\ref{pr:N1-classification}.
We first use automorphisms of $\mathfrak{g}$ which preserve $\mathfrak{h}$ to reduce the number of parameters of the invariant metrics.

\begin{lemma}\label{le:N1-shears}
Let $(\mathfrak{g},\mathfrak{h})$ be one of the pairs~{\rm(iii)},~{\rm(iv)} and~{\rm(v)} in Proposition~\ref{pr:N1-classification}.
Then every $G$-invariant metric~\eqref{eq:N1-metrics} is locally isometric to the one with parameters $(a,0,0,0)$.
\end{lemma}

\begin{proof}
Let $\mathfrak{a}=\spannew\{e_1,u_1,u_2\}$, which is an abelian ideal by Lemma~\ref{le:N1-ideal}, and let $P$, $Q$, $w$, $\sigma_1$ and $\sigma_2$ be as in~\eqref{eq:N1-w} and~\eqref{eq:N1-PQ}.
Let $x,y\in\mathfrak{a}$ with $Py-Qx=\sigma_1 x+\sigma_2 y$.
As noted after~\eqref{eq:N1-PQ}, replacing $u_3$ and $u_4$ by $u_3+x$ and $u_4+y$ preserves~\eqref{eq: N1 isotropy}, $P$ and $Q$, and it does not change $w$, so the brackets of $\mathfrak{g}$ are the same in the new basis.
Hence the linear map which fixes $e_1$, $u_1$ and $u_2$ and maps $u_3$ and $u_4$ to $u_3+x$ and $u_4+y$ is an automorphism of $\mathfrak{g}$ which preserves $\mathfrak{h}$.
If $x=x_0e_1+x_1u_1+x_2u_2$ and $y=y_0e_1+y_1u_1+y_2u_2$, it induces a linear map of $\mathfrak{g}/\mathfrak{h}$ which transforms the metric~\eqref{eq:N1-metrics} into the one with parameters $(a,b-2ax_2,c+a(x_1-y_2),d+2ay_1)$, so the corresponding homogeneous spaces are locally isometric.

A straightforward calculation with the brackets in Proposition~\ref{pr:N1-classification} shows that the condition on $x$ and $y$ amounts to $x_0=x_1-y_2$ together with $y_0=y_1$ for the pair~(iii), with $x_2=y_0-y_1$ for the pair~(iv), and with $x_2=-\delta(y_0-3y_1)$ for the pairs~(v).
In all cases $x_1$, $x_2$, $y_1$ and $y_2$ can be chosen arbitrarily, and the result follows.
\end{proof}

\begin{proposition}\label{pr:N1-geometry}
Let $(\mathfrak{g},\mathfrak{h})$ be one of the pairs~{\rm(i)--(v)} in Proposition~\ref{pr:N1-classification}.
For the pairs~{\rm(i)} and~{\rm(ii)}, the corresponding homogeneous spaces are locally symmetric.
For the pair~{\rm(iii)}, the corresponding homogeneous spaces are locally homothetic to the singular plane wave in the Main Theorem~(a) with $h=a\big((x^1)^2-(x^2)^2\big)+(x^1+x^2)^2$ and $a=-\frac14$.
For the pairs~{\rm(iv)} and~{\rm(v)}, the corresponding homogeneous spaces are locally homothetic to $(\mathbb{R}^4,\hat g_0)$ and to $(\mathbb{R}^4,\hat g_+)$ or $(\mathbb{R}^4,\hat g_-)$, according to $\delta=1$ or $\delta=-1$, respectively, i.e., to the spaces in the Main Theorem~(b).
\end{proposition}

\begin{proof}
For the pair~(i), $\tilde{\mathfrak{m}}=\spannew\{u_1,u_2,u_3,u_4\}$ is a symmetric complement, since the only non-zero bracket of these elements is $[u_3,u_4]=e_1$.
Hence the corresponding homogeneous spaces are locally symmetric by Lemma~\ref{le: symmetric complement}.
For the pair~(ii), the subspace $\mathfrak{m}=\spannew\{u_1,u_2,u_3,u_4\}$ is an $\operatorname{ad}(\mathfrak{h})$-invariant complement of $\mathfrak{h}$.
By~\eqref{eq:Nomizu}, $\Lambda(u_1)=\Lambda(u_2)=\Lambda(u_4)=0$, and $\Lambda(u_3)$ maps $u_1$ to $u_2$ and $u_3$ to $u_4-a^{-1}(du_1-cu_2)$, and annihilates $u_2$ and $u_4$.
Hence, by~\eqref{eq:curv}, $R(u_3,u_4)=\operatorname{ad}(e_1)|_{\mathfrak m}$, and $R(u_i,u_j)=0$ for the other pairs with $i<j$.
Since $\Lambda(u_3)$ commutes with $\operatorname{ad}(e_1)|_{\mathfrak m}$, and $u^3(\Lambda(u_3)x)=0$ and $u^4(\Lambda(u_3)x)=u^3(x)$ for $x\in\mathfrak m$, it follows from~\eqref{eq:nablaR} that $\nabla R=0$ for all the metrics~\eqref{eq:N1-metrics}, so they are also locally symmetric.

For the pair~(iii), by Lemma~\ref{le:N1-shears} it suffices to consider the metrics~\eqref{eq:N1-metrics} with $b=c=d=0$.
Let $\langle\cdot,\cdot\rangle$ be the inner product on $\mathbb{R}^2$ with $\langle\vec x,\vec x\rangle=(x^1)^2-(x^2)^2$, and let $\{f_1,f_2\}$ be the basis with $f_1=\frac12(1,1)$ and $f_2=(1,-1)$ in the coordinates $(x^1,x^2)$, so that its only non-zero product is $\langle f_1,f_2\rangle=1$.
Let $A_0=-\frac14\operatorname{Id}+\langle\,\cdot\,,f_2\rangle f_2$, so that $A_0f_1=-\frac14f_1+f_2$, $A_0f_2=-\frac14f_2$ and $\langle A_0\vec x,\vec x\rangle=(x^1+x^2)^2-\frac14\big((x^1)^2-(x^2)^2\big)$.
Then the wave in the statement is the singular wave determined by $F=0$ and $A_0$, and we let $\mathfrak{k}$ be the Lie algebra of Killing vector fields and $p$ the point in Lemma~\ref{le:pw-pair} for it.
Consider the linear map $\psi\colon\mathfrak{g}\to\mathfrak{k}$ given by
\[
\begin{array}{lll}
\psi(e_1)=2E_{f_2},
&
\psi(u_1)=-4U_{f_2},
&
\psi(u_2)=2\partial_-,
\\
\noalign{\smallskip}
\psi(u_3)=2\xi,
&
\psi(u_4)=U_{f_1}-\tfrac12E_{f_1} .
\end{array}
\]
Since $F=0$ and $\varepsilon=1$, by~\eqref{eq:pw-pair} one has $[U_{f_1},U_{f_2}]=0$, $[\xi,U_{f_1}]=U_{f_1}-\frac14E_{f_1}+E_{f_2}$ and $[\xi,U_{f_2}]=U_{f_2}-\frac14E_{f_2}$.
It follows from~\eqref{eq:pw-pair} that the images under $\psi$ of $e_1,u_1,\dots,u_4$ satisfy~\eqref{eq: N1 isotropy} and the brackets~(iii) in Proposition~\ref{pr:N1-classification}, and by Lemma~\ref{le:pw-pair} they are linearly independent.
Hence $\psi$ is an injective homomorphism of Lie algebras.
Moreover, $\psi(e_1)$ belongs to $\mathfrak{k}_p$, and, by Lemma~\ref{le:pw-pair}, the values at $p$ of $\psi(u_1)$, $\psi(u_2)$, $\psi(u_3)$ and $\psi(u_4)$ are $-4(\partial_1-\partial_2)$, $2\partial_-$, $2\partial_+$ and $\frac12(\partial_1+\partial_2)$.
These vectors span the tangent space, and the inner product induced by $\psi$ on $\mathfrak{g}/\mathfrak{h}$ is $-8(u^1\circ u^4-u^2\circ u^3)$, i.e., the metric~\eqref{eq:N1-metrics} with $(a,b,c,d)=(-4,0,0,0)$.
Hence, as the metrics~\eqref{eq:N1-metrics} with $b=c=d=0$ are multiples of this one, the assertion for the pair~(iii) follows from Lemma~\ref{le:identify}.

For the pairs~(iv) and~(v), by Lemma~\ref{le:N1-shears} every $G$-invariant metric is locally isometric to $2a(u^1\circ u^4-u^2\circ u^3)$ for some $a\neq0$, so all the homogeneous spaces corresponding to each of these pairs are locally homothetic.
Hence it suffices to show that $(\mathbb{R}^4,\hat g_0)$ and $(\mathbb{R}^4,\hat g_\delta)$, with $\delta=\pm1$, are homogeneous spaces corresponding to the pair~(iv) and to the pairs~(v), respectively, where $\hat g_1=\hat g_+$ and $\hat g_{-1}=\hat g_-$.
These metrics are given in the Main Theorem~(b), in the coordinates $(x^1,x^2,y_1,y_2)$ of $\mathbb{R}^4$.

Consider first the metric $\hat g_0$ on $\mathbb{R}^4$, and write $\partial_i=\partial_{x^i}$ and $\partial^i=\partial_{y_i}$.
A direct computation shows that
\[
\begin{array}{ll}
e_1=e^{-x^1}\big(\sin x^2\,\partial^1+\cos x^2\,\partial^2\big)-\partial^2,
&
u_3=-\partial_1,
\\
\noalign{\smallskip}
u_1=-e^{-x^1}\big(\sin x^2\,\partial^1+\cos x^2\,\partial^2\big),
&
u_4=-\partial_2+x^1\partial^2+e_1,
\\
\noalign{\smallskip}
u_2=e^{-x^1}\big(\cos x^2\,\partial^1-\sin x^2\,\partial^2\big)
\end{array}
\]
are Killing vector fields of $\hat g_0$, and that they satisfy~\eqref{eq: N1 isotropy} and the brackets~(iv) in Proposition~\ref{pr:N1-classification}.
These fields are complete, since their flows can be written explicitly, and span the tangent space at every point, so $(\mathbb{R}^4,\hat g_0)$ is a homogeneous space.
Moreover, $e_1$ vanishes at the origin, where $u_1$, $u_2$, $u_3$ and $u_4$ take the values $-\partial^2$, $\partial^1$, $-\partial_1$ and $-\partial_2$.
These four vectors are linearly independent, so the isotropy algebra at the origin is $\mathfrak{h}=\spannew\{e_1\}$.
Thus $(\mathbb{R}^4,\hat g_0)$ is a homogeneous space corresponding to the pair~(iv), and its metric is the $G$-invariant metric~\eqref{eq:N1-metrics} determined by $(a,b,c,d)=(1,0,0,0)$.

Consider now the metric $\hat g_\delta$ on $\mathbb{R}^4$, with $\delta=\pm1$, and let $\theta=e^{-x^1}$.
A direct computation shows that
\[
\begin{array}{l}
e_1=2x^2\theta\,\partial^1+\big(\tfrac12\delta(x^2)^2\theta^2-2\theta+2\theta^2\big)\partial^2,
\\
\noalign{\smallskip}
u_1=-2x^2\theta\,\partial^1-\big(\tfrac12\delta(x^2)^2\theta^2-2\theta+6\theta^2\big)\partial^2,
\\
\noalign{\smallskip}
u_2=4\theta\,\partial^1+2\delta x^2\theta^2\,\partial^2,
\\
\noalign{\smallskip}
u_3=-2\partial_1-x^2\partial_2+\tfrac12(x^2)^2\theta\,\partial^1+\big(y_2-x^2\theta+\tfrac{1}{12}\delta(x^2)^3\theta^2\big)\partial^2,
\\
\noalign{\smallskip}
u_4=-2\partial_2+x^2\theta\,\partial^1+\big(\tfrac14\delta(x^2)^2\theta^2-\theta+\theta^2\big)\partial^2
\end{array}
\]
are Killing vector fields of $\hat g_\delta$, and that they satisfy~\eqref{eq: N1 isotropy} and the brackets~(v) in Proposition~\ref{pr:N1-classification}.
As above, these fields are complete and span the tangent space at every point, $e_1$ vanishes at the origin, and $u_1$, $u_2$, $u_3$ and $u_4$ take there the values $-4\partial^2$, $4\partial^1$, $-2\partial_1$ and $-2\partial_2$, so the isotropy algebra at the origin is again $\mathfrak{h}=\spannew\{e_1\}$.
Thus $(\mathbb{R}^4,\hat g_\delta)$ is a homogeneous space corresponding to the pair~(v), and its metric is the $G$-invariant metric~\eqref{eq:N1-metrics} determined by $(a,b,c,d)=(8,0,0,0)$.
\end{proof}

\subsection{Non-reductive pairs}\label{se:N1-non-reductive}
\begin{proposition}\label{pr:N1-non-reductive}
Let $(\mathfrak{g},\mathfrak{h})$ be a non-reductive pair whose isotropy acts on $\mathfrak{g}/\mathfrak{h}$ as $\spannew\{N_1\}$.
Then there exists a subalgebra $\tilde{\mathfrak{m}}$ of $\mathfrak{g}$ such that $\mathfrak{g}=\mathfrak{h}\oplus\tilde{\mathfrak{m}}$.
\end{proposition}

\begin{proof}
Let $A=\operatorname{ad}(e_1)$.
Since $A$ induces on $\mathfrak{g}/\mathfrak{h}$ an endomorphism whose square vanishes, one has $A^2(\mathfrak{g})\subset\mathfrak{h}$.
Let $x_3,x_4\in\mathfrak{g}$ be elements whose images in $\mathfrak{g}/\mathfrak{h}$ are $\bar u_3$ and $\bar u_4$.
Then the images of $Ax_3$ and $Ax_4$ are $\bar u_1$ and $\bar u_2$, so $Ax_3$, $Ax_4$, $x_3$ and $x_4$ span a complement of $\mathfrak{h}$.
If $A^2=0$, then $A$ maps this complement into $\spannew\{Ax_3,Ax_4\}$, so it is $A$-invariant, and the pair is reductive.

Since the pair $(\mathfrak{g},\mathfrak{h})$ is non-reductive, it follows that $A^2\neq0$.
As $A^2(\mathfrak{g})\subset\mathfrak{h}$ and $A(\mathfrak{h})=0$, the map $A^2$ vanishes on $e_1$, $Ax_3$ and $Ax_4$, so it does not vanish on $\spannew\{x_3,x_4\}$.
Hence there exist linearly independent elements $u_3,u_4\in\spannew\{x_3,x_4\}$ with $A^2u_3=e_1$ and $A^2u_4=0$.
Let $u_1=Au_3$ and $u_2=Au_4$.
Then $u_1,\dots,u_4$ span the complement of $\mathfrak{h}$ above, so $\{e_1,u_1,u_2,u_3,u_4\}$ is a basis of $\mathfrak{g}$.
In this basis, the non-zero brackets of $e_1$ are
\begin{equation}\label{eq: N1 isotropy non-reductive}
[e_1,u_1]=e_1,
\quad
[e_1,u_3]=u_1,
\quad
[e_1,u_4]=u_2 .
\end{equation}

Let $D=\operatorname{ad}(u_1)$.
Since $[u_1,e_1]=-e_1$, the Jacobi identity gives $[D,A]=-A$, i.e., $AD=(D+\operatorname{Id})A$.
Hence $D$ preserves $\ker A=\spannew\{e_1,u_2\}$, so $Du_2=\gamma e_1+\varepsilon u_2$ for some $\gamma,\varepsilon\in\mathbb{R}$.
Moreover, $A(Du_3)=(D+\operatorname{Id})u_1=u_1$ and $A(Du_4)=(D+\operatorname{Id})u_2=\gamma e_1+(\varepsilon+1)u_2$, so $Du_3-u_3$ and $Du_4-(\varepsilon+1)u_4-\gamma u_1$ belong to $\ker A$.
Since $De_1=-e_1$ and $Du_1=0$, the matrix of $D$ in the basis $\{e_1,u_2,u_1,u_4,u_3\}$ is triangular, with diagonal entries $-1$, $\varepsilon$, $0$, $\varepsilon+1$ and $1$.
As $D=[A,\operatorname{ad}(u_3)]$ has trace zero, $\varepsilon=-\frac12$.
Thus $D$ is diagonalizable, with eigenvalues $\{-1,-\frac12,0,\frac12,1\}$, its eigenspaces $\mathfrak{g}^k$ are lines, $\mathfrak{g}^{-1}=\mathfrak{h}$, $\mathfrak{g}^0=\spannew\{u_1\}$ and $\ker A=\mathfrak{g}^{-1}\oplus\mathfrak{g}^{-1/2}$.

Since $DA=A(D-\operatorname{Id})$, the map $A$ sends $\mathfrak{g}^k$ into $\mathfrak{g}^{k-1}$, and it is injective on $\mathfrak{g}^1$ and on $\mathfrak{g}^{1/2}$.
Hence we may replace $u_3$ and $u_4$ by elements of $\mathfrak{g}^1$ and $\mathfrak{g}^{1/2}$, and $u_2$ by $Au_4\in\mathfrak{g}^{-1/2}$, so that $Au_3=u_1$ and~\eqref{eq: N1 isotropy non-reductive} still holds.
Then $[u_1,u_2]=-\frac12u_2$, $[u_1,u_3]=u_3$ and $[u_1,u_4]=\frac12u_4$.
Moreover, by Lemma~\ref{le:derivation}, $[u_3,u_4]=0$, since $\frac32$ is not an eigenvalue of $D$, and $[u_2,u_4]=\alpha u_1$ and $[u_2,u_3]=\beta u_4$ for some $\alpha,\beta\in\mathbb{R}$.
Since $A$ is a derivation of $\mathfrak{g}$ with $Au_2=0$, we get $\alpha e_1=A[u_2,u_4]=[u_2,u_2]=0$ and $\beta u_2=A[u_2,u_3]=[u_2,u_1]=\frac12u_2$, so $\alpha=0$ and $\beta=\frac12$.
Thus the non-zero brackets $[u_i,u_j]$ are
\[
[u_1,u_2]=-\tfrac12u_2,
\quad
[u_1,u_3]=u_3,
\quad
[u_1,u_4]=\tfrac12u_4,
\quad
[u_2,u_3]=\tfrac12u_4 .
\]
Hence $\tilde{\mathfrak{m}}=\spannew\{u_1,u_2,u_3,u_4\}$ is a subalgebra of $\mathfrak{g}$ with $\mathfrak{g}=\mathfrak{h}\oplus\tilde{\mathfrak{m}}$.
\end{proof}

By the proof of Proposition~\ref{pr:N1-non-reductive}, up to isomorphism, there is only one non-reductive pair with this isotropy (the pair $1.3^1(1)$ in Komrakov's list~\cite{Komrakov}).

Summarizing, if the isotropy acts on $\mathfrak{g}/\mathfrak{h}$ as $\spannew\{N_1\}$, then $(M,g)$ is locally isometric to a neutral Lie group, or it is locally symmetric, or it is locally homothetic to a singular plane wave or to one of the spaces $(\mathbb{R}^4,\hat g_0)$, $(\mathbb{R}^4,\hat g_+)$ and $(\mathbb{R}^4,\hat g_-)$.

\subsection{Proof of Theorem~\ref{main:homogeneous}}\label{se:proof-reduction}
We now collect the results of Sections~\ref{se:criterion}--\ref{se:N1}.

\begin{proof}
Let $(M,g)=G/H$ be as in Section~\ref{se:preliminaries}, with pair $(\mathfrak{g},\mathfrak{h})$.
If $\mathfrak{h}=0$, then $(M,g)$ is locally isometric to a neutral Lie group, and if some element of $\mathfrak{h}$ satisfies the eigenvalue condition, then $(M,g)$ is locally symmetric by Proposition~\ref{pr:criterion}.
Otherwise, by Lemma~\ref{le:list}, the isotropy acts on $\mathfrak{g}/\mathfrak{h}$ as one of the algebras~(i)--(ix) in that lemma, up to conjugation and interchange of the factors.
For each of them, the outcome is the one given in Table~\ref{ta:summary}, by the results cited there.
Here we use that an admissible pair gives a neutral Lie group or a locally symmetric space (Section~\ref{se:Lie}), and that $g_{-1}$ has constant sectional curvature (Remark~\ref{re:gkappa}).
\end{proof}

\section{Plane waves and Lie groups}\label{se:ondas-planas-gl}
By Theorem~\ref{main:homogeneous}, to finish the proof of the Main Theorem it remains to decide which of the plane waves, the metrics $g_\kappa$ with $\kappa\neq-1$ and the metrics $\hat g_0$ and $\hat g_\pm$ are locally symmetric or locally isometric to neutral Lie groups.
In this section we do this for the plane waves (Proposition~\ref{pr:plane-waves}), and in Section~\ref{se:final} for the metrics $g_\kappa$, $\hat g_0$ and $\hat g_\pm$.

We follow the two steps of Section~\ref{se:Lie}.
The first one, the determination of all the Killing vector fields, is not taken from~\cite{GGRV}, where it relies on the fact that the stabilizer of a non-zero Weyl tensor in $\mathfrak{so}(1,3)$ has dimension at most two.
In neutral signature, the stabilizer of the Weyl tensor of a plane wave has dimension four if $A_0$ has a double real eigenvalue and is not diagonalizable, so we use the curvature tensor and its covariant derivative instead (Lemma~\ref{le:pw-killing}).
The second one, the study of the subalgebras complementary to the isotropy algebra, follows~\cite{GGRV}, except for the matrix equation of Section~\ref{se:pw-equation}, which depends on the signature.

\subsection{Statement of the result}\label{se:pw-statement}
Recall from Section~\ref{se:plane-waves-prelim} the regular and singular plane waves of neutral signature determined by a pair $(F,A_0)$ of endomorphisms of $(\mathbb{R}^2,\langle\cdot,\cdot\rangle)$, where $F$ is skew-adjoint, $A_0$ is self-adjoint, and $F=0$ whenever $A_0$ is a multiple of the identity.

Since the inner product has signature $(1,1)$, a self-adjoint endomorphism need not be diagonalizable.
If $A_0$ is not a multiple of the identity, then exactly one of the following holds:
\begin{enumerate}
\item[(i)] $A_0$ has two different real eigenvalues $a_1$ and $a_2$.
In this case the eigenvectors are orthogonal and non-null, so $A_0=\operatorname{diag}[a_1,a_2]$ in an orthonormal basis.
\item[(ii)] $A_0$ has non-real eigenvalues.
\item[(iii)] $A_0$ has a double real eigenvalue $a$ and is not diagonalizable.
In this case $A_0-a\operatorname{Id}$ is a non-zero nilpotent self-adjoint endomorphism, whose image is a null line, so $A_0=a\operatorname{Id}\pm\langle\,\cdot\,,v\rangle v$ for a non-zero null vector $v$.
\end{enumerate}
By Section~\ref{se:plane-waves-prelim}, the spaces in the Main Theorem~(a) are singular waves with $F=0$, where $\langle\vec x,\vec x\rangle=(x^1)^2-(x^2)^2$ and $h=\langle A_0\vec x,\vec x\rangle$.
If $A_0=\operatorname{diag}[a_1,a_2]$ in the basis $\{\partial_1,\partial_2\}$, or $A_0=a\operatorname{Id}\pm\langle\,\cdot\,,v\rangle v$ with $v=\partial_1-\partial_2$, then $h=a_1(x^1)^2-a_2(x^2)^2$ or $h=a\big((x^1)^2-(x^2)^2\big)\pm(x^1+x^2)^2$, respectively.
The orthogonal group of $(\mathbb{R}^2,\langle\cdot,\cdot\rangle)$ acts transitively on the orthonormal bases and on the non-zero null vectors, so every endomorphism in case~(i) or~(iii) is conjugate to one of these.
Hence, as conjugate endomorphisms determine isometric waves when $F=0$, every singular wave with $F=0$ determined by an endomorphism in case~(i) or~(iii) is isometric to the wave with one of these functions $h$, with the same eigenvalues.

The following result plays the role of~\cite[Proposition~7.1]{GGRV}.

\begin{proposition}\label{pr:plane-waves}
Let $(M,g)$ be a regular or singular plane wave of neutral signature determined by $(F,A_0)$.
\begin{enumerate}
	\item[(i)] If $F\neq0$, or $A_0$ is a multiple of the identity, or $A_0$ has non-real eigenvalues, then $(M,g)$ is locally isometric to a neutral Lie group.
	\item[(ii)] If the wave is singular with $F=0$, and $A_0$ is not a multiple of the identity and has real eigenvalues, then $(M,g)$ is locally isometric to a neutral Lie group if and only if either $A_0$ has two different real eigenvalues $a_1$ and $a_2$ with $\min\{a_1,a_2\}\geq-\frac14$, or $A_0$ is not diagonalizable and its eigenvalue $a$ satisfies $a>-\frac14$.
\end{enumerate}
\end{proposition}

The regular waves with $F=0$ are locally symmetric (Section~\ref{se:plane-waves-prelim}), so they are not needed for the Main Theorem, and~(ii) is only stated for singular waves.
For regular waves, the analogue of~(ii) with $-\frac14$ replaced by $0$, as in~\cite[Proposition~7.1]{GGRV}, does not hold when $a=0$.
Indeed, if $F=0$ and $A_0=\pm\langle\,\cdot\,,v\rangle v$ for a non-zero null vector $v$, then the restriction of the regular wave to $x^+>0$ is the singular wave determined by $(F',A_0)$, where $F'$ is the skew-adjoint endomorphism with $[F',A_0]=2A_0$.
Hence, as $F'\neq0$, the wave is locally isometric to a neutral Lie group by~(i).

\subsection{Complementary subalgebras and Killing vector fields}\label{se:pw-subalgebras}
We use the notation of Section~\ref{se:plane-waves-prelim}.
In particular, $\mathfrak{k}$ is the six-dimensional Lie algebra of Killing vector fields described there, and $\mathfrak{k}_p$ is its isotropy algebra at the point $p$.
The natural candidates to be subalgebras of $\mathfrak k$ complementary to $\mathfrak k_p$ are spanned by $\partial_-$, $\xi$ and the fields $X_\varphi$ for $\varphi$ in a plane $L\subset\mathcal S$ on which $\varphi\mapsto\varphi(x_0)$ is bijective.
Since $\varphi\mapsto(\varphi(x_0),\varphi'(x_0))$ is an isomorphism from $\mathcal S$ onto $\mathbb{R}^2\times\mathbb{R}^2$, such a plane is of the form
\[
L=L_K=\{\varphi\in\mathcal S:\varphi'(x_0)=K\varphi(x_0)\}
\]
for a unique endomorphism $K$ of $\mathbb{R}^2$.
Lemma~\ref{le:pw-subalgebra} below shows that these fields span a subalgebra if and only if $K$ satisfies the equation
\begin{equation}\label{eq:pw-matrix}
K^2-\varepsilon K+[F,K]=A_0 .
\end{equation}

\begin{lemma}\label{le:pw-subalgebra}
Let $(M,g)$ be a regular or singular plane wave of neutral signature determined by $(F,A_0)$, let $K$ be an endomorphism of $\mathbb{R}^2$, and let $\mathfrak l_K=\spannew\{\partial_-,\xi\}\oplus\{X_\varphi:\varphi\in L_K\}$.
\begin{enumerate}
\item[(i)] $\mathfrak k=\mathfrak k_p\oplus\mathfrak l_K$ as vector spaces.
\item[(ii)] $\mathfrak l_K$ is a subalgebra of $\mathfrak k$ if and only if $D(L_K)\subset L_K$, where $D$ is the operator in~\eqref{eq:pw-brackets}.
\item[(iii)] $D(L_K)\subset L_K$ if and only if $K$ satisfies~\eqref{eq:pw-matrix}.
\item[(iv)] If $\mathfrak l_K$ is a subalgebra of $\mathfrak k$, i.e., if $K$ satisfies~\eqref{eq:pw-matrix}, then $(M,g)$ is locally isometric to a neutral Lie group.
\end{enumerate}
\end{lemma}

This is the neutral version of~\cite[Lemma~7.2]{GGRV}.
For~(i)--(iii), the proof in~\cite{GGRV} only uses the brackets~\eqref{eq:pw-brackets}, the values at $p$ of the fields of $\mathfrak k$ and the equation $\varphi''=A(x^+)\varphi$, so it does not depend on the signature of the inner product $\langle\cdot,\cdot\rangle$ of $\mathbb{R}^2$.
Assertion~(iv) follows from Section~\ref{se:Lie}.

By Lemma~\ref{le:pw-subalgebra}, $(M,g)$ is locally isometric to a neutral Lie group if~\eqref{eq:pw-matrix} has a real solution.
To show that this condition is also necessary for singular waves with $F=0$ and $A_0$ not a multiple of the identity, two possibilities have to be excluded, namely that a Lie group comes from Killing vector fields which are not in $\mathfrak k$, or from a subalgebra of $\mathfrak k$ which is not of the form $\mathfrak l_K$.
The first possibility is excluded by Lemma~\ref{le:pw-killing}, and the second one by Lemma~\ref{le:pw-converse}.

\begin{lemma}\label{le:pw-killing}
Let $(M,g)$ be a singular plane wave of neutral signature determined by $F=0$ and an endomorphism $A_0$ which is not a multiple of the identity.
Then, for every connected open subset $U$ of $M$, every Killing vector field of $U$ is the restriction of a unique element of $\mathfrak{k}$.
\end{lemma}

\begin{proof}
Let $X$ be a Killing vector field on a connected open subset $U$ which vanishes at a point $q\in U$.
By Section~\ref{se:Nomizu}, $X$ is determined by $B=(\nabla X)_q\in\mathfrak{so}(T_qM)$, which annihilates $R_q$ and $(\nabla R)_q$.
Since $A_0\neq0$, we have $R_q\neq0$ by~\eqref{eq:pw-curvature}.
As $(\nabla R)_q=-\frac{2}{x^+}dx^+\otimes R_q$ by~\eqref{eq:pw-nablaR}, it follows from the Leibniz rule that $B$ annihilates $dx^+=g(\partial_-,\cdot\,)$, i.e., $B\partial_-=0$.
Hence $B$ maps $T_qM$ into $\partial_-^\perp=\spannew\{\partial_-,\partial_1,\partial_2\}$, and it induces a skew-adjoint endomorphism $\bar B$ of $\partial_-^\perp/\mathbb{R}\partial_-\cong(\mathbb{R}^2,\langle\cdot,\cdot\rangle)$.

Now, since $B\partial_+\in\partial_-^\perp$, a direct computation using~\eqref{eq:pw-curvature} shows that $B$ annihilates $R_q$ if and only if $\bar B$ commutes with $A(x^+)$ at $q$.
A non-zero skew-adjoint endomorphism of $(\mathbb{R}^2,\langle\cdot,\cdot\rangle)$ has two null eigenvectors $f_+$ and $f_-$ with opposite non-zero eigenvalues, which satisfy $\langle f_+,f_-\rangle\neq0$, since the inner product is non-degenerate.
A self-adjoint endomorphism $C$ which commutes with it is diagonal in the basis $\{f_+,f_-\}$, i.e., $Cf_\pm=c_\pm f_\pm$, and then $c_+\langle f_+,f_-\rangle=\langle Cf_+,f_-\rangle=\langle f_+,Cf_-\rangle=c_-\langle f_+,f_-\rangle$, so $c_+=c_-$ and $C$ is a multiple of the identity.
Since $A(x^+)$ is not a multiple of the identity, it follows that $\bar B=0$.

The elements of $\mathfrak{so}(T_qM)$ which annihilate $\partial_-$ and induce the zero endomorphism on $\partial_-^\perp/\mathbb{R}\partial_-$ form a two-dimensional subspace, since each of them is determined by its value at $\partial_+$, which lies in $\spannew\{\partial_1,\partial_2\}$.
Hence the Killing vector fields of $U$ which vanish at $q$ form a space of dimension at most two, and the Lie algebra of Killing vector fields of $U$ has dimension at most six, since their values at $q$ lie in $T_qM$.
If $Y\in\mathfrak k$ vanishes on $U$, then $Y_q=0$ and $(\nabla Y)_q=0$, so $Y=0$ by Section~\ref{se:Nomizu}.
Therefore the restriction of the fields of $\mathfrak k$ to $U$ is injective, and, as $\dim\mathfrak k=6$, every Killing vector field of $U$ is the restriction of a unique element of $\mathfrak k$.
\end{proof}

\begin{lemma}\label{le:pw-converse}
Let $(M,g)$ be a singular plane wave of neutral signature determined by $F=0$ and an endomorphism $A_0$ which is not a multiple of the identity.
If $(M,g)$ is locally isometric to a neutral Lie group, then~\eqref{eq:pw-matrix} has a real solution $K$.
\end{lemma}

\begin{proof}
Let $U$ be a connected neighborhood of $p$ which is isometric to an open subset of a neutral Lie group.
By Section~\ref{se:Lie}, the right-invariant vector fields of this group give a four-dimensional Lie algebra $\mathfrak l$ of Killing vector fields on $U$ which are linearly independent at every point.
By Lemma~\ref{le:pw-killing}, each field of $\mathfrak l$ is the restriction of a unique field of $\mathfrak k$, so $\mathfrak l$ may be regarded as a subalgebra of $\mathfrak k$.
Moreover, $\mathfrak l\cap\mathfrak k_p=0$, since no non-zero field of $\mathfrak l$ vanishes at $p$.

From this point on, Steps~2--4 of the proof of~\cite[Lemma~7.3]{GGRV} apply without changes.
These steps only use the brackets~\eqref{eq:pw-brackets}, the values at $p$ of the fields of $\mathfrak k$ (Section~\ref{se:plane-waves-prelim}) and the fact that $\operatorname{Wr}$ is a symplectic form on $\mathcal S$.
They show that $\mathfrak l$ contains $\partial_-$ and the fields $X_\varphi$ with $\varphi\in L_K$, for an endomorphism $K$ of $\mathbb{R}^2$ such that $D(L_K)\subset L_K$.
Hence $K$ satisfies~\eqref{eq:pw-matrix} by Lemma~\ref{le:pw-subalgebra}-(iii).
\end{proof}

\subsection{The matrix equation}\label{se:pw-equation}
It remains to decide when~\eqref{eq:pw-matrix} has a real solution.

\begin{lemma}\label{le:pw-solutions}
Let $F$ and $A_0$ be a skew-adjoint and a self-adjoint endomorphism of $(\mathbb{R}^2,\langle\cdot,\cdot\rangle)$, respectively, and let $\varepsilon\in\{0,1\}$.
\begin{enumerate}
\item[(i)] An endomorphism $K$ of $\mathbb{R}^2$ satisfies~\eqref{eq:pw-matrix} with $\varepsilon=1$ if and only if $K-\frac12\operatorname{Id}$ satisfies~\eqref{eq:pw-matrix} with $\varepsilon=0$ and $A_0$ replaced by $A_0+\frac14\operatorname{Id}$.
\item[(ii)] If $F=0$, then~\eqref{eq:pw-matrix} has a real solution if and only if $A_0$ is a multiple of the identity, or it has non-real eigenvalues, or it has two different real eigenvalues $a_1$ and $a_2$ with $\min\{a_1,a_2\}\geq-\frac{\varepsilon}{4}$, or it is not diagonalizable and its eigenvalue $a$ satisfies $a>-\frac{\varepsilon}{4}$.
\item[(iii)] If $F\neq0$ and $A_0$ is not a multiple of the identity (as is always the case when $F\neq0$, by Section~\ref{se:plane-waves-prelim}), then~\eqref{eq:pw-matrix} has a real solution.
\end{enumerate}
\end{lemma}

\begin{proof}
Since $[F,\operatorname{Id}]=0$, assertion~(i) follows from $(K-\frac12\operatorname{Id})^2=K^2-K+\frac14\operatorname{Id}$.
Moreover, $A_0+\frac14\operatorname{Id}$ is a multiple of the identity if and only if $A_0$ is, and its eigenvalues are those of $A_0$ plus $\frac14$.
Hence, by~(i), it suffices to prove~(ii) and~(iii) for $\varepsilon=0$, i.e., for the equation $K^2+[F,K]=A_0$.

\subsubsection*{Assertion~(ii)}
Since $F=0$, the equation reads $K^2=A_0$.

\subsubsection*{Case 1: $A_0$ is a multiple of the identity}
Let $A_0=a\operatorname{Id}$.
Then $K^2=A_0$ has the solution $K=\sqrt a\operatorname{Id}$ if $a\geq0$, and $K=\sqrt{-a}\,I$ if $a<0$, where $I$ is any endomorphism with $I^2=-\operatorname{Id}$.

\subsubsection*{Case 2: $A_0$ has non-real eigenvalues}
Let $\lambda_1\pm i\lambda_2$, with $\lambda_2\neq0$, be the eigenvalues of $A_0$.
Then $I=\lambda_2^{-1}(A_0-\lambda_1\operatorname{Id})$ satisfies $I^2=-\operatorname{Id}$ by the Cayley--Hamilton theorem, and $A_0=\lambda_1\operatorname{Id}+\lambda_2I$.
Hence the square roots of $\lambda_1+i\lambda_2$ in $\mathbb{C}\cong\spannew\{\operatorname{Id},I\}$ are solutions.

\subsubsection*{Case 3: $A_0$ has two different real eigenvalues $a_1$ and $a_2$}
Let $\{v_1,v_2\}$ be a basis with $A_0v_i=a_iv_i$.
Any solution $K$ of $K^2=A_0$ commutes with $A_0=K^2$, so it preserves the eigenspaces $\mathbb{R}v_1$ and $\mathbb{R}v_2$ of $A_0$.
Hence $Kv_i=k_iv_i$ with $k_i\in\mathbb{R}$ and $k_i^2=a_i$, so $\min\{a_1,a_2\}\geq0$.
Conversely, if $\min\{a_1,a_2\}\geq0$, then $K=\operatorname{diag}[\sqrt{a_1},\sqrt{a_2}]$ in this basis is a solution.

\subsubsection*{Case 4: $A_0$ is not diagonalizable}
Let $a$ be the eigenvalue of $A_0$.
Then $B=A_0-a\operatorname{Id}$ satisfies $B\neq0$ and $B^2=0$ by the Cayley--Hamilton theorem, and $A_0=a\operatorname{Id}+B$.
Any solution $K$ of $K^2=A_0$ commutes with $A_0=K^2$, and hence with $B$.
Let $v$ be a vector with $Bv\neq0$, so that $\{v,Bv\}$ is a basis, and write $Kv=sv+tBv$ with $s,t\in\mathbb{R}$.
Then $KBv=BKv=sBv$, so $K=s\operatorname{Id}+tB$ and $K^2=s^2\operatorname{Id}+2stB$.
Hence $K^2=A_0$ if and only if $s^2=a$ and $2st=1$, and these equations have a real solution if and only if $a>0$.

\subsubsection*{Assertion~(iii)}
Let $\{f_1,f_2\}$ be a basis of null eigenvectors of $F$ with $\langle f_1,f_2\rangle=1$, so that $Ff_1=ff_1$ and $Ff_2=-ff_2$ for some $f\neq0$.
Since $A_0$ is self-adjoint and, by hypothesis, it is not a multiple of the identity, in this basis one has
\[
A_0=\left(\begin{smallmatrix}\alpha&\beta\\ \gamma&\alpha\end{smallmatrix}\right),
\qquad
K=\left(\begin{smallmatrix}k_1&k_2\\ k_3&k_4\end{smallmatrix}\right),
\]
with $(\beta,\gamma)\neq(0,0)$.
Since $[F,K]$ has the entries $2fk_2$ and $-2fk_3$ outside the diagonal and zero on it, the equation $K^2+[F,K]=A_0$ is equivalent to
\[
\begin{array}{rl}
\text{(E1)}&k_1^2+k_2k_3=k_4^2+k_2k_3=\alpha,\\
\noalign{\smallskip}
\text{(E2)}&k_2(k_1+k_4+2f)=\beta,\\
\noalign{\smallskip}
\text{(E3)}&k_3(k_1+k_4-2f)=\gamma .
\end{array}
\]
We look for a solution with $k_4=-k_1$ or with $k_4=k_1$.
If $4\alpha f^2+\beta\gamma\geq0$, then $k_1=-k_4=\frac{1}{2f}\sqrt{4\alpha f^2+\beta\gamma}$, $k_2=\frac{\beta}{2f}$ and $k_3=-\frac{\gamma}{2f}$ is a solution.
Assume now that $4\alpha f^2+\beta\gamma<0$, and let $k_1=k_4=m$.
If $\gamma=0$, then $m=f$, $k_2=\frac{\beta}{4f}$ and $k_3=\frac{4f(\alpha-f^2)}{\beta}$ is a solution.
If $\beta=0$, then $m=-f$, $k_2=-\frac{4f(\alpha-f^2)}{\gamma}$ and $k_3=-\frac{\gamma}{4f}$ is a solution.
If $\beta\gamma\neq0$ and $m\neq\pm f$, then~(E2) and~(E3) give $k_2=\frac{\beta}{2(m+f)}$ and $k_3=\frac{\gamma}{2(m-f)}$, and~(E1) becomes $4(m^2-\alpha)(m^2-f^2)+\beta\gamma=0$.
The left-hand side is a polynomial of degree two in $u=m^2$ with positive leading coefficient, whose values at $u=0$ and $u=f^2$ are $4\alpha f^2+\beta\gamma<0$ and $\beta\gamma\neq0$.
Hence it vanishes for some $u>0$ with $u\neq f^2$, and $m=\sqrt u$ gives a solution.
\end{proof}

\begin{proof}[Proof of Proposition~\ref{pr:plane-waves}]
By Lemma~\ref{le:pw-subalgebra}-(ii)--(iv), the wave is locally isometric to a neutral Lie group whenever~\eqref{eq:pw-matrix} has a real solution.
By Lemma~\ref{le:pw-solutions}-(ii) and~(iii), this is the case under the hypotheses of~(i), and under those of~(ii) if $\min\{a_1,a_2\}\geq-\frac14$ or $a>-\frac14$, since $\varepsilon=1$ for singular waves.
Conversely, under the hypotheses of~(ii), if $\min\{a_1,a_2\}<-\frac14$ or $a\leq-\frac14$, then equation~\eqref{eq:pw-matrix} has no real solution by Lemma~\ref{le:pw-solutions}-(ii), so the wave is not locally isometric to a neutral Lie group by Lemma~\ref{le:pw-converse}.
\end{proof}

\section{The exceptional spaces and the proof of the Main Theorem}\label{se:final}
In this section we show that the metrics $\hat g_0$ and $\hat g_\pm$ and the metrics $g_\kappa$ with $\kappa\neq-1$ are neither locally symmetric nor locally isometric to neutral Lie groups (Sections~\ref{se:hat} and~\ref{se:gkappa-final}).
Then we complete the proof of the Main Theorem (Section~\ref{se:proofs}).

\subsection{The metrics $\hat g_0$ and $\hat g_\pm$}\label{se:hat}
Recall from the proof of Proposition~\ref{pr:N1-geometry} that $(\mathbb{R}^4,\hat g_0)$ and $(\mathbb{R}^4,\hat g_\pm)$ are homogeneous spaces corresponding to the pairs~(iv) and~(v) in Proposition~\ref{pr:N1-classification}, respectively.
These pairs are reductive, with $\mathfrak{m}=\spannew\{u_1,u_2,u_3,u_4\}$, and their isotropy algebra is $\mathfrak{h}=\spannew\{e_1\}$.

\begin{lemma}\label{le:hat-killing}
Let $(M,g)$ be one of the spaces $(\mathbb{R}^4,\hat g_0)$, $(\mathbb{R}^4,\hat g_+)$ and $(\mathbb{R}^4,\hat g_-)$, and let $\mathfrak{g}$ be the Lie algebra of the corresponding pair.
Then the Lie algebra of Killing vector fields of any connected open subset of $M$ is $\mathfrak{g}$.
Moreover, $(M,g)$ is neither locally symmetric nor locally isometric to a neutral Lie group, and the same holds for the metrics which are homothetic to it.
\end{lemma}

\begin{proof}
Since $(M,g)$ is homogeneous, it suffices to show that a Killing vector field $X$ defined on a connected neighborhood of the origin $o$ and vanishing at $o$ is a multiple of $e_1$.
By Section~\ref{se:Nomizu}, such a field is determined by $(\nabla X)_o\in\mathfrak{so}(T_oM)$, which annihilates $R_o$ and $(\nabla R)_o$.

Let $T_oM$ be identified with $\mathfrak{m}=\spannew\{u_1,u_2,u_3,u_4\}$, endowed with the inner product $2a(u^1\circ u^4-u^2\circ u^3)$ of Lemma~\ref{le:N1-shears}, where $a=1$ for $\hat g_0$ and $a=8$ for $\hat g_\pm$ (proof of Proposition~\ref{pr:N1-geometry}).
Since $R$, $\nabla R$ and $\mathfrak{so}(\mathfrak{m})$ do not change if the metric is multiplied by a non-zero constant, we may take $a=1$.
Let $N_1=\operatorname{ad}(e_1)|_{\mathfrak{m}}$, and let $N_2$ be the endomorphism of $\mathfrak{m}$ with $N_2u_2=u_1$, $N_2u_4=u_3$ and $N_2u_1=N_2u_3=0$.
By~\eqref{eq:Nomizu} and~\eqref{eq:curv}, the non-zero curvature operators $R(u_i,u_j)$ with $i<j$ are $R(u_2,u_4)=-N_1$ and $R(u_3,u_4)=N_1-N_2$ for the pair~(iv), and $R(u_2,u_4)=2\delta N_1$ and $R(u_3,u_4)=N_1+2\delta N_2$ for the pairs~(v).
A straightforward calculation then shows that, in both cases, the elements of $\mathfrak{so}(\mathfrak{m})$ which annihilate $R$ are the linear combinations of $N_1$ and $N_2$.

Since $N_1$ is the isotropy action of $e_1$, it also annihilates $\nabla R$ (Section~\ref{se:Nomizu}).
By~\eqref{eq:nablaR}, $(\nabla_{u_4}R)(u_3,u_4)$ and $(\nabla_{u_3}R)(u_3,u_4)$ are $0$ and $2N_1$ for~(iv), and $4\delta\operatorname{diag}[1,-1,1,-1]$ and $6N_1+4\delta N_2$ for~(v), where the matrix is written in the basis $\{u_1,u_2,u_3,u_4\}$.
In particular, $\nabla R\neq0$, so $(M,g)$ is not locally symmetric.
Moreover, $N_2$ does not annihilate $\nabla R$, since otherwise $[N_2,(\nabla_{u_4}R)(u_3,u_4)]=(\nabla_{u_3}R)(u_3,u_4)$, as $N_2u_3=0$, $N_2u_4=u_3$ and $(\nabla_{u_4}R)(u_3,u_3)=0$.
Hence the elements of $\mathfrak{so}(\mathfrak{m})$ which annihilate $R$ and $\nabla R$ are the multiples of $N_1$, so the isotropy algebra of the Lie algebra of Killing vector fields at $o$ is $\mathfrak{h}$, which proves the first assertion.

Finally, $\mathfrak{g}$ contains all the Killing vector fields, and $\mathfrak{h}$ admits no complementary subalgebra in $\mathfrak{g}$ by the last assertion of Proposition~\ref{pr:N1-classification}.
Hence $(M,g)$ is not locally isometric to a neutral Lie group by Section~\ref{se:Lie}.
Since being locally symmetric and being locally isometric to a neutral Lie group are invariant under homotheties, the same holds for the metrics which are homothetic to $g$.
\end{proof}

\subsection{The metrics $g_\kappa$}\label{se:gkappa-final}
Recall from Section~\ref{se:gkappa} the non-reductive pair $(\mathfrak{g},\mathfrak{h})$ given by~\eqref{eq: null non-reductive}, with $\mathfrak{h}=\spannew\{e_1\}$, and the metrics $g_\kappa$ given by~\eqref{eq:gkappa}.
By Proposition~\ref{pr:gkappa-realization} and its proof, for every $\kappa\in\mathbb{R}$ the space $(\mathbb{R}^4_+,g_\kappa)$ is a homogeneous space corresponding to this pair, and $\mathfrak{g}$ is realized as a Lie algebra of Killing vector fields of $g_\kappa$.
The isotropy algebra of $\mathfrak{g}$ at the point $p=(0,0,0,1)$ is $\mathfrak{h}$.
This is the same pair which gives rise to the non-reductive Lorentzian spaces in~\cite[Proposition~8.1]{GGRV}.
The following two results are the neutral versions of~\cite[Lemma~8.2]{GGRV} and~\cite[Proposition~8.4]{GGRV}, and they are proved exactly as in the Lorentzian case.

\begin{lemma}\label{le:killing-gkappa}
For $\kappa\neq-1$, the Lie algebra of Killing vector fields of any connected open subset of $(\mathbb{R}^4_+,g_\kappa)$ is $\mathfrak{g}$.
\end{lemma}

\begin{proposition}\label{prop:no-homogeneous-structure}
For $\kappa\neq-1$, no non-empty open subset of $(\mathbb{R}^4_+,g_\kappa)$ is isometric to an open subset of a reductive homogeneous space.
\end{proposition}

The proofs in~\cite{GGRV} only use the above realization of $\mathfrak{g}$ by Killing vector fields, the brackets~\eqref{eq: null non-reductive} and the following three facts, which also hold in neutral signature.
First, the Ricci tensor is $\rho=-3g_\kappa+(\kappa+1)dx^+\circ dx^+$ (Remark~\ref{re:gkappa}).
Second, a direct calculation shows that $\nabla dx^+=2(x^2)^{-1}dx^+\circ dx^2$.
Third, at every point of $\mathbb{R}^4_+$, the skew-adjoint endomorphisms of the tangent space which annihilate the null vector $\partial_-$ and the non-null vector $\partial_2$ form a one-dimensional subspace.

Locally symmetric spaces and neutral Lie groups are locally isometric to reductive homogeneous spaces (see~\cite[Chapter~XI, Section~3]{KN} for the former), and this property is invariant under homotheties.
Hence, by Proposition~\ref{prop:no-homogeneous-structure}, for $\kappa\neq-1$ no metric homothetic to $g_\kappa$ is locally symmetric or locally isometric to a neutral Lie group.

\subsection{Proof of the Main Theorem}\label{se:proofs}
We now collect the results of the previous sections to prove the Main Theorem.

\begin{proof}
Assume that $(M,g)$ is a four-dimensional homogeneous manifold of neutral signature which is neither locally symmetric nor locally isometric to a neutral Lie group.
By Theorem~\ref{main:homogeneous}, $(M,g)$ is locally homothetic to a regular or singular plane wave, to one of the spaces in~(b), or to $(\mathbb{R}^4_+,g_\kappa)$ with $\kappa\neq-1$.
In the last two cases, $(M,g)$ is locally isometric to one of the spaces in~(b) or~(c), since~(b) and~(c) are stated up to homothety.

In the first case, let $(F,A_0)$ be the data of the plane wave.
Since being locally symmetric or locally isometric to a neutral Lie group is invariant under homotheties, the wave is neither locally symmetric nor locally isometric to a neutral Lie group.
Hence $F=0$, and $A_0$ is not a multiple of the identity and has real eigenvalues, by Proposition~\ref{pr:plane-waves}-(i).
Moreover, the wave is singular, since the regular waves with $F=0$ are locally symmetric (Section~\ref{se:plane-waves-prelim}).
Then, by Proposition~\ref{pr:plane-waves}-(ii), either $A_0$ has two different real eigenvalues $a_1$ and $a_2$ with $\min\{a_1,a_2\}<-\frac14$, or $A_0$ is not diagonalizable and its eigenvalue $a$ satisfies $a\leq-\frac14$.
By Section~\ref{se:pw-statement}, the wave is isometric to one of the spaces in~(a).

As $(M,g)$ is only locally homothetic to this wave, we also use that the family of metrics in~(a) is invariant under homotheties.
Indeed, for $\lambda>0$ the map $(x^+,x^-,\vec x)\mapsto(x^+,\lambda x^-,\sqrt\lambda\,\vec x)$ multiplies each metric in~(a) by $\lambda$.
Moreover, the map $(x^+,x^-,x^1,x^2)\mapsto(x^+,-x^-,x^2,x^1)$ transforms each metric in~(a), multiplied by $-1$, into the metric in~(a) obtained by interchanging $a_1$ and $a_2$ in the first formula for $h$, or by changing the sign $\pm$ in the second one.
Together, these maps show that every non-zero multiple of a metric in~(a) is isometric to a metric in~(a).
Hence $(M,g)$ is locally isometric to one of the spaces in~(a).

For the last assertion of the Main Theorem, note that the singular waves in~(a) are not locally isometric to a neutral Lie group by Proposition~\ref{pr:plane-waves}-(ii), and they are not locally symmetric by~\eqref{eq:pw-nablaR}, since $A_0\neq0$.
The spaces in~(b) are neither locally symmetric nor locally isometric to a neutral Lie group by Lemma~\ref{le:hat-killing}, and neither are the spaces in~(c) by Section~\ref{se:gkappa-final}.
\end{proof}

\begin{remark}\label{re:different}\rm
The spaces in~(a),~(b) and~(c) are pairwise not locally homothetic, and so are the three spaces in~(b) and the metrics $g_\kappa$ with different $\kappa\neq-1$.
Indeed, a homothety induces an isomorphism between the pairs formed by the Lie algebras of Killing vector fields and their isotropy algebras.
It also preserves the Ricci tensor, since $g$ and $\lambda g$ have the same Levi-Civita connection.

The Lie algebra of Killing vector fields has dimension six for the spaces in~(a) (Lemma~\ref{le:pw-killing}) and five for those in~(b) and~(c) (Lemmas~\ref{le:hat-killing} and~\ref{le:killing-gkappa}).
The corresponding pair is reductive for~(b) and not for~(c).
By Lemma~\ref{le:hat-killing}, the Lie algebra of Killing vector fields of $\hat g_0$ and $\hat g_\pm$ is that of the pairs~(iv) and~(v) in Proposition~\ref{pr:N1-classification}, respectively.
By the brackets given there, its derived algebra has dimension three for $\hat g_0$ and four for $\hat g_\pm$.
The Ricci tensor of $\hat g_\pm$ is $\mp e^{-x^1}dx^2\circ dx^2$, which is negative semi-definite for $\hat g_+$ and positive semi-definite for $\hat g_-$.

Finally, all the metrics $g_\kappa$ have scalar curvature $-12$ (Remark~\ref{re:gkappa}), so a homothety between $g_\kappa$ and $g_{\kappa'}$ is an isometry.
We may assume that it fixes the point $p=(0,0,0,1)$, so it induces an automorphism of the pair~\eqref{eq: null non-reductive} by Lemma~\ref{le:killing-gkappa}.
A straightforward calculation shows that these automorphisms are the maps~\eqref{eq:gkappa-automorphisms}.
By the proof of Proposition~\ref{pr:gkappa-realization}, they do not change the parameters $b$ and $d$ of the invariant metrics, and $g_\kappa$ has parameters $(1,\kappa,0,1)$.
Therefore $\kappa'=\kappa$.
\end{remark}

\medskip

\subsection*{Data availability}
Data sharing not applicable to this article as no datasets were generated or analysed during the current study.

\subsection*{Funding}
Supported by projects  PID2025-175773NB-I00 (AEI/FEDER, Spain) and ED431C 2023/31  (Xunta de Galicia, Spain).

\subsection*{Conflict of interest}
The authors have no conflict of interest to declare that are relevant to this article.

\subsection*{Declaration of AI use}
The authors used Claude (Anthropic) during the
	preparation of the manuscript for language editing and exploratory calculations.
	All mathematical arguments and computations were independently checked by the
	authors.

\end{document}